\documentclass[11pt,reqno,a4paper]{amsart}
\usepackage[T1]{fontenc}
\usepackage{lmodern}
\usepackage{amsmath,amssymb,amsthm}
\usepackage[a4paper,textwidth=160mm,textheight=243mm,centering,headheight=14pt]{geometry}
\usepackage{needspace}
\IfFileExists{microtype.sty}{\usepackage[protrusion=true,expansion=false]{microtype}}{}
\ifdefined\pdfgentounicode
  \IfFileExists{glyphtounicode.tex}{\input{glyphtounicode}\pdfgentounicode=1}{}
\fi
\usepackage[bookmarksnumbered,bookmarksdepth=3,colorlinks=true,
  citecolor=blue,linkcolor=black,urlcolor=black,
  pagebackref=true]{hyperref}

\renewcommand*{\backrefalt}[4]{%
  \hypersetup{linkcolor=blue}%
  \ifcase #1\relax
  \or (cited on page~#2)%
  \else (cited on pages~#2)%
  \fi}
\hypersetup{pdftitle={K\"ahler rigidity for constant kth-mixed curvature},
 pdfsubject={Chern curvature and the Kaehler condition},pdfauthor={Shuwen Chen and Kai Tang}}
\newtheorem{theorem}{Theorem}[section]
\newtheorem{lemma}[theorem]{Lemma}
\newtheorem{conjecture}{Conjecture}

\numberwithin{equation}{section}
\DeclareMathOperator{\Ric}{Ric}
\DeclareMathOperator{\End}{End}
\DeclareMathOperator{\Hom}{Hom}
\DeclareMathOperator{\Span}{span}
\DeclareMathOperator{\tr}{tr}
\DeclareMathOperator{\rk}{rank}
\DeclareMathOperator{\im}{Im}
\DeclareMathOperator{\pr}{pr}
\DeclareMathOperator{\Id}{Id}
\DeclareMathOperator{\Sym}{Sym}
\DeclareMathOperator{\adj}{adj}
\DeclareMathOperator{\divg}{div}
\DeclareMathOperator{\rad}{rad}
\def\C{\mathbb C}
\def\R{\mathbb R}
\def\Z{\mathbb Z}
\newcommand{\PP}{\mathbb P}
\newcommand{\CP}{\mathbb {CP}}
\newcommand{\MC}{\mathcal C}
\newcommand{\Jc}{\mathcal J}
\newcommand{\varsp}{\mathcal E}
\newcommand{\cA}{\mathcal A}
\newcommand{\dd}{\mathrm d}
\newcommand{\dbar}{\bar\partial}
\newcommand{\ol}{\overline}
\def\ii{\sqrt{-1}}
\allowdisplaybreaks[2]
\title{K\"ahler rigidity for constant $k$th-mixed curvature}
\author{Shuwen Chen}
\address{Shuwen Chen, School of Mathematical Sciences, Chongqing Normal
University, Chongqing 401331, China}
\email{3153017458@qq.com}
\author{Kai Tang}
\address{Kai Tang, School of Mathematical Sciences, Zhejiang Normal
University, Jinhua, Zhejiang 321004, China}
\email{kaitang001@zjnu.edu.cn}
\makeatletter
\@ifundefined{subjclassname@2020}{%
  \@namedef{subjclassname@2020}{\textup{2020} Mathematics Subject Classification}}{}
\makeatother
\subjclass[2020]{Primary 53C55, Secondary 53C05, 32Q15}
\keywords{Hermitian manifold, Chern connection, $k$th-mixed curvature,
holomorphic sectional curvature, Chern Ricci curvature}
\date{}
\begin{document}

\begin{abstract}
Let $(M^n,g)$ be a compact Hermitian manifold of complex dimension
$n\geq3$. For a unit vector $X\in T^{1,0}M$, write
\[
  \MC^{(k)}_{\alpha,\beta}(X)
  =\alpha\Ric^{(k)}(X,\bar X)+\beta H(X),
  \qquad \alpha,\beta\in\R,\quad\beta\ne0.
\]
We prove that $g$ is K\"ahler if its $k$th-mixed curvature
$\MC^{(k)}_{\alpha,\beta}$ is a nonzero constant for some
$k\in\{1,3,4\}$. For $k=2$, we construct in every odd complex
dimension $2m+1\geq3$ a compact complex manifold which admits no
K\"ahler metric but carries a Hermitian metric with
$\MC^{(2)}_{1,m}\equiv2m$. Together with the surface case, these
results settle Tang's conjecture and determine the values of $k$
for which the conjecture of W.~Chen and Tang holds in all dimensions.

Under the above curvature assumption, we first show that the
corresponding Chern Ricci form is closed when $\alpha\ne0$ and
$k\in\{1,3,4\}$. We then apply the Wang--Zheng geodesic triangle identity.
If $g$ is not K\"ahler, we derive an integral identity for invariant
subbundles and prove uniqueness of the two vector coefficients in
the first variation equation on a general two-plane. This gives
a contradiction in dimension three. In higher dimensions we compare
triangles with a common side to determine the possible invariant
subbundles and rule out each case.
\end{abstract}
\maketitle

\section{Introduction}

\subsection{Background}
The complete simply connected K\"ahler manifolds of constant
holomorphic sectional curvature were classified by Hawley
\cite{Hawley} and Igusa \cite{Igusa}. Up to holomorphic isometry
and scaling, the models are $\CP^n$, $\C^n$ and the unit ball
$\mathbb B^n$ with their standard metrics, according as the
curvature is positive, zero or negative.
The K\"ahler symmetries allow
one to recover the full curvature tensor from the holomorphic
sectional curvature by polarization.

To see what changes in the Hermitian case, let $(M^n,g)$ be a compact Hermitian manifold of complex dimension
$n\geq2$ and let
$R$ be the curvature tensor of its Chern connection. The
holomorphic sectional curvature is given by
\[
 H(X)=\frac{R(X,\bar X,X,\bar X)}{|X|_g^4},
 \qquad 0\ne X\in T^{1,0}M.
\]
Polarization now determines only the part of $R$ symmetric
in the two holomorphic and in the two antiholomorphic indices.
It was long conjectured that if $H\equiv c$, then $g$ is
K\"ahler for $c\ne0$ and Chern flat for $c=0$.

In dimension three, Qin--Tian \cite[Theorem C]{QT1} proved the
nonzero case and Chen--Zheng \cite[Theorem 1]{CZ3} proved the zero
case. In dimensions $n\geq7$, Qin--Tian \cite[Theorem E]{QT1}
gave counterexamples to Chern flatness when $c=0$. For $c<0$,
Qin--Tian \cite[Corollary 1.2]{QT2} proved that $g$ is K\"ahler
in all dimensions. This left the positive case in dimensions
$n\geq4$. Wang--Zheng \cite{WZ} settled this case by giving a
unified proof for both signs of the nonzero constant in every
dimension.

\subsection{Constant mixed curvature}\label{sec-mixed}
Does the K\"ahler conclusion for $c\ne0$ persist if one adds a
Ricci term to $H$? Let $\Ric$ denote the first Chern Ricci
curvature. For $\alpha,\beta\in\R$, consider the mixed curvature
introduced in the K\"ahler setting by Chu--Lee--Tam \cite{CLT},
\[
 \MC_{\alpha,\beta}(X)=\frac{\alpha}{|X|_g^2}\Ric(X,\bar X)+\beta H(X),
 \qquad 0\ne X\in T^{1,0}M.
\]
For a K\"ahler metric and a unit vector $X$, $\MC_{1,1}(X)$ and
$\MC_{1,-1}(X)$ are respectively the curvatures $\Ric^+$ of Ni
\cite{Ni1} and $\Ric^\perp$ of Ni--Zheng \cite{NZ}. In this setting
the average of Ni's $\ell$-Ricci curvature \cite{Ni2} at $X$ over
the $\ell$-planes containing $X$, with respect to the invariant
probability measure, is $\MC_{\ell-1,n-\ell}(X)/(n-1)$ for
$1\leq\ell\leq n$.

Suppose now that $\MC_{\alpha,\beta}$ is a nonzero constant on
a compact Hermitian manifold. If $\beta=0$, then
$\Ric=\lambda g$ for a nonzero constant $\lambda$. The closedness
of the first Chern Ricci form implies that $g$ is K\"ahler. If
$\alpha=0$, the same conclusion follows from Wang--Zheng \cite{WZ}. When
$\alpha\beta\ne0$, the two terms may vary with the direction and
their variations may cancel. This leads to the following conjecture
of the second author.
\Needspace{4\baselineskip}
\begin{conjecture}[{\cite[Conjecture 1.3]{TangM}}]\label{conj-Tang}
Let $(M^n,g)$ be a compact Hermitian manifold with $n\geq2$.
If $\MC_{\alpha,\beta}\equiv c$ for some $\beta\ne0$ and some
nonzero constant $c$, then $g$ is K\"ahler.
\end{conjecture}

The assumption $c\ne0$ is necessary. Indeed, the standard metrics on
isosceles Hopf manifolds satisfy $\MC_{\alpha,\beta}\equiv0$ when
$n\alpha+\beta=0$ (see \cite[Section 2]{CT}).
The second author \cite[Theorem 1.4]{TangM} proved Conjecture~\ref{conj-Tang}
in complex dimension two.

There are four ways to contract the Chern curvature tensor to
obtain a Ricci tensor $\Ric^{(k)}$, $1\leq k\leq4$, with
$\Ric^{(1)}=\Ric$ (see Section~\ref{sec-pre}). They coincide for
a K\"ahler metric. Can they be used interchangeably in
Conjecture~\ref{conj-Tang}? W.~Chen and the second author \cite{CT}
introduced the \emph{$k$th-mixed curvature}
\begin{equation}\label{intro-mixed}
 \MC^{(k)}_{\alpha,\beta}(X)=\frac{\alpha}{|X|_g^2}\Ric^{(k)}(X,\bar X)+\beta H(X),
 \qquad 0\ne X\in T^{1,0}M,
\end{equation}
and proposed the following generalization of Conjecture~\ref{conj-Tang}.
Hereafter $\alpha,\beta\in\R$ and $\beta\ne0$. For $k=3,4$ we
require constancy of the full expression in \eqref{intro-mixed},
without taking its real part.

\Needspace{4\baselineskip}
\begin{conjecture}[{\cite[Conjecture 1.3]{CT}}]\label{conj-CT}
Let $(M^n,g)$ be a compact Hermitian manifold with $n\geq2$. If
$\MC^{(k)}_{\alpha,\beta}\equiv c$ for some $k\in\{1,2,3,4\}$
and some nonzero constant $c$, then $g$ is K\"ahler.
\end{conjecture}

On a compact Hermitian surface all four choices give the same
answer. Indeed, W.~Chen and the second author \cite[Theorem 1.1]{CT} showed
that such a surface is self-dual if $\MC^{(k)}_{\alpha,\beta}$ is constant. By the classification of Apostolov--Davidov--Mu\v{s}karov
\cite[Theorem~$1'$]{ADM}, such a surface is locally conformally
K\"ahler. Since Tang--Wang \cite[Theorem 1.4]{TW} established
Conjecture~\ref{conj-CT} for compact locally conformally K\"ahler
manifolds in all dimensions, the conjecture follows on surfaces
for every $k$.

Does this agreement persist in higher dimensions?

\Needspace{11\baselineskip}
\subsection{Main results}
In this paper, we prove Conjecture~\ref{conj-Tang} in all dimensions.
For Conjecture~\ref{conj-CT}, the choice of the Ricci contraction
turns out to be essential.

\begin{theorem}\label{main}
Let $(M^n,g)$ be a compact Hermitian manifold with $n\geq3$. Assume that
\[
 \MC^{(k)}_{\alpha,\beta}\equiv c
\]
for some $k\in\{1,3,4\}$, where $\alpha,\beta\in\R$, $\beta\ne0$ and
$c$ is a nonzero constant. Then $g$ is K\"ahler.
\end{theorem}

Together with the surface case, Theorem~\ref{main} proves
Conjecture~\ref{conj-CT} for $k=1,3,4$ in every complex dimension
$n\geq2$.

\Needspace{7\baselineskip}
For $k=2$, the conclusion already fails in complex dimension three.
In fact, we obtain the following family of examples.

\begin{theorem}\label{example}
For every integer $m\geq1$ there exists a compact complex manifold $M$
of dimension $2m+1$ which does not admit any K\"ahler metric, but
carries a Hermitian metric $g$ satisfying
\[
                  \MC^{(2)}_{1,m}\equiv 2m.
\]
\end{theorem}

For $m=1$ this gives a compact non-K\"ahler threefold with
$\Ric^{(2)}(X,\bar X)+H(X)=2$ for every unit vector $X$.
Thus the conclusion of \cite[Theorem 1.2]{CT} for surfaces fails
in every odd complex dimension at least three.

The role of the contraction is particularly clear in this family.
On the elliptic bundle of Section~\ref{sec-ex}, let $b$ be the squared
length of the vertical component of a unit vector $X$. Keeping both
the metric and the coefficients fixed, we obtain
\[
 \MC^{(k)}_{1,m}(X)=
 \begin{cases}
  (2m+1)(1-b),& k=1,3,4,\\
  2m,& k=2.
 \end{cases}
\]
Only the second contraction cancels the dependence of $mH(X)$
on the direction of $X$.

\Needspace{10\baselineskip}
\subsection{Previous work}\label{sec-history}
We briefly recall the results most closely related to
Theorems~\ref{main} and \ref{example}. We use \emph{pointwise
constant} for a curvature which is independent of the direction
at each point but may vary from point to point.

\Needspace{5\baselineskip}
\subsubsection{Constant Chern holomorphic sectional curvature}
As early as 1977, Wong \cite[p.~60]{Wong77} stated the nonzero
case without proof or a compactness assumption. He later asked
whether the universal cover of a compact Hermitian manifold with
constant negative holomorphic sectional curvature is biholomorphic
to the unit ball \cite{Wong91}.

On compact Hermitian surfaces, Balas--Gauduchon \cite{BG} proved
the K\"ahlerness of the metric when $H\equiv c\leq0$ (see also
Balas \cite{Balas}). Apostolov--Davidov--Mu\v{s}karov
\cite[Theorem 2]{ADM} settled the surface problem, including the
positive case, by their classification of compact self-dual
Hermitian surfaces. For the history of this problem see
Zheng \cite[Section 3]{ZhengS} and Angella \cite{Angella}.

For compact threefolds, Ma--Nie \cite{MN} considered normal balanced
metrics with $c\leq0$, and Chen--Li \cite[Theorem 1.1]{CLi} removed
the normality assumption. Qin--Tian proved the nonzero case on
compact threefolds
(version 2 of \cite{QT1}).
Chen--Zheng \cite[Theorem 1 and Corollary 2]{CZ3}
then proved Chern flatness for $c=0$, completing the threefold
case. Qin--Tian gave a variant of their proof in
version 4, Theorem C(2)
and Section 7 of \cite{QT1}.

In \cite[Theorems C and D]{QT1}, Qin--Tian proved a
local theorem for $c\ne0$ on threefolds and on balanced fourfolds,
as well as higher dimensional criteria involving the Chern torsion
and curvature. In arbitrary dimension, Qin--Tian
\cite[Corollary 1.2]{QT2} obtained the negative case by first
proving projectivity, thereby answering Wong's question.
Wang--Zheng \cite{WZ} approached the nonzero case through the
geometry of geodesic triangles on the complexification of $M$.
We shall explain in Section~\ref{sec-ideas} why the presence of
the Ricci term requires a further analysis of these triangles.

The case $c=0$ deserves special attention here. Chen--Chen--Nie
\cite{CCN} constructed complete noncompact examples with $H\equiv0$
and nonvanishing Chern curvature. Qin--Tian \cite[Theorem E]{QT1}
constructed compact balanced examples in every complex dimension
$n\geq7$ for which
\[
 H\equiv0,\qquad \Ric^{(k)}=0\quad(1\leq k\leq4),\qquad R\not\equiv0.
\]
Thus all four mixed curvatures vanish simultaneously for every
choice of the coefficients. In particular, even this stronger
vanishing condition does not imply Chern flatness. For the question of Chern flatness
when $H\equiv0$ in dimensions four through six, see \cite[p.~2]{WZ}, and for the
classification of compact Chern flat manifolds see Boothby
\cite{Boothby}.

\Needspace{5\baselineskip}
\subsubsection{Special classes of Hermitian metrics}
Several classes of metrics played a role in the constant holomorphic
sectional curvature problem. Davidov--Grantcharov--Mu\v{s}karov
\cite[Proposition 3]{DGM} studied the natural metrics on twistor
spaces of oriented Riemannian four-manifolds. Tang \cite{TangKL}
treated Chern K\"ahler-like metrics for $c\ne0$, and Rao--Zheng
\cite[Theorem 1]{RZ} treated Bismut K\"ahler-like metrics.
For compact locally conformally K\"ahler (LCK) manifolds,
Chen--Chen--Nie \cite{CCN} proved the result for $c\leq0$ and
Huang--Wan \cite[Theorem 1.2]{HuangWan} removed the sign restriction.
Chen--Li \cite[Theorem 1.2]{CLi} also obtained the conclusion for
pointwise constant Chern holomorphic sectional curvature on compact
LCK manifolds.

For the structure of Hermitian metrics with parallel Bismut torsion
(BTP), see Zhao--Zheng \cite{ZhaoBTP,ZhaoThree}. Chen--Zheng
\cite{CZbtp} treated nonbalanced BTP manifolds and balanced BTP
threefolds, and Wang--Zheng \cite{WZ4} treated compact balanced BTP fourfolds.
For balanced BTP metrics in arbitrary dimension, H.~Wang
\cite[Theorem 1.2]{WangH} proved the result for $c\ne0$ and
Wang--Zheng \cite[Theorem 2]{WZbtp} independently treated all $c$,
both without assuming compactness.

For left-invariant Hermitian metrics, constancy implies $c=0$
and Chern flatness on complex nilmanifolds \cite{LZ1}, solvmanifolds
with complex commutator \cite{HZ}, almost abelian groups \cite{LZ2}
and compact two-step solvmanifolds \cite[Theorem 1.1]{GG}.
Li--Zheng \cite{LZ2} also treated Lie algebras with a $J$-invariant
abelian ideal of real codimension two. In the unimodular case,
Chen--Zheng \cite[Theorem 1]{CZab} removed the $J$-invariance
assumption. For compact Lie algebras, J.~Li \cite[Theorem 1.1]{LiJ}
further proved that the Lie algebra must be abelian.

Another approach is to impose a condition on the underlying complex
manifold. On a compact complex manifold admitting a K\"ahler metric,
Broder--Tang \cite{BT} and Tang \cite[Theorem 1.5]{TangRBC} treated
pluriclosed metrics with $c=0$ and $c<0$, respectively. Without
the pluriclosed assumption, Tang \cite{TangNP} proved that
$H\equiv0$ implies $c_1(M)=0$ in real cohomology in this setting.
For compact manifolds in Fujiki's class $\mathcal C$, Qin--Tian
\cite[Theorem B]{QT1} proved that the given Hermitian metric is
K\"ahler whenever $H$ is a nonpositive constant.

For the related question of constant real bisectional curvature
introduced by Yang--Zheng \cite{YZ}, see Zhou--Zheng \cite{ZhouZ},
Broder--Tang \cite{BT} and Tang \cite[Theorem 1.4]{TangRBC}.
For the Levi-Civita connection on surfaces see Sato--Sekigawa
\cite{SS}. For the Strominger and Gauduchon connections on surfaces
see Chen--Zheng \cite{CZstrom} and Chen--Nie \cite{CN}, respectively.
We refer to \cite{CZcanon,CZlck,CZpar} for related results in higher
dimensions.

\Needspace{5\baselineskip}
\subsubsection{Constant mixed curvature}
Much of the work on mixed curvature concerns sign conditions on
K\"ahler manifolds. For results on projectivity, vanishing theorems
and rational connectedness see
\cite{BTo,CLT,CLZ,Mat1,Mat2,Ni1,TangQP,Yang,ZZ}.
Extending the results of Wu--Yau \cite{WY} and Tosatti--Yang
\cite{TY}, Chu--Lee--Tam \cite[Theorem 1.1(b)]{CLT} proved that
$K_M$ is ample if $\MC_{\alpha,\beta}<0$ for some $\alpha\geq0$
and $\beta>0$. For the quasi-negative case with $\alpha,\beta>0$
see \cite[Theorem 1.3]{ZhangS}.

For the first mixed curvature on compact Hermitian surfaces,
Tang \cite[Theorems 1.4 and 1.5]{TangM} proved that constancy implies
the K\"ahlerness of the metric unless both $c=0$ and $2\alpha+\beta=0$.
If $2\alpha+\beta\ne0$, pointwise constancy suffices. In higher
dimensions, Tang \cite[Theorems 1.6 and 1.7]{TangM} obtained partial
results for compact LCK metrics under sign conditions and proved
Conjecture~\ref{conj-Tang} for Chern K\"ahler-like metrics when
$(n+2)\alpha+4\beta\ne0$.

Chen--Zheng \cite[Theorems 1 and 2]{CZmix} proved that constant
mixed curvature with $\beta\ne0$ implies Chern flatness for several
classes of Lie--Hermitian manifolds. These include complex
nilmanifolds, solvmanifolds with complex commutator, unimodular
almost abelian Lie algebras and unimodular Lie algebras with a
$J$-invariant abelian ideal of real codimension two. They also
treated the case in which $\mathfrak g'+J\mathfrak g'$ is nilpotent,
where $\mathfrak g'=[\mathfrak g,\mathfrak g]$. For compact BTP
manifolds they verified Conjecture~\ref{conj-Tang} in the nonbalanced
case and in the balanced three-dimensional case
\cite[Theorems 3 and 4]{CZmix}.

Guo--Zhang \cite[Theorem 1.1]{GZ1} showed that on the complete flag
manifold $\mathrm{SU}(m)/T^{m-1}$, $m\ge3$, with its standard complex
structure, no $\mathrm{SU}(m)$-invariant Hermitian metric has constant
mixed curvature with $\beta\ne0$, even for $c=0$.
For nonabelian unimodular two-step solvable Lie algebras, they proved
that constancy with $\alpha\beta\ne0$ forces the commutator to be
$J$-invariant and the metric to be Chern flat
\cite[Theorem 5.1]{GZ3}. For mixed curvatures of the Levi-Civita and
Bismut connections see \cite[Theorems 1--2 and Remark 1]{GZ2}.

\Needspace{5\baselineskip}
\subsubsection{The four Chern Ricci contractions}
Two results are particularly relevant to Theorem~\ref{example}.
W.~Chen and the second author \cite[Theorem 1.2]{CT} showed that a compact Hermitian
surface with constant second mixed curvature is K\"ahler even if
$c=0$. Tang--Wang \cite[Theorem 1.4 and Corollary 1.5]{TW}
obtained the same conclusion for compact LCK manifolds in arbitrary
dimension. More generally, writing
\[
  \varepsilon_1=n\alpha+\beta,\qquad
  \varepsilon_2=\beta,\qquad
  \varepsilon_3=\varepsilon_4=\alpha+\beta,
\]
their result for compact LCK manifolds requires only that $c\ne0$
or $\varepsilon_k\ne0$. Thus the examples in Theorem~\ref{example}
also show why the LCK assumption matters for the second curvature.

These parameters occur again in the conformal problem.
Guo--Zhang \cite[Theorems 1.4 and 1.5]{GZ3} proved that two conformal
metrics of pointwise constant $k$th-mixed curvature for the same
coefficients on a compact connected complex manifold differ by a
constant factor if $\varepsilon_k\ne0$. When $\varepsilon_k=0$,
pointwise constancy is conformally invariant. They also studied
the conformal classes of the examples in \cite[Theorem E]{QT1}.

Two further parameter conditions have different geometric meanings.
On the line $(n+1)\alpha+2\beta=0$, W.~Chen and the second author
\cite[Theorem 1.3]{CT} proved that $c=0$ implies that $g$ is
balanced. Tang--Wang \cite[Theorem 1.6]{TW} related $c$ on this
line to the integral of the squared norm of the torsion form.
For the metrics in Theorem~\ref{example}, the pair $(1,-(m+1))$
lies on this line since $n=2m+1$. The computation in
Section~\ref{sec-ex} gives $\MC^{(k)}_{1,-(m+1)}\equiv0$
for $k=1,3,4$.

Once $g$ is K\"ahler the relevant coefficient
is $(n+2)\alpha+4\beta$. W.~Chen and the second author \cite[Proposition 3.1]{CT}
proved that a compact K\"ahler manifold of constant mixed curvature
has constant holomorphic sectional curvature when $\alpha\beta\ne0$,
$(n+1)\alpha+2\beta\ne0$ and $(n+2)\alpha+4\beta\ne0$.
Tang--Wang \cite[Theorem 1.7]{TW} removed the condition
$(n+1)\alpha+2\beta\ne0$ and treated the case $(n+2)\alpha+4\beta=0$.
Consequently, the metrics in Theorem~\ref{main} have constant
holomorphic sectional curvature if $(n+2)\alpha+4\beta\ne0$.
If $(n+2)\alpha+4\beta=0$, they are
Bochner--K\"ahler metrics of constant scalar curvature and are
locally symmetric by compactness.

\Needspace{9\baselineskip}
\subsection{Main ideas of the proofs}\label{sec-ideas}
We first outline the proof of Theorem~\ref{main}. Following
Wang--Zheng \cite{WZ}, we study the Chern torsion $T$ by means of
geodesic triangles. In the case of constant holomorphic sectional
curvature, a global argument excludes all proper invariant subspaces
of the curvature tensor used in the triangle identity
\cite[Proposition A.1]{WZ}. In our setting the Ricci term contributes to the integral
identity used in that argument. We can still exclude invariant
lines, but higher dimensional subspaces require a separate
analysis of the first variations of the triangles.

The proof consists of four steps.
\begin{enumerate}
\item We show that the triangle identity applies to the mixed
curvature equation and reduce K\"ahlerness to an identity for
$T$ and its first derivative.
\item Assuming $g$ is not K\"ahler, we show that the square of
the first variation determines both vector coefficients for a
general two-plane. In dimension three this gives a contradiction.
\item For $n\geq4$, we compare triangles with a common side.
This yields either an invariant subbundle of rank three or an
invariant subbundle of higher rank on which the tensor in the triangle
identity has a prescribed form.
\item We exclude the prescribed form first. We then use the
first variations to treat an arbitrary invariant subbundle of
rank three.
\end{enumerate}

\smallskip
\noindent\emph{Step 1. From the curvature equation to a torsion identity.}
By \cite{WZ} we may assume $\alpha\ne0$. Put $a=\alpha/\beta$,
$d=c/\beta$, $V=T^{1,0}M$ and $D=\nabla^{1,0}$, where $\nabla$
is the Chern connection. We write $T_x y=T(x,y)$ and
$\eta(x)=\tr T_x$. The first point is that $\ii\Ric^{(k)}$ is
a real closed $(1,1)$-form. This is automatic for $k=1$.
For $k=3,4$, the third and fourth contractions have the same
trace and are adjoint to each other. Their common trace is real,
so summing the curvature equation over a unitary basis gives
$d\in\R$. Thus $\Ric^{(k)}(x,\bar x)$ is real for every $x$,
and polarization shows that $\Ric^{(k)}$ is Hermitian. Consequently,
\[
          \Ric^{(3)}=\Ric^{(4)}=\Ric^{(1)}-\dbar\eta .
\]
This gives $\dbar$-closedness, and conjugation gives
$\partial$-closedness.

We symmetrize $R+a\Ric^{(k)}\otimes g$ in the two antiholomorphic
indices, raise these indices and divide by $d$. The resulting map
$L:V\otimes V\to S^2V$ satisfies $L(x,x)=x^2$, where
$xy=(x\otimes y+y\otimes x)/2$. We call a nonzero proper subspace $I$ of a
fibre of $V$ \emph{invariant} if $L(I,V)\subset S^2I$.
After proving real analyticity, we complexify the metric and
hold the antiholomorphic coordinates fixed. On each such slice
$D$ is flat. The closedness proved above ensures that for each
parallel $y$ the one-form $L(\cdot,y)$ has a local potential in a
parallel frame. This allows us to apply the triangle identity
of \cite{WZ}.

Our aim is to prove
\[
                 \Jc_{xy}:=(D_xT)(x,y)+2T_x^2y=0.
\]
It suffices to prove it on a nonempty open subset of $M$.
Indeed, by real analyticity $\Jc$ then vanishes everywhere.
Where $T\ne0$ and the rank $r$ of $T_x$ for general $x$ is
locally constant, \cite[Lemma C.2]{WZ} expresses $T$ in terms
of a projection onto $\im T$ and the form $\mu=\eta/r$.
We compare the equation induced on the quotient by
$\rad T=\{v:T(v,V)=0\}$ with the equation obtained by commuting
the mixed derivatives of $\mu$. The two equations involve the
Ricci tensor with different coefficients. Combining them with the
trace of $L$ gives $\rad T=0$ and hence $r=n-1$
(Lemmas~\ref{mixed-der} and~\ref{no-rad}). Thus
$T(x,y)=\mu(x)y-\mu(y)x$ with $\mu=\eta/(n-1)$.
Since $n\geq3$, this makes $g$ locally conformally K\"ahler.
The conclusion follows from \cite[Theorem 1.4]{TW}.

\Needspace{7\baselineskip}
\smallskip
\noindent\emph{Step 2. Recovering the two coefficients.}
Suppose from now on that $g$ is not K\"ahler. On a slice, take
a small geodesic triangle with initial velocities $tx$ and $sy$
at a vertex $o$. In a parallel frame the sum $\Delta(t,s)$ of the
oriented side vectors need not vanish. With the orientation of
Lemma~\ref{triangle}, set
\[
   w=w_x(t)y=-\partial_s\Delta(t,0),\qquad v=T(x,y).
\]
Write $L_x=L(\cdot,x)$ and $P=\Span\{x,y\}$. The first variation
of the triangle gives
\[
 w=\tfrac t2v+O(t^2),\qquad
 w^2=L_x u+L_y\big(\tfrac t2v-w\big)
\]
for some $u\in V$. Thus $w$ detects the torsion to first order.
To recover both vector coefficients from $w^2$, we need
$L:V\otimes P\to S^2V$ to be injective for a general two-plane
$P$ at a general point.

Suppose injectivity fails for general $P$ on an open set.
As $x,y$ vary, the coefficients of the relations between $L_x$
and $L_y$ span a space $I$ with $L(I,V)=S^2I$. If $I\ne V$,
we obtain an invariant subbundle. For codimension at least two,
a comparison of Dolbeault classes gives
\[
                 \int_M\det W_I\,\omega^n=0,
\]
where $W_I$ is the contraction of $L|_{I\otimes I}$ in $I$
(Lemma~\ref{det}). For a line, $L(x,x)=x^2$ gives $\det W_I=1$,
a contradiction. In higher rank we have no sign for the determinant,
and the identity does not cover hyperplanes. We must therefore
analyse the relations between $L_x$ and $L_y$ even when $I$ is proper.

After treating invariant two-planes, we distinguish two cases
according to how the relation depends on $x,y$. In the first
case it gives a symmetry of $L$ which implies $\Jc=0$. In the
second, $I$ is a hyperplane and the relation determines all
entries of $L$ in a suitable frame. If $\eta$ had no zero,
this frame would yield a global vector field of divergence $-4$,
contrary to compactness. At a zero of $\eta$ the torsion vanishes. Evaluating
\eqref{L} there gives an entry of $L$ incompatible with
\eqref{shift-table}. This proves injectivity.

When $n=3$, both $V\otimes P$ and $S^2V$ have dimension six.
We may also choose $P$ so that $v\notin P$, by
Lemma~\ref{Jzero}. Applying \cite[Theorem 5.1]{WZ} on the slice
through each point of a real open set now gives $\Jc=0$ there,
a contradiction.

\smallskip
\noindent\emph{Step 3. Comparing triangles with a common side.}
Let $n\geq4$. By Step~1 we can choose a real point where
$\Jc\ne0$. We work on slices of a product neighbourhood of this
point on which $\Jc$ is nowhere zero.
For a general $P$ denote by $\varsp_P$ the span
of $w_x(t)y$ as the ordered basis $x,y$ of $P$ and $t$ vary.
We prove $\rk T_x\geq2$ for general $x$. The argument of
\cite[Section 8]{WZ} then gives $\dim\varsp_P=3$.
For any invariant subbundle $I$, the torsion takes values in $I$.
Hence the sum of the oriented side vectors vanishes modulo $I$.
Reducing the differential equation for the first variation
modulo $I$, we show that both vector coefficients in the
triangle identity lie in $I$ as well. Thus
\[
             \varsp_P\subset I,\qquad S^2\varsp_P\subset L(I,P).
\]

Suppose there is no invariant three-plane. By moving the vertex
along a common side and varying the initial plane, we prove the
stronger equality $L(\varsp_P,P)=S^2\varsp_P$. Fixing $x$, we
intersect the spaces $\varsp_{\Span\{x,y\}}$ over general $y$.
As $x$ varies, these intersections have a common line $\C e$
and span an invariant subbundle $I$ of rank at least four.
For a suitable projection $Q_0:V\to I$, we obtain
\[
       L(i,x)\equiv i Q_0x\pmod{eI}\qquad(i\in I,\ x\in V).
\]
Lemma~\ref{model} also specifies the possible terms in
$eI=\{ej:j\in I\}$. These terms are needed in the next step.

\smallskip
\noindent\emph{Step 4. The restriction of $L$ to an invariant subbundle.}
We first treat the formula in Lemma~\ref{model}. Differentiating
it by means of \eqref{transport}, we obtain a parallel complement
$N$ to $I$ on the slice. We show that $T(I,N)=L(I,N)=0$. The square
identity \eqref{square} now gives $T(N,N)=0$, and the first
Bianchi identity \eqref{cyc} gives $D_NT=0$. Thus it suffices to compute
$\Jc$ on $I$, where the formula for the torsion gives $\Jc=0$.
This contradicts our choice of neighbourhood. The argument also
works in rank three.

It remains to exclude an arbitrary invariant subbundle $I$ of
rank three. By Step~2 and a dimension count,
\[
          L:I\otimes P\longrightarrow S^2I
\]
is an isomorphism for a general two-plane $P$ in $V$. Its
determinant, however, could vanish on every plane contained in
$I$. Thus we cannot apply the three-dimensional argument directly
on a leaf of $I$.

Instead we fix the first argument of $L$ and put $W_b=L(b,V)$
for $b\in I$. By Step~3, $\varsp_P=I$. For general $x$,
Lemma~\ref{common} gives a direction $[u]$ in the projective closure
of the first variation directions with $u^2\in L(V,x)$. The isomorphism above and
injectivity on $V\otimes P$ imply that $u^2=L(b,x)$ for some
$b\in I$. We can thus study the pairs $([u],[b])$ satisfying
$[u^2]=[L(b,x)]$. There are only finitely many such pairs for
general $[x]$, and we choose a local holomorphic branch of this
relation. Comparing the fibres
for fixed $x$ and for fixed $b$, we show that the directions
$[b]$ fill an open subset of $\PP I$ and that $\dim W_b$ is
either three or four for general $b$ (Lemma~\ref{first-rank}).

If $\dim W_b=3$ for general $b$, then $W_b=L(b,I)$. We compare
the kernels $N_b=\ker L(b,\cdot)$ as $b$ varies. A common kernel
would give a splitting excluded by Lemma~\ref{zero}. If the
kernels vary, the torsion identities force either $\rk T_x\leq1$
for general $x$ or a nonzero kernel of $L$ on $I\otimes P$ for
every two-plane $P$. Both contradict the preceding steps.

If $\dim W_b=4$, then $W_b$ contains $S^2U_b$ for a unique
two-plane $U_b\subset I$. A degree estimate gives
$U_b=\ker(Hb)$ for a linear map $H:I\to I^*$. We show that the
form $B(b,i)=(Hb)(i)$ is alternating. Its kernel is a line
$\C e$. Passing to $I/\C e$, we find that either the first
variations span at most a two-plane, contradicting
$\varsp_P=I$, or $L$ has the form of Lemma~\ref{model} in
rank three. This completes the proof of Theorem~\ref{main}.

\smallskip
\noindent\emph{The counterexamples.}
To prove Theorem~\ref{example} we take an elliptic bundle over
$\CP^m\times\CP^m$. The two factors have the same dimension and
enter the curvature of the defining line bundle with opposite signs.
For a unit vector $X$ with squared vertical length $b$, we obtain
$H(X)=1-b$ and $\Ric^{(2)}(X,\bar X)=m(1+b)$. Thus the second
Ricci term cancels the variation of $mH(X)$. The second Chern Ricci form
is not closed, so the first step of the rigidity proof fails here.

\smallskip
\noindent\emph{Organization of the paper.}
In Section~\ref{sec-pre} we derive the identities for the mixed
curvature equation and prove the torsion criterion.
In Section~\ref{sec-columns} we establish injectivity on a general
two-plane and settle the three-dimensional case.
Section~\ref{sec-rays} studies the first variations of geodesic
triangles and determines the possible restrictions of $L$ to an
invariant subbundle. In Section~\ref{sec-proof} we exclude these
possibilities and complete the proof of Theorem~\ref{main}.
Section~\ref{sec-ex} is devoted to the construction and curvature
computation in Theorem~\ref{example}.

\section{The mixed curvature equation}\label{sec-pre}
\subsection{Curvature and torsion identities}
Let $\nabla$ be the Chern connection of $(M^n,g)$. We use the conventions
of W.~Chen and Tang \cite[Section 2]{CT}. In local holomorphic coordinates
$(z_1,\ldots,z_n)$ we have
\begin{equation}\label{chern}
\begin{aligned}
 &\omega=\ii\,g_{i\bar j}\,\dd z_i\wedge\dd\bar z_j,\qquad
 \Gamma^k_{ij}=g^{k\bar l}\partial_i g_{j\bar l},\qquad
 T^k_{ij}=\Gamma^k_{ij}-\Gamma^k_{ji},\\[3pt]
 &R_{i\bar j k\bar l}=-\partial_i\partial_{\bar j}g_{k\bar l}
      +g^{p\bar q}\partial_i g_{k\bar q}\partial_{\bar j}g_{p\bar l}.
\end{aligned}
\end{equation}
Here and below repeated indices are summed unless otherwise specified.
The four Chern Ricci curvatures are given by
\[
\begin{array}{ll}
 \Ric^{(1)}_{i\bar j}=g^{k\bar l}R_{i\bar j k\bar l},
 &\Ric^{(2)}_{k\bar l}=g^{i\bar j}R_{i\bar j k\bar l},\\
 \Ric^{(3)}_{i\bar l}=g^{k\bar j}R_{i\bar j k\bar l},
 &\Ric^{(4)}_{k\bar j}=g^{i\bar l}R_{i\bar j k\bar l}.
\end{array}
\]
Put $V=T^{1,0}M$ and write $\nabla=D+\nabla''$ with
$D=\nabla'=\nabla^{1,0}$ and $\nabla''=\nabla^{0,1}$.
Let $T_x y=T(x,y)$ and
$\eta=\eta_i\dd z_i$, where $\eta_i=\sum_jT^j_{ij}$. We use the
Hermitian product $\langle x,y\rangle=g(x,\bar y)$, linear in $x$.
The same letter $V$ will denote a fibre when the base point is fixed.
Write $xy=(x\otimes y+y\otimes x)/2\in S^2V$ and $x^2=xx$.
We give $S^2V$ the inner product induced by $V\otimes V$. Thus
$\langle xy,zw\rangle=(\langle x,z\rangle\langle y,w\rangle+
\langle x,w\rangle\langle y,z\rangle)/2$.
For subspaces, $AB$ denotes the span of all $ab$ with $a\in A$,
$b\in B$. Similarly, $T(A,B)$ and $L(A,B)$ denote linear spans.
In particular $\im T$ is the image of the linear map on $\Lambda^2V$.

We shall use the following two known results.
\begin{lemma}[{\cite[Main Theorem]{WZ}}]\label{lem-WZ}
A compact Hermitian manifold of nonzero constant Chern holomorphic
sectional curvature is K\"ahler.
\end{lemma}
\begin{lemma}[{\cite[Theorem 1.4]{TW}}]\label{lem-TW}
Let $(M^n,g)$ be a compact locally conformally K\"ahler manifold, $n\geq2$.
If $\MC^{(k)}_{\alpha,\beta}\equiv c$ with $\beta c\ne0$, then $g$ is
K\"ahler.
\end{lemma}

In Sections~\ref{sec-pre}--\ref{sec-proof} we assume the hypotheses of
Theorem~\ref{main}. We may suppose $M$ connected and, by
Lemma~\ref{lem-WZ}, $\alpha\ne0$. Put $a=\alpha/\beta$ and
$d=c/\beta$. Equation~\eqref{intro-mixed} becomes
\begin{equation}\label{eq}
 R(x,\bar x,x,\bar x)+a\Ric^{(k)}(x,\bar x)|x|^2=d|x|^4 .
\end{equation}
The traces of $\Ric^{(3)}$ and $\Ric^{(4)}$ are equal by a change of
summation indices and conjugate by the Hermitian symmetry of $R$.
Summing \eqref{eq} on a unitary basis thus shows that $d$ is real.
Polarizing \eqref{eq} without taking real parts, we obtain
\[
 \begin{aligned}
 &R_{i\bar j p\bar q}+R_{p\bar j i\bar q}
      +R_{i\bar q p\bar j}+R_{p\bar q i\bar j}\\
&\quad+a\big(\Ric^{(k)}_{i\bar j}g_{p\bar q}+\Ric^{(k)}_{p\bar j}g_{i\bar q}
             +\Ric^{(k)}_{i\bar q}g_{p\bar j}+\Ric^{(k)}_{p\bar q}g_{i\bar j}\big)\\
 &=2d\big(g_{i\bar j}g_{p\bar q}+g_{i\bar q}g_{p\bar j}\big).
 \end{aligned}
\]

For an endomorphism $A$ let $A^\flat(x,\bar y)=\langle Ax,y\rangle$.
We identify $A^\flat$ with $A^\flat_{i\bar j}\,\dd z_i\wedge
\dd\bar z_j$ when discussing closedness. Thus $\ii A^\flat$ is real
if $A$ is Hermitian.
Define $\Pi$ and $U$ by
\[
        \Pi^\flat=\frac{a}{2d}\Ric^{(k)},\qquad
        U^\flat(x,\bar y)=(\nabla_{\bar y}\eta)(x).
\]
In particular, $U^\flat$ is $\dbar$-exact as a $V^*$-valued $(0,1)$-form.
Let $L:V\otimes V\longrightarrow S^2V$ be given by
\begin{equation}\label{def-L}
 \langle L(x,y),zw\rangle=
 \frac{R(x,\bar z,y,\bar w)+R(x,\bar w,y,\bar z)}{2d}
                  +2\langle(\Pi x)y,zw\rangle .
\end{equation}
Write $L_x=L(\cdot,x)$. For $\xi\in V^*$ put
$\iota_\xi(xy)=(\xi(x)y+\xi(y)x)/2$ and set
$Wx=\sum_j\iota_{e^j}L(x,e_j)$ in any frame with dual frame $\{e^j\}$.

\begin{lemma}\label{lem-L}
The tensor $\Pi^\flat$ is Hermitian and closed. For $k=3,4$ one has
$\Ric^{(3)}=\Ric^{(4)}$. Furthermore,
\begin{align}
 L(x,x)&=x^2,\qquad
 L(x,y)=xy+(\Pi x)y-(\Pi y)x-\frac1{2d}\Sym\nabla''T(x,y),
                                           \label{L}\\
 2(D_pL)(x,y)&=L(T(x,p),y)+L(T(x,y),p)+L(T(p,y),x),\label{transport}\\
 W&=h\Pi+\frac{\delta}{2d}U^*,\qquad
 h=n+1+\frac2a,\qquad
 \delta=\begin{cases}1,&k=1,\\-1,&k=3,4.\end{cases} \label{W}
\end{align}
Here the star denotes the Hermitian adjoint and
\[
 \langle\Sym\nabla''T(x,y),zw\rangle
 =\tfrac12\big\{\langle(\nabla_{\bar z}T)(x,y),w\rangle+
                 \langle(\nabla_{\bar w}T)(x,y),z\rangle\big\}.
\]
\end{lemma}
\begin{proof}
From \eqref{chern} we obtain
\[
 R_{i\bar j k\bar l}-R_{k\bar j i\bar l}
        =-g_{p\bar l}\nabla_{\bar j}T^p_{ik},\qquad
 \Ric^{(4)}=\Ric^{(1)}+U^\flat.
\]
As ordinary forms, $U^\flat=-\dbar\eta$ and
$\Ric^{(1)}=-\partial\dbar\log\det g$. Hence $\dbar\Ric^{(4)}=0$.
For $k=3,4$, since $a\ne0$ and $d$ is real, \eqref{eq} makes
$\Ric^{(k)}(x,\bar x)$ real for every $x$. By polarization,
$\Ric^{(k)}$ is Hermitian. Thus $\Ric^{(3)}=(\Ric^{(4)})^*$
implies $\Ric^{(3)}=\Ric^{(4)}$, and conjugation gives
$\partial\Ric^{(4)}=0$ as well. This proves the assertion about
$\Pi^\flat$. The polarized equation gives $L(x,x)=x^2$.
Taking the difference of the two orders of $x,y$ in \eqref{def-L}
now gives \eqref{L}.

Choose the frame dual under $g$ to the coordinate vector fields.
It is $D$-parallel. For a $D$-parallel vector field $y$,
$\partial(g_{k\bar b}y^k)=0$, whence
\[
 R_{i\bar j k\bar l}y^k
  =-\partial_i\big((g_{k\bar b}y^k)\overline{\Gamma^b_{jl}}\big).
\]
Together with $\partial\Pi^\flat=0$, this shows that the components
of the $S^2V$-valued $(1,0)$-form $L(\cdot,y)$ in this frame are
$\partial$-closed.
Thus $(D_pL)(x,y)-(D_xL)(p,y)=L(T(x,p),y)$. Using this equation
cyclically and the skew-symmetry of $D_pL$ in its last two arguments
gives \eqref{transport}. Finally the contraction in \eqref{def-L} yields
\[
 W^\flat=\frac{\Ric^{(1)}+\Ric^{(3)}}{2d}+(n+1)\Pi^\flat ,
\]
which gives \eqref{W} in both cases.
\end{proof}

For later use, set
\begin{equation}\label{def-J}
 \Jc_{xy}=(D_xT)(x,y)+2T_x^2y,\qquad
 v=T(x,y),\qquad \kappa_p=(D_pT)(x,y)+\tfrac12T(p,v).
\end{equation}
The order of $x,y$ in $v$ and $\kappa_p$ is fixed, even when $p=y$.
For $p\in\Span\{x,y\}$ this definition of $\kappa_p$ agrees with
\cite[Section 4.4]{WZ}, since on this plane
$T(T(p,x),y)+T(x,T(p,y))=T(p,v)$. We shall use
\begin{align}
 \sum_{\rm cyc}\big\{(D_pT)(x,y)+T(T(p,x),y)\big\}&=0,\label{cyc}\\
              L(\kappa_y,x)-L(\kappa_x,y)&=\tfrac32 v^2. \label{square}
\end{align}
The first identity follows from the Jacobi identity for
$D$-parallel fields, since $[x,y]=-T(x,y)$. The second is \cite[Lemma 4.6]{WZ}, whose proof
uses only flatness, $L(x,x)=x^2$ and \eqref{transport}. We shall
refer to \eqref{square} as the square identity. We also recall that
\begin{equation}\label{div}
 \divg_g Y=(\det g)^{-1}\partial_i\big((\det g)Y^i\big)
                =\tr(D_\bullet Y)+\eta(Y)
\end{equation}
for every smooth section $Y$ of $V$. Its integral against $\omega^n$ is zero.

\subsection{Real analyticity and holomorphic slices}
To apply the method of \cite{WZ}, we first need to complexify the
metric. In \cite[Section 6.2]{WZ} the principal symbol is injective.
Here it has a conformal kernel when $a=-1/n$ for $k=1$ or $a=-1$
for $k=3,4$. In these cases we first prove analyticity of the
conformal class and then use $d\ne0$ to recover the factor.
We use the following special case of the interior analytic regularity
theorem.
\begin{lemma}[{\cite[Section 6.7, (6.7.1)--(6.7.5), Theorem 6.7.6]{Mo}}]\label{morrey}
A smooth solution of a square real analytic system of order four is real
analytic in the interior if the linearization along the solution has
positive definite principal symbol for every nonzero real covector.
\end{lemma}
\begin{lemma}\label{analytic}
The coefficients of $g$ satisfying \eqref{eq} are real analytic in
local holomorphic coordinates.
\end{lemma}
\begin{proof}
We apply the argument of \cite[Section 6.2]{WZ} to the real and imaginary
parts of the polarized system \eqref{eq}. Let $\xi$ be the $(1,0)$-part
of a nonzero real covector and let $b$ be a Hermitian variation. Up to a
common nonzero factor the second order symbol on the diagonal is
\[
 |\xi(x)|^2 b(x,\bar x)+a|x|^2
 \begin{cases}
  |\xi(x)|^2\tr_g b, & k=1,\\
  \xi(x)b(\xi^\sharp,\bar x), & k=3,\\
  \overline{\xi(x)}b(x,\overline{\xi^\sharp}),& k=4 ,
 \end{cases}
 \qquad \langle x,\xi^\sharp\rangle=\xi(x).
\]
Suppose this expression is a multiple of $|x|^4$. Regard $x,\bar x$
as independent variables. The polynomial $|x|^2$ is irreducible since
its matrix has rank $n>1$, and is relatively prime to $|\xi(x)|^2$.
Consequently $b(x,\bar x)$ is divisible by $|x|^2$, so $b=\lambda g$.
Substitution shows that the symbol is injective except possibly when
$1+na=0$ for $k=1$, or $1+a=0$ for $k=3,4$.

For an injective symbol, write the equations in real components as
\[
 F=\sum_{|\gamma|=2}A_\gamma(g)\partial^\gamma g+B(g,\partial g)=0 .
\]
Applying the formal adjoint of the principal part with respect to
coordinate volume gives the square system
$\sum_{|\gamma|=2}\partial^\gamma(A_\gamma(g)^tF)=0$.
Since the matrices $A_\gamma$ depend only on $g$, its fourth order
symbol is $\sigma^*\sigma>0$, where $\sigma$ is the symbol of $F$.
Lemma~\ref{morrey} now applies with equation weights zero and unknown
weights four. For the normalization in \cite[(6.7.5)]{Mo}, subtract
the fourth Taylor polynomial at the centre and freeze the linear
part in the jet variables there. The new unknown has zero four-jet,
and the analytic remainder vanishes at the origin with no term
linear in the jet alone.

For the exceptional parameters write $g=e^f g_0$ in the chart with
$\det g_0=1$. Under this change the additional curvature term inside
the conformal factor is $-f_{i\bar j}(g_0)_{k\bar l}$. Its contribution
to the mixed curvature cancels, giving
\[
      H_{g_0}(x)+a\,\frac{\Ric^{(k)}_{g_0}(x,\bar x)}{|x|_{g_0}^2}
               =de^f .
\]
Multiply by $|x|_{g_0}^4$ and project the resulting polynomial
orthogonally off the complex line $\C |x|_{g_0}^4$, using a fixed
Hermitian inner product on the coefficient space. This projection
is real analytic in $g_0$. Use the trace-free Hermitian matrix
$\log g_0$ as unknown. The exponential and logarithm are inverse
real analytic maps here, and the tangent constraint is
$\tr_{g_0}b=0$. Thus the divisibility argument gives injectivity
even after projection. Apply the formal adjoint construction to
the real components of this projected system. Derivatives of the
projection do not affect the fourth order symbol, and it follows
that $g_0$ is analytic. Since $d\ne0$, evaluation at a fixed nonzero
coordinate vector recovers $e^f$ analytically.
\end{proof}

Complexify a coordinate ball by treating $z$ and $\bar z$ as independent
variables $z,\zeta$. On each slice $\zeta=\mathrm{constant}$, $D$ is a
flat holomorphic connection. We identify its parallel fields with a
fixed vector space $V$. By the closedness calculation in Lemma~\ref{lem-L}
there is locally a holomorphic map $\mathcal F$ to $\Hom(V,S^2V)$ such
that $\dd\mathcal F(x)y=L(x,y)$ for parallel $x,y$. Conversely,
\eqref{transport} gives the same closedness in a parallel frame. Thus
the results of \cite[Part I]{WZ} concerning potentials with prescribed
diagonal apply. Calculations involving only $D$, $L$ and $T$ in parallel
frames will be made on such slices. Calculations involving adjoints or
barred derivatives are made on the original manifold.

The word \emph{general} refers to the complement of a proper
algebraic subset in the vector or Grassmannian variables. In the
base we work on open sets of constant ranks. A polynomial identity
on a plane can be tested by expanding it in the coefficients of a
variable basis. Likewise, independence of holomorphic germs can be
detected by finitely many Taylor coefficients.

The real diagonal is a uniqueness set for holomorphic functions on
the complexification. In particular, a nonzero minor at a real point
remains nonzero on a smaller product neighbourhood. An identity on a
single slice, however, need not hold on the diagonal. Before applying
a global obstruction we shall establish the identity on a real open
set by varying the initial point.
On a slice a parallel leaf associated with a fixed
space $B$ means an integral manifold of the distribution
spanned by the parallel fields with values in $B$.

\subsection{Invariant subbundles}
We next consider the subspaces preserved by $L$. We call a nonzero
proper subspace $I\subset V$ invariant if
\begin{equation}\label{invar}
                         L(I,V)\subset S^2I .
\end{equation}
When we speak of a subspace $I_0\subset I$ invariant \emph{in $I$}, the
condition is $L(I_0,I)\subset S^2I_0$. The distinction will be important
when $\dim I=2,3$.

\begin{lemma}[{\rm cf.\ \cite[Lemmas A.3 and A.4]{WZ}}]\label{preserve}
For each dimension there is at most one invariant subspace at a given
point, and its existence locus is analytic. If these subspaces exist
on an open set, they form a subbundle $I$ satisfying
\begin{equation}\label{parallel}
                D_V I\subset I,\qquad T(V,V)\subset I.
\end{equation}
On $M$ the subbundle extends uniquely as a real analytic invariant
subbundle over the whole manifold. On a holomorphic slice it is parallel
and admits parallel leaves.
\end{lemma}
\begin{proof}
The arguments of \cite[Lemmas A.3 and A.4]{WZ} apply by
Lemmas~\ref{lem-L} and~\ref{analytic}. They use only the analyticity
of $L$, the identity $L(x,x)=x^2$ and \eqref{transport}.
To see also the assertion about the existence locus, write a nearby
subspace as a graph over $I$ and put $\pi:V\to V/I$. Projecting both
factors of the linearized equation for a graph $\sigma:I\to V/I$
gives $\bar L(\sigma u,\pi x)=0$, where $\bar L$ is induced on
the quotient. Taking $\pi x=\sigma u$ gives $\sigma=0$. Hence an
invertible minor determines an analytic candidate, and the remaining
equations define its existence locus. By uniqueness and compactness
of the Grassmannian this accounts for all nearby solutions. This
argument works equally well for holomorphic parameters.
On a slice, \eqref{parallel} implies that parallel fields in $I$
are closed under brackets. The leaves inherit \eqref{transport}
and \eqref{square} by restriction.
\end{proof}

We recall a linear algebra lemma. For a subspace $P$ put
$L_P=L(V,P)$, the image of $V\otimes P$, and $I_x=L(V,x)$.
\begin{lemma}[{\cite[Lemmas 8.1--8.3]{WZ}}]\label{gauss}
Let $L:V\otimes V\to S^2V$ be any complex linear map with
$L(x,x)=x^2$, where $\dim V=n$. In a unitary basis let
\[
        M_{ji}(z)=\langle e_i z,L(e_j,z)\rangle .
\]
For the standard complex Gaussian of density $\pi^{-n}e^{-|z|^2}$,
\[
        \mathbb E\det M(z)=2^{1-n}(2n-1)!/(n-1)! .
\]
For a general $r$-plane $P$ and a general complement $Q$,
$L_P+S^2 Q=S^2 V$. In particular,
\begin{equation}\label{dimension}
 \dim\ker(L|_{V\otimes P})+\dim(L_P\cap S^2Q)=\binom r2 .
\end{equation}
For general $x$, $L_x$ is injective and at most $n$
directions $[u]\in\PP V$ satisfy $u^2\in I_x$.
\end{lemma}

\subsection{An integral identity for invariant subbundles}
We explain how the Ricci term affects the argument of
\cite[Appendix A]{WZ}. The tensor corresponding to the symmetrized
curvature has two additional terms involving $\Pi$, as seen in
\eqref{hat} below. Their $\dbar$-closedness allows us to compare
Dolbeault classes. The conclusion we shall need is the integral
identity in Lemma~\ref{det}, for subbundles of codimension at least two.
Suppose that $I$ is an invariant subbundle of rank $m$. Put $K=I^\perp$
and $q=n-m$. By \eqref{parallel} and metric compatibility, $K$ is a
holomorphic subbundle. Write $\theta_Y(x)=\langle x,Y\rangle$, and denote
by $\theta B$ the tensor $(x,\bar Y)\mapsto\theta_Y(Bx)$. For $u$
holomorphic in $K$, $\theta u$ is $\dbar$-closed, since its exterior
derivative in barred directions pairs $u$ with $T(V,V)\subset I$.
Thus $\theta|_K$ is a $\dbar$-closed $(0,1)$-form with values in
$K^*$. We use Dolbeault classes, with all holomorphic arguments
viewed as bundle indices. In exterior products we identify
$(\theta B)(x,\bar Y)=\langle Bx,Y\rangle$ with the corresponding
$(1,1)$-form, in the order $\dd z_i\wedge\dd\bar z_j$.
In particular, for a section $\Psi$ of $V^*\otimes\End V$, we write
$\dbar_{\rm b}\Psi$ for the bundle derivative, with components
$\partial_{\bar j}\Psi_i$ in a holomorphic frame. Its associated
exterior form is $-\dbar_{\rm ext}(\Psi_i\,\dd z_i)$.
Here $\dbar_{\rm ext}$ denotes the exterior Dolbeault operator with
the induced holomorphic bundle structure.

Let $\widehat R$ be the average of $R$ in the two holomorphic arguments,
with the last index raised. It is the $(1,1)$-curvature of the connection
$\widehat\nabla=\nabla-T/2$ on $V$, whose $(0,1)$-part is $\dbar$.
In particular $\dbar\widehat R=0$. Set
\begin{equation}\label{hat}
 \cA(u,\bar Y)x=d^{-1}\widehat R(u,\bar Y)x+
                    \theta_Y(\Pi u)x+\theta_Y(\Pi x)u .
\end{equation}
The symmetry of $R$ under conjugation and \eqref{def-L} give
\begin{equation}\label{hat-L}
 \langle\cA(u,\bar Y)x,w\rangle=\langle ux,L(Y,w)\rangle .
\end{equation}
By closedness of $\Pi^\flat$ and \eqref{W},
\begin{equation}\label{class}
 \dbar\cA=0,\qquad \tr\cA=\theta W^*,\qquad
                  [\theta W^*]=h[\theta\Pi].
\end{equation}

\begin{lemma}\label{top}
For $H_n(A)$ the coefficient of $t^n$ in $\det(\Id-tA)^{-1}$, one has
\begin{equation}\label{top-eq}
            H_n(\ii\,\cA)=2^{-n}\binom{2n}{n}\omega^n .
\end{equation}
If $B:K\to K$ is holomorphic and $[\theta B]=0$, then $B$ is nilpotent.
\end{lemma}
\begin{proof}
Here the entries are even forms and multiplication is exterior
multiplication. As in \cite[Appendix A]{WZ}, Gaussian contraction gives
$\mathbb E(\bar z^t\cA z)^n=n! H_n(\cA)$. Indeed a cycle of length $j$
in a pairing gives $\tr(\cA^j)$, so the exponential generating function
is $\exp(\sum_{j\geq1}t^j\tr(\cA^j)/j)$. By \eqref{hat-L}, the coefficient
matrix of $\bar z^t\cA z$ is the transpose of $M$ in Lemma~\ref{gauss}.
Consequently
\[
 n! H_n(\ii\,\cA)=\mathbb E(\ii\,\bar z^t\cA z)^n
       =\mathbb E(\det M)\,\omega^n
       =2^{1-n}\frac{(2n-1)!}{(n-1)!}\omega^n.
\]
This proves \eqref{top-eq}. Its integral is unchanged when $\cA$ is
replaced by $\cA+\dbar_{\rm b}\Psi$. In fact let $P_n$ be the symmetric
polarization of $H_n$, and set $\cA_t=\cA+t\dbar_{\rm b}\Psi$.
Since $\dbar_{\rm ext}\cA_t=0$, the derivative of $H_n(\ii\cA_t)$ is
\[
  -n\dbar_{\rm ext}P_n(\ii\Psi,\ii\cA_t,\ldots,\ii\cA_t).
\]
The primitive is a global $(n,n-1)$-form by conjugation invariance of
$P_n$. Its exterior derivative integrates to zero by Stokes' theorem.

We now adapt \cite[Lemmas A.5 and A.6]{WZ}. The contraction
in Lemma A.5 will give \eqref{along} for $\cA$. In Lemma A.6
one changes the connection to make the top degree products of
curvature entries vanish. Here $\cA$ contains the two additional
terms in \eqref{hat}. We shall change its representative in
Dolbeault cohomology, using the integral just computed.
Define $C:\Lambda^2V\to S^2V$ and $G:K\otimes V\to\Lambda^2V$ by
\[
 C(x\wedge y)=2(L(x,y)-xy),\qquad
 G(u,x)=C^*(ux)-u\wedge x.
\]
We take the increasing exterior products of a unitary frame to be
orthonormal. From \eqref{parallel} and \eqref{transport},
$\im DC\subset S^2 I$. Thus $G$ is holomorphic. Indeed
$(\nabla_{\bar s}C^*)(ux)=(D_s C)^*(ux)=0$ for $u\in K$ because
$ux\perp S^2I$, and $K$ is holomorphic. For $i\in I$,
$C(y\wedge i)-2yi\in S^2I$. Pairing with $ux$ shows that $G(u,x)$
is orthogonal to $V\wedge I$, hence takes values in $\Lambda^2K$.
Writing $\iota_\xi(v\wedge w)=\xi(v)w-\xi(w)v$, we obtain
\begin{equation}\label{along}
 \cA(u,\bar Y)x=\theta_Y(u)x+\tfrac12\iota_{\theta_Y}G(u,x),
 \qquad G(u,w)-G(w,u)=-2u\wedge w\quad(u,w\in K).
\end{equation}
In the first formula $x$ is arbitrary. It follows by pairing with $w$
in \eqref{hat-L}.

The coefficients of the characteristic polynomial of $B$ are constant
by compactness. Suppose $\lambda\ne0$ is an eigenvalue. In the first
formula of \eqref{along} replace $\theta|_K$ by
$\theta|_K\circ(\Id-B/\lambda)$, including in the contraction with $G$.
Indeed, let $\xi\in\Gamma(K^*)$ satisfy $\dbar_{\rm b}\xi=\theta B$.
The change on $K\otimes V$ is $\dbar_{\rm b}\Psi$ with
\[
          \Psi(u)x=-\lambda^{-1}
             \{\xi(u)x+\tfrac12\iota_\xi G(u,x)\},
\]
since $G$ is holomorphic. Extend $\Psi$ by a smooth projection $V\to K$
in its first input and add $\dbar_{\rm b}\Psi$ to $\cA$. Restriction
commutes with $\dbar_{\rm b}$ since $K$ is holomorphic. No holomorphic
projection is needed here. At each point, in any product of $n$ entries contributing
to the top degree, $q$ holomorphic arguments must come from $K$. Their
antiholomorphic covectors now lie in a space of dimension at most
$q-1$. Hence the new top form vanishes, contradicting the invariance
of the positive integral in \eqref{top-eq}.
\end{proof}

Write $W_I=W|_I$ for the partial contraction on $I$. Indeed $WI\subset I$, since
in an adapted basis the summands $\iota_{e^j}L(i,e_j)$ with $e_j\in K$
vanish for $i\in I$. Thus $W_I$ is obtained by contracting $L|_{I\otimes I}$
inside $I$. In particular $\tr W_I=m(m+1)/2$ by polarization.

To obtain an integral identity for $\det W_I$, we first represent
$[\theta W^*]$ by a form whose top exterior power vanishes. To
pass from $\det W^*$ to $\det W_I$ we also need to control the
restriction of $W^*$ to $K$.
\begin{lemma}\label{split}
Suppose $q\geq2$. Then $\det(W^*|_K)$ is a nonzero constant,
$K$ is a holomorphic direct summand of $V$, and there exists
a holomorphic map $C_0:V\to K$ with $[\theta\Pi]=[\theta C_0]$.
\end{lemma}
\begin{proof}
Trace \eqref{along} in $x$. Since $WI\subset I$, we have $W^*K\subset K$.
The endomorphism $E=W^*|_K$ is holomorphic
and, in an adapted frame, its components and trace are
\[
 E_i^a=n\delta_i^a+\tfrac12\sum_{j\in K}G_{ij}^{aj},\qquad
               \tr E=q\big(n-(q-1)/2\big).
\]
Here $G_{ij}^{ab}$ are the alternating coefficients of $G(e_i,e_j)$ and
$G_{ij}^{ij}+G_{ji}^{ji}=-2$ for distinct indices in $K$.
These are fibrewise contractions of a holomorphic tensor. Indeed the
trace of $\iota_{\theta}G(u,\cdot)$ is $\theta$ evaluated on the
contraction, since the image lies in $K$. No holomorphic frame of
the orthogonal complement of $K$ is required.
By \eqref{class}, $[\theta E]=h[\theta\Pi|_K]$. Lemma~\ref{top} and
$\tr E\ne0$ imply $h\ne0$.

The holomorphic contraction $\mathcal{M}:V\to K$ given by
$\mathcal{M}x=\sum_{i\in K}\iota_{e^i}G(e_i,x)$ satisfies
\[
                    \mathcal{M}|_K=-2(E-(n-q+1)\Id).
\]
Indeed, for $x\in K$ replace $G(e_i,x)$ by $G(x,e_i)-2e_i\wedge x$
in the sum. All contractions here use dual bases, so the frames need
not be orthonormal. Since $E$ is holomorphic and $M$ is compact,
the characteristic polynomial of $E$ is constant.
Here we use $q\geq2$, since the mean eigenvalue
$n-(q-1)/2$ differs from $n-q+1$ precisely in this range. Let $\lambda$
be any eigenvalue different from $n-q+1$ and let $H$ be its generalized
eigenbundle of rank $r$. The projection of $K$ onto $H$ along the other
generalized eigenbundles is a polynomial in $E$. Composing $\mathcal{M}$ with this
projection and with $(\mathcal{M}|_H)^{-1}$ gives a holomorphic projection $V\to H$.
Write $V=H\oplus J$ and $K=H\oplus K_0$ with $K_0=K\cap J$.

For $u\in H$, $x\in J$, the class of $\widehat R(u,\cdot)x$ vanishes
in $H^{0,1}(M,\Hom(H\otimes J,V))$. To see this, choose a connection
respecting this holomorphic splitting whose $(0,1)$-part is $\dbar$.
Write its $(1,0)$ part as $\widehat\nabla'+A$. The difference of
the two mixed curvatures, in bundle notation, is $-\dbar_{\rm b}A$.
For the split connection the value with arguments $u,x$ lies in
$J$, so the $H$ component of the class for $\widehat R$ is zero.
In the order $x,u$ the same argument kills the $J$ component.
Now use the symmetry of $\widehat R$, with the two holomorphic
indices regarded as bundle indices.

Compare \eqref{hat} with \eqref{along}, project to $J$ and trace over
$x\in J$. We obtain
\[
 \left[(n-r)(\theta|_H-\theta\Pi|_H)+\tfrac12\theta D_0\right]=0,\qquad
 \theta(D_0u)=\tr_J\big(x\longmapsto\pr_J\iota_\theta G(u,x)\big).
\]
The contraction defines a holomorphic map $D_0:H\to K$. In a frame
adapted to $H\oplus K_0\subset H\oplus J$, put
\[
 t=\tr_H(\pr_H D_0)=\sum_{i\in H,\,j\in K_0}G_{ij}^{ij},\qquad
 r\lambda=nr-\tfrac12 r(r-1)+\tfrac12 t.
\]
Replace $[\theta\Pi|_H]$ by $[\theta E|_H]/h$ and precompose with
$\pr_H:K\to H$. Lemma~\ref{top} implies that the resulting endomorphism
of $K$ has zero trace. Hence
\[
 (n-r)r(1-\lambda/h)+t/2=0,\qquad
             \lambda\big(1-(n-r)/h\big)=(r+1)/2 .
\]
Here the trace of $E|_H$ is $r\lambda$ even for a nontrivial
Jordan block. Thus $\lambda\ne0$ for each eigenvalue considered.
The only eigenvalue not tested in this way is $n-q+1=m+1>0$.
Thus $\det E$ is a nonzero constant.

Keep one such splitting and now project the same mixed identity to $H$
and trace over $u\in H$. Then
\[
 r[\theta\Pi|_J]=\tfrac12
 \left[\tr_H\big(u\longmapsto\pr_H\iota_\theta G(u,\cdot)\big)\right].
\]
For $x\in J$ define $F x\in K$ by
\[
 \xi(Fx)=\tfrac12\tr_H\big(u\longmapsto\pr_H\iota_\xi G(u,x)\big),
 \qquad \xi\in K^* .
\]
This contraction is holomorphic and gives $r[\theta\Pi|_J]=[\theta F]$.
Thus $C_0|_J=F/r$ and $C_0|_H=E|_H/h$ define a holomorphic map
with the required class. Restricting to $K$ gives
$[\theta E]=h[\theta(C_0|_K)]$. Precomposition with $E^{-1}$ yields
$[\theta(\Id-h(C_0|_K)E^{-1})]=0$. Lemma~\ref{top} makes the
endomorphism in parentheses nilpotent. Thus $C_0|_K$ is invertible and
$(C_0|_K)^{-1} C_0$ splits $K$ holomorphically.
\end{proof}

\begin{lemma}\label{det}
Suppose $q\geq2$. Then
\begin{equation}\label{det-int}
                  \int_M\det W_I\,\omega^n=0.
\end{equation}
There is no invariant line in $V$ on any open set. If $m=2$, there
is no invariant line in $I$ on any open set. Moreover $T(I,I)$ cannot
vanish identically on an open set.
\end{lemma}
\begin{proof}
By \eqref{class} and Lemma~\ref{split},
$[\theta W^*]=h[\theta C_0]$. These are classes of closed forms for
$\dbar$ with the holomorphic input viewed as a bundle index. Taking
the top exterior power as in Lemma~\ref{top} gives
\[
 \int_M\det W^*\,\omega^n
  =\int_M(\ii\,\theta W^*)^n=h^n\int_M(\ii\,\theta C_0)^n=0,
\]
since $\rk C_0\leq q<n$. But $\det W^*=\det E\,\ol{\det W_I}$, and
$\det E$ is a nonzero constant by Lemma~\ref{split}. This gives
\eqref{det-int}. For an invariant line the internal trace is $1$ and
$q=n-1\geq2$. For $m=2$ an internal invariant line would make the
eigenvalues of $W_I$ equal to $1,2$, since $\tr W_I=3$. In either
case a nonzero constant determinant on an open set extends to all of
$M$ by Lemmas~\ref{analytic} and \ref{preserve}, a contradiction.

Finally suppose $T(I,I)=0$ on an open set and thus everywhere. Choose
a smooth $(1,0)$-form $\xi$ with $\dbar_{\rm b}\xi=\theta(W^*-h C_0)$ in
bundle notation. In a holomorphic splitting $V=K\oplus J$ there is a
unique smooth $b\in I$ such that $\xi(x)=\langle x,b\rangle$ on $J$,
since orthogonal projection identifies $J$ with $I$. For holomorphic
$x\in J$ and $Y\in I$,
\[
 \langle x,D_Yb\rangle=(\dbar_{\rm b}\xi)(x,\bar Y)=\langle x,WY\rangle .
\]
Both $D_Yb$ and $WY$ belong to $I$, so $D_Yb=W_IY$. Now $D_Vb\subset I$,
and $\eta(b)=0$ since $T_b$ takes values in $I$ and vanishes there.
Equation~\eqref{div} gives $\divg_g b=m(m+1)/2$, contrary to compactness.
\end{proof}

\subsection{A criterion in terms of the torsion}
We now give a sufficient condition for $g$ to be K\"ahler in terms
of the covariant derivative of $T$. We first study the identity
$\Jc=0$ on a holomorphic slice. We then return to the original
manifold and commute the two derivatives of the torsion form.
In this calculation the Ricci term in \eqref{def-L} enters the
mixed derivative formula.

\begin{lemma}[{\rm cf.\ \cite[Lemma C.2 and Section C.2, pp.~48--49]{WZ}}]\label{projection}
On a holomorphic slice, suppose that
$T\ne0$ and $\Jc=0$ on an open set. After shrinking this set,
let $r$ be the constant rank of $T_x$ for general $x$. Then $\mu=\eta/r$ is nowhere zero.
For $\mu(e)=1$, $P=T_e$ is a projection and
\begin{equation}\label{projection-eq}
 \begin{gathered}
  T(x,y)=\mu(x)Py-\mu(y)Px,\qquad D_xT=-2\mu(x)T,\qquad
  D_x\mu=-2\mu(x)\mu,\\
  \ker\mu=\im T\oplus\rad T,\qquad \im P=\im T .
 \end{gathered}
\end{equation}
\end{lemma}
\begin{proof}
The proof of \cite[Lemma C.2]{WZ} uses only flatness, the bracket
formula for parallel fields, $L(x,x)=x^2$ and
\eqref{transport}, \eqref{cyc}, \eqref{square}. Thus it applies
both on a slice and on a parallel invariant leaf. It gives
$T_x^2=\mu(x)T_x$ with $\mu(x)=\tr T_x/r$ and the decomposition
in \eqref{projection-eq} with $P=T_e$. This is the projection denoted by $\Pi$ in
\cite[Lemma C.2]{WZ}. Our $\Pi$ denotes the Ricci endomorphism
in \eqref{def-L}. Tracing
$D_xT=-2\mu(x)T$ with $r$ constant gives the formula for $D_x\mu$.
On a leaf both the rank and the trace are taken on its tangent space.
\end{proof}

Now assume $\Jc=0$, $T\ne0$ and $r$ constant as in Lemma~\ref{projection}
on a real open set. Put $B=\im T$, $K=\rad T=\{k:T(k,V)=0\}$
and $H_0=\ker\mu$. Here we use the slice through each real point.
By \eqref{projection-eq}, $D$ preserves $B,K,H_0$. Let $\langle x,Z\rangle=\mu(x)$,
$f=|\mu|^2$, $e=Z/f$ and $P=T_e$. Define
\[
       S^\flat(x,\bar Y)=-\frac1{2d}(\nabla_{\bar Y}\mu)(x),
                  \qquad F=S+\Pi .
\]
Since $\partial\mu=0$ by \eqref{projection-eq}, the forms
$S^\flat,\Pi^\flat,F^\flat$ are closed. In particular,
\begin{equation}\label{closed}
         (D_xG)y-(D_yG)x=-GT(x,y)\quad(G=S,\Pi,F).
\end{equation}
For $u\in B$, $k\in K$, \eqref{square} for the pair $e,u+k$ gives
$L(u,k)=0$. On these inputs $\nabla''T(u,k)=-(\nabla''\mu)(k)u$,
so \eqref{L} gives $(u+\Pi u)k=(Fk)u$. If $K\ne0$, comparison of
the two independent factors gives a real function $p$ such that
\begin{equation}\label{p-split}
              \Pi u=pu\quad(u\in B),\qquad Fk=(1+p)k\quad(k\in K).
\end{equation}
In particular $F$ preserves $K$ in all cases. Let $\pi:V\to V/K$.

There are two ways to differentiate the torsion identity. Passing to
$V/K$ in \eqref{L} gives an equation for $F=S+\Pi$, whereas
commuting the two derivatives of $\mu$ gives one for $S$. We keep
the two endomorphisms separate in the following calculation.
\begin{lemma}\label{mixed-der}
One has
\begin{align}
 \pi(D_x F)y&=\mu(y)\pi x-\mu(x)\pi Fy+\mu(x)\pi y,\label{DF}\\
 \tfrac12 L_Z^*(xy)&=(D_xS)y+\tfrac12 ST(x,y)
       +\mu(y)(2S+\Pi/2)x+\mu(x)(2S+\Pi/2)y. \label{DS}
\end{align}
\end{lemma}
\begin{proof}
Choose any $e_0$ with $\mu(e_0)=1$ at the point and extend it as
$w/\mu(w)$ for a parallel $w$. Thus $D_x e_0=2\mu(x)e_0$.
The complement $B_0=\C e_0+B$ of $K$ is preserved by $D$. The tensor
$\Delta(x,y)=T(x,y)-\mu(x)y+\mu(y)x$ takes values in $K$ and vanishes
on $B_0\times B_0$. For local sections $x,y$ of $B_0$ we thus have
\[
 (\nabla_{\bar Y}\Delta)(x,y)
 =-\Delta(\nabla_{\bar Y}x,y)-\Delta(x,\nabla_{\bar Y}y)\in K.
\]
In particular, the barred derivative above requires no assumption
on $\nabla'' K$.
It follows from \eqref{L} that on $B_0$
\[
 (S^2\pi)L(x,y)=(\pi x)(\pi y)+(\pi Fx)(\pi y)-(\pi Fy)(\pi x).
\]
Since $D$ preserves $K$, we can differentiate on the quotient
along $v\in B_0$ and substitute \eqref{transport}.
Identifying $B_0$ with $V/K$ gives $A_v(x)y=A_v(y)x$ for
$A_v(x)=\pi(D_vF)x-\mu(x)\pi v+\mu(v)\pi Fx$. Hence
$A_v(x)=c(v)\pi x$, by taking independent $x,y$ and then their
sums. By \eqref{closed},
$A_v(x)-A_x(v)=\mu(v)\pi x-\mu(x)\pi v$.
Thus $c(v)=\mu(v)$ since $\dim B_0\geq2$. For any $x$ with $\mu(x)\ne0$ take
$e_0=x/\mu(x)$ at the point. We obtain \eqref{DF} on the diagonal,
and hence its symmetric part by polarization. Its skew part follows
from \eqref{closed} and $FK\subset K$.

To prove the second formula, we use the Ricci identity for $\mu$.
Since the mixed torsion of the Chern connection vanishes, we have
\[
 (\nabla^2_{x,\bar Y}\mu-\nabla^2_{\bar Y,x}\mu)(y)
       =-\mu(R(x,\bar Y)y)
 \qquad\text{(cf.\ \cite[Lemma C.3, (44)]{WZ}).}
\]
Substituting $(\nabla_{\bar Y}\mu)(y)=-2d\langle Sy,Y\rangle$
and $D_x\mu=-2\mu(x)\mu$ gives
\[
 \frac{\mu(R(x,\bar Y)y)}{2d}
   =\langle(D_xS)y+2\mu(y)Sx+2\mu(x)Sy,Y\rangle .
\]
Averaging $(D_xS)y$ in $x,y$ gives
$(D_xS)y+\tfrac12 ST(x,y)$ by \eqref{closed}. The left hand
side becomes $\mu(\widehat R(x,\bar Y)y)/(2d)$. By \eqref{hat},
the two Ricci terms in $\tfrac12\mu(\cA(x,\bar Y)y)$ contribute
\[
  \tfrac12\langle\mu(y)\Pi x+\mu(x)\Pi y,Y\rangle .
\]
Since $\mu(\cA(x,\bar Y)y)=\langle xy,L(Y,Z)\rangle
=\langle L_Z^*(xy),Y\rangle$, we obtain \eqref{DS}.
\end{proof}

We now show that the two equations are incompatible with a nonzero
radical. Lemma C.4 of \cite{WZ} assumes that $H$ is a nonzero
constant. Here we use the trace relation \eqref{W} to control
the additional terms involving $\Pi$ in \eqref{DS}.
\begin{lemma}\label{no-rad}
On a real open set where $T\ne0$, $\Jc=0$ and the rank of
$T_x$ for general $x$ is constant, we have $\rad T=0$.
\end{lemma}
\begin{proof}
Suppose $\dim K>0$ on the open set under consideration. We first
show that $\mu$ is a left eigenvector of both $\Pi$ and $S$.
We then compare the actions of these endomorphisms on $B=\im T$
and $K=\rad T$, which need not be orthogonal.

Write $\rho=\mu\Pi$ and $\sigma=\mu S$. Apply $\mu$ to
\eqref{DS} with $y=x$. Since $L(Z,Z)=Z^2$ and $\mu$ annihilates
$K$, we may use \eqref{DF} to eliminate $D_xF$. We obtain
\[
 \begin{aligned}
 \tfrac12\mu(x)^2
 &=\mu((D_xF)x)-\mu((D_x\Pi)x)+4\mu(x)\sigma(x)+\mu(x)\rho(x)\\
 &=2\mu(x)^2+3\mu(x)\sigma(x)-\mu((D_x\Pi)x).
 \end{aligned}
\]
By \eqref{closed} and $\mu\Pi T=0$, the form
$\mu((D_x\Pi)y)$ is symmetric. Polarization gives
\[
 \mu((D_x\Pi)y)=\tfrac32\{\mu(x)\mu(y)+\mu(x)\sigma(y)+\mu(y)\sigma(x)\}.
\]
The left side vanishes for $y\in B$ by \eqref{p-split} and
$D_VB\subset B$. Thus $\sigma(B)=0$. As $\Pi B\subset B$ and
$FK\subset K$, we have $\mu F=0$ on $H_0=B\oplus K$, so
$\mu F=t\mu$ for some function $t$. Differentiating and using \eqref{DF}
we get
\[
 \partial t=(2-t)\mu,\qquad
 D_x\rho=-\tfrac72\mu(x)\rho-\tfrac32\rho(x)\mu+
                     (\tfrac32+3t)\mu(x)\mu .
\]
For this commutation, extend the values of $e$ and $k\in K$
at the given point to $D$-parallel fields. We impose
$\mu(e)=1$ only there, so $e(\mu(e))=-2$. The formula for
$D_x\rho$ gives
\[
  (D_eD_k\rho)(e)=\tfrac{33}4\rho(k),\qquad
  (D_kD_e\rho)(e)=\tfrac{30}4\rho(k).
\]
Indeed $D_e\rho(k)=-7\rho(k)/2$, $D_k\rho(e)=-3\rho(k)/2$ and
$k(t)=0$ there. In the first equality the term
$-3\rho(k)\mu(e)/2$ contributes $(21/4+3)\rho(k)$. In the reverse
order the terms with $\rho(e)$ give $(21/4+9/4)\rho(k)$.
As $T(e,k)=0$, flatness yields $\rho(k)=0$.
Consequently
\begin{equation}\label{bs}
 \begin{gathered}
 \mu\Pi=b\mu,\quad \mu S=s\mu,\quad t=b+s,\\
 \partial b=(\tfrac32+3s)\mu,\qquad
 \partial s=(\tfrac12-b-4s)\mu .
 \end{gathered}
\end{equation}

We return to $e=Z/f$. Since $\Pi=\Pi^*$, $b$ is real, $\Pi e=be$ and
$S^* e=\bar s e$. For $y,z\in H_0$, differentiating the torsion
formula \eqref{projection-eq} in barred directions shows that
$L(y,z)\in S^2 H_0$. Also $\mu((\nabla_{\bar Z}T)(y,e))=0$, by
differentiating $\mu T=0$ and using $\mu S=s\mu$. Hence the $e^2$
coefficient of $L(y,e)$ is zero. Tracing gives $W(H_0)\subset H_0$.
Since $W=h\Pi-\delta r S^*$, we have $S^* H_0\subset H_0$, so $Se=se$.
Put $w=hb-\delta r\bar s$ and $z_0=f/(2d)$.
From $We=we$ and $D_xZ=-2d S^*x$ we obtain
\begin{equation}\label{f-der}
 \partial f=-2(f+d\bar s)\mu,\qquad D_e e=2e,\qquad
 D_y e=-S^*y/z_0\quad(y\in H_0).
\end{equation}

For $u\in B$ and $k\in K$, \eqref{transport} and $L(B,K)=0$ give
\[
  (D_uL)(x,y)=uT(x,y),\qquad D_kL=0 .
\]
In fact, twice the first derivative equals
$\mu(x)\{L(u,y)+L(Py,u)\}-\mu(y)\{L(u,x)+L(Px,u)\}$.
Thus $(D_y W)e=(r+1)Py/2$ for $y\in H_0$. Differentiate $We=we$,
$\Pi e=be$ and $Fe=te$. Use \eqref{closed} to interchange the
derivative with $e$ in the last two equations. Here $D_ye=-S^*y/z_0$ lies in $H_0$,
and $D_y(We)=(yw)e+wD_ye$. The $H_0$ components give
\begin{align}
 (W-w\Id)S^*y&=(r+1)z_0 Py/2\qquad (y\in H_0),\label{WS}\\
 (\Pi-b\Id)S^*u&=z_0(p+e(p))u\qquad (u\in B),\label{PS}\\
 (D_eF)y&=(F-t\Id)S^*y/z_0-FPy\qquad(y\in H_0).\label{eF}
\end{align}
Let $J$ be induced by $F$ on $H_0/K$. Comparing \eqref{DF} and
\eqref{eF} gives
\begin{equation}\label{quot}
 D_eJ=\Id-J,\qquad (J-t\Id)\pi S^*=z_0\pi\quad\text{on }H_0 .
\end{equation}
Since $z_0\ne0$ and $\pi:H_0\to H_0/K$ is onto, $J-t\Id$ is
invertible. The same identity then gives $S^*K\subset K$.
The operator induced by $S^*$ on $H_0/K$ is
$A=z_0(J-t\Id)^{-1}$.

The decomposition $H_0=B\oplus K$ in \eqref{projection-eq} is
algebraic. We have yet to determine how the two summands pair
under the Hermitian metric.
Suppose first that $B\perp K$ on an open set.
Since $\Pi$ is self-adjoint and preserves $B$ and $\C e$, it
preserves $K$. Thus $SK\subset K$ by \eqref{p-split}, while
$S^*K\subset K$ by \eqref{quot}. Both operators therefore
preserve $B$, and $S^*|_B$ is invertible by \eqref{quot}. If $k$ is a section of $K$, then $\nabla'' k$ is
orthogonal to $B$ since $D$ preserves $B$. Differentiating $T(k,e)=0$
gives $(\nabla'' T)(k,e)=0$, because $T(K+\C e,e)=0$.
Likewise $(\nabla''T)(k,l)=0$ for $k,l\in K$. Hence
\[
 L(k,e)=(((1-b)\Id+\Pi)k)e,\quad L(k,u)=2ku,\quad
 L(k,l)=kl+(\Pi k)l-(\Pi l)k .
\]
For $y\in H_0$, $(D_yL)(k,e)=0$. Differentiate the first equality and
take the $S^2H_0$ component. With $v=D_y e$ this gives
$L(k,v)=(((1-b)\Id+\Pi)k)v$. As $y$ ranges over $B$, $v$ ranges over
$B$, so $\Pi|_K=(1+b)\Id$. Taking $y\in K$ then gives $kv=2kv$,
hence $S^*|_K=0$. Equation~\eqref{p-split} yields $p=b$ and
\eqref{PS} gives $e(b)=-b$. By \eqref{bs}, $s=-b/3-1/2$. Thus
$b/3=e(s)=1/2-b-4s=b/3+5/2$, a contradiction.

We can now work on a smaller open set where $B$ and $K$ are nowhere
orthogonal. Let $N:H_0\to K$ denote orthogonal projection. By
\eqref{p-split},
\[
 C=S^*|_K=(1+p)\Id_K-N\Pi|_K=C^*,\qquad NS^*u=Nu\quad(u\in B).
\]
The Hermitian Hessian of the real function $f$ restricted to $H_0$
has coefficients $4d(f+d\bar s)S^\flat$ by \eqref{f-der}.
Writing $\xi=f+d\bar s$, we thus have
$\xi S=\bar\xi S^*$ on $H_0$. If $\xi\ne0$ at a point, then
$S^*K\subset K$ implies $SK\subset K$ and $S|_K=C^*=C$ there.
If $C=0$, then $\Pi k=(1+p)k$ and $\Pi u=pu$ would imply
$B\perp K$. Thus $C\ne0$ and $\xi C=\bar\xi C$ forces $\xi$
to be real. Hence $s$ is real, $S=S^*$ and $W=W^*$. In this case
\eqref{WS} gives $(W-w\Id)Sk=0$ and
$(W-w\Id)Su=(r+1)z_0u/2$. Here $w$ is real. Pairing the second
identity with $Sk$ gives $B\perp SK$. This contradicts
$\langle u,Sk\rangle=\langle u,k\rangle$, which follows from
$Fk=(1+p)k$ and $\Pi u=pu$. Hence $f+d\bar s=0$
identically. Now $f$ and $s$ are constant by \eqref{f-der} and
\eqref{bs} gives
\[
        s=-1/2,\qquad b=5/2,\qquad t=2,\qquad f=d/2,\qquad z_0=1/4 .
\]

Identify $H_0/K$ with $B$ via $\pi|_B$. Write $D_0=N|_B\ne0$.
In the algebraic direct sum $B\oplus K$,
\[
 S^*=\begin{pmatrix}A&0\\ D_0(\Id-A)&C\end{pmatrix},\qquad
 A=\tfrac14(J-2\Id)^{-1}.
\]
The lower left block follows by applying $N$ to $S^*u-Au\in K$.
On $B$, eliminate $\Pi$ from \eqref{WS} by \eqref{PS}.
It follows that $(S^*-s\Id)S^*u$ is a scalar multiple of $u$.
The lower left block gives
\begin{equation}\label{inter}
             (CD_0+D_0(A-s\Id))(\Id-A)=0 .
\end{equation}
On $K$, \eqref{WS} gives $(W-w\Id)Ck=0$. If $h\ne0$, then
$\Pi Ck\in K$, so $\Pi Ck=((1+p)\Id-C)Ck$. Pairing with $u\in B$
and using $\Pi u=pu$ gives $C(\Id-C)D_0=0$. When $h=0$ one
instead has $(W-w\Id)C=-\delta r(C-s\Id)C$ on $K$, so
$C(C-s\Id)=0$ without division by $h$. Consequently
\[
 C(C-\lambda\Id)D_0=0,\qquad
       \lambda=1\ \text{if }h\ne0,\quad\lambda=s\ \text{if }h=0 .
\]

To cancel $\Id-A$ in \eqref{inter}, we first show that no fixed
$\gamma\ne1$ is an eigenvalue of $J$ on an open set. Write
\[
 \det(J-\gamma\Id)=\sum_{j=0}^r (1-\gamma)^{r-j}\sigma_j(J-\Id),
\]
where $\sigma_j$ is the $j$th elementary symmetric function and
$\sigma_0=1$. Since $D_e(J-\Id)=-(J-\Id)$ by \eqref{quot},
homogeneity gives $e(\sigma_j)=-j\sigma_j$. Applying
$\prod_{j=1}^{r}(e+j)$ to the determinant leaves the nonzero
constant $r!(1-\gamma)^r$, proving the claim.
It follows that $A$ avoids any fixed finite list of
eigenvalues other than $-1/4$ on a dense open subset. Indeed $A$
is invertible, and a nonzero eigenvalue $a_1$ of $A$ corresponds to
$2+1/(4a_1)$ for $J$. The lists $1,s,s-\lambda$ are
$1,-1/2,-3/2$ and $1,-1/2,0$, respectively.
Cancelling $\Id-A$ in \eqref{inter}
gives $CD_0=D_0(s\Id-A)$. Hence
\[
                D_0(s\Id-A)((s-\lambda)\Id-A)=0 ,
\]
contrary to $D_0\ne0$.
\end{proof}

\begin{lemma}\label{Jzero}
If $\Jc=0$ on a nonempty open subset of $M$, then $g$ is K\"ahler.
The same conclusion holds if $T(x,y)\in\Span\{x,y\}$ for all $x,y$
on such an open set.
\end{lemma}
\begin{proof}
In the first case Lemma~\ref{analytic} gives $\Jc=0$ everywhere.
On any open set where $T\ne0$, take a smaller set of constant
general rank. Lemmas~\ref{projection} and \ref{no-rad} yield
$T(x,y)=\mu(x)y-\mu(y)x$, with $\mu=\eta/(n-1)$.
In the second case one obtains the same formula by applying the
hypothesis to $e_i,e_j$ and $e_i,e_j+e_l$ for distinct indices.
In both cases the formula holds globally by analyticity.
It gives $\dd\omega=(\mu+\bar\mu)\wedge\omega$. Thus
$\dd(\mu+\bar\mu)\wedge\omega=0$. For $n\geq3$, the linear Lefschetz
theorem gives injectivity of $\omega\wedge$ on two-forms, so
$\mu+\bar\mu$ is closed.
Locally $\mu+\bar\mu=\dd f$ with $f$ real, so $e^{-f}\omega$ is
closed. Lemma~\ref{lem-TW} applies.
\end{proof}

\section{Injectivity on a general two-plane}\label{sec-columns}
We argue by contradiction until the end of the proof of
Theorem~\ref{main}. Suppose $g$ is not K\"ahler. By
Lemma~\ref{Jzero}, $\Jc$ cannot vanish on an open set and
$T(x,y)\notin\Span\{x,y\}$ for general $x,y$ at general points.

Our goal is to prove injectivity of $L$ on $V\otimes P$ for a
general two-plane $P$ (Lemma~\ref{inject}). If injectivity fails,
the coefficients of the relations between the two columns of $L$,
as $P$ varies, span a subspace $I$ which may be proper and invariant.
Both cases in the analysis of these relations (Lemma~\ref{relation})
will require three independent vectors in $I$. Lemma~\ref{det}
excludes invariant lines. We first deal with invariant two-planes,
on whose leaves the torsion has a particularly simple form.

\subsection{The torsion on an invariant two-plane}

We recall two facts concerning parallel leaves. The coframe, the
torsion and $L$ in the next lemma are those on the leaf. Its hypotheses
are the bracket formula for parallel fields, $L(x,x)=x^2$,
\eqref{transport} and \eqref{square}. In particular the lemma applies
to the leaves in Lemma~\ref{preserve} and to the local quotient
surface in Section~\ref{sec-alt}.
\Needspace{6\baselineskip}
\begin{lemma}[{\cite[Lemma 5.3 and Theorem 5.1]{WZ}}]\label{small}
\leavevmode
\begin{enumerate}
\item In dimension two, write $T(x,y)=\lambda(x)y-\lambda(y)x$.
Where $\dd\lambda\ne0$ there is an invariant line in the leaf.
At a point where $\dd\lambda=0$ one has $D_x\lambda=-2\lambda(x)\lambda$.
\item In dimension three suppose that at one point a plane
$P=\Span\{x,y\}$ satisfies $T(x,y)\notin P$ and
$L:V\otimes P\to S^2V$ is an isomorphism. Then $\Jc=0$
in a neighbourhood of the point.
\end{enumerate}
\end{lemma}

The first assertion of Lemma~\ref{small} controls only derivatives
tangent to a leaf. To recover the transverse derivatives we adjoin
one parallel vector at a time and then compare the lifts obtained
from these three-dimensional leaves.
\begin{lemma}\label{two-plane}
Let $I$ be a parallel invariant two-plane bundle on a slice. Suppose
on an open set $T(I,I)\ne0$ and $I$ has no internal invariant line at
any point. Then $\Jc=0$ there.
\end{lemma}
\begin{proof}
We first lift each parallel section of $V/I$ on a three-dimensional
leaf. The lift will be parallel there and will annihilate $I$ under
$T$. We then compare the lifts to show that they are parallel on
the whole slice and lie in $\rad T$.

On each leaf of $I$ use $\lambda$ as in Lemma~\ref{small}. Hence
$\dd_I\lambda=0$ and $D_x\lambda=-2\lambda(x)\lambda$ along $I$.
Fix a parallel vector $p$ outside $I$. By \eqref{parallel},
$I+\C p$ admits parallel three-dimensional leaves, and $L$ restricts
to each such leaf by \eqref{invar} and polarization. Work first on
one of them. The parallel form annihilating $I$ and taking value $1$
on $p$ is closed since it annihilates the torsion. Write it as
$\dd\rho$.

We first choose coordinates along the leaves of $I$.
Locally $\lambda=\dd_I\log s$. The parallel coframe $\vartheta$
along $I$ satisfies $\dd_I\vartheta=\lambda\wedge\vartheta$ and
therefore $\vartheta=s\,\dd_I z$, with $z$ taking values in a fixed
two-space. A parallel $x\in I$ acts as $s^{-1}\partial_x$.
Since $\lambda(x)=\partial_xs/s^2$, the equation for $D\lambda$
says that $s$ is affine in $z$. Translate the origin, using
$\lambda\ne0$, so that $s=\sigma z$ with $\sigma$ a covector constant
on each leaf. The primitives and the translation may be chosen
holomorphically in $\rho$. Write
\[
 p=\partial_\rho+V_0\cdot\partial_z,\qquad Z=sV_0,\qquad
 Bx=T(p,x),\qquad G(y)=L(y,p).
\]
A dot denotes differentiation in $\rho$ at fixed $z$. The bracket relation,
\eqref{transport} and the potential for $L$ give
\begin{align}
 Bx&=\partial_x V_0+\frac{\dot s+\sigma(V_0)}s x,\label{plane-B}\\
 F(y)&=szy-\tfrac12\sigma(y)z^2+C_0(z,y),\qquad
       L(x,y)=s^{-1}\partial_xF(y),\label{plane-F}\\
 G(y)&=C(y)-\dot F(y)-L(Z,y),\qquad p(G(y))=-G(By).\label{plane-G}
\end{align}
Here $C_0$ is alternating bilinear and $C$ is linear, both depending
only on $\rho$. In \eqref{plane-B} we used
$[p,s^{-1}\partial_x]=-s^{-1}\partial_{Bx}$. By \eqref{transport}
the expression
$sL(x,y)-sxy-\sigma(x)zy+\sigma(y)zx$ is constant along $I$.
This proves \eqref{plane-F}. The two primitives of $L(\cdot,y)$
along $I$ differ by a function of $\rho$. Since $L(p,y)=2py-G(y)$,
$G(y)+p(F(y))$ is constant along each leaf. This proves the first
identity in \eqref{plane-G}. The second is \eqref{transport} with
two occurrences of $p$. The closedness of $L(\cdot,p)$ gives
$\dd_I(sG(\dd z))=0$.

We use this closedness equation to express the components of $Z$
as rational functions on each leaf of $I$. We then use the second
identity in \eqref{plane-G} to eliminate their polar terms. The
remaining coefficients will determine the parallel lift.

On a fixed leaf take a parallel basis $e,h$ of $I$ with
$\sigma(e)=1$, $\sigma(h)=0$ and extend it by parallel translation.
On that leaf write $z=se+u h$, $Z=Xe+Yh$, $\dot\sigma=(\ell_1,\ell_2)$.
In the basis $e^2,2eh,h^2$ put
\[
 C_0(h,e)=(a_0,b,c_1),\qquad C(h)=(A,B_0,C_1),\qquad
 D_0=a_0 e^2+2b eh+(c_1-u)h^2 .
\]
Then $L(h,e)=D_0/s$ and $(a_0,b)\ne(0,0)$, since otherwise $\C h$
would be invariant in $I$. Set $\nu_0=X_s+Y_u$. Substituting
\eqref{plane-F}--\eqref{plane-G} in
$\dd_I(sL(Z,\dd z))=\dd_I(sC(\dd z)-s\dot F(\dd z))$ gives
\begin{align}
 sX_s&=b\nu_0-X+R_b,&sX_u&=-a_0\nu_0-R_a,\notag\\
 sY_s&=(c_1-u)\nu_0-2Y+R_c,&sY_u&=(s-b)\nu_0+X-R_b,\label{plane-PDE}
\end{align}
where $R_a,R_b,R_c$ are the components of the coefficient of
$\dd s\wedge\dd u$ on the right. Explicitly this coefficient is
$C(h)+3s\dot C_0(h,e)-(3\ell_1 s+\ell_2 u)zh+\ell_2 z^2/2+2s\ell_2 ze$, so
\[
 R_a=A+3s\dot a_0+\tfrac52\ell_2 s^2,\quad
 R_b=B_0+3s\dot b-\tfrac32\ell_1 s^2+\ell_2 su,\quad
 R_c=C_1+3s\dot c_1-3\ell_1 su-\tfrac12\ell_2 u^2 .
\]
Let $D_1=a_0\partial_s+b\partial_u$ and
$E=(s-b)\partial_s+(u-c_1)\partial_u$.
Equating mixed partials of $X$ and $Y$ gives
\[
 D_1 \nu_0=-3\dot a_0-6\ell_2 s,\qquad (E+3)\nu_0=3\dot b-6\ell_1 s .
\]
Since $[D_1,E]=D_1$,
$-6\ell_1 a_0=(E+4)(-3\dot a_0-6\ell_2 s)=-30\ell_2 s+6\ell_2 b-12\dot a_0$.
It follows that $\ell_2=0$. This holds on every leaf. Thus $\ker\sigma$
is a fixed line.

We next compute the derivatives transverse to the leaves.
The change $z'=\gamma(\rho)z$, $s'=s/\gamma(\rho)$ replaces $\sigma$
by $\sigma/\gamma^2$. We may therefore take $\sigma=(1,0)$ throughout.
Translation in $h$ also makes $c_1=0$, as is seen in $D_0$.
Recomputing in these coordinates gives $\ell_1=\ell_2=0$ and $\dot a_0=0$.
Put
\[
 \zeta=\dot b,\quad \Delta=b(s-b)-a_0u,\quad
       \chi=-a_0\zeta-A,\quad \xi=b\zeta+B_0.
\]
Where $\Delta\ne0$, $D_1,E$ are independent, $D_1\Delta=0$ and
$E\Delta=\Delta$. The two equations for $\nu_0$ show that
$\Delta^3(\nu_0-\zeta)$ depends only on $\rho$. Integrating the first row
of \eqref{plane-PDE} and using its second row now gives
\begin{equation}\label{plane-sol}
 \begin{split}
 \nu_0&=\zeta+\tau_0/\Delta^3,\qquad
 sX=r+\chi u+\xi s+\tfrac32\zeta s^2-\tau_0/(2\Delta^2),\\
 \partial_s(s^2Y)&=s(C_1-u \nu_0)
 \end{split}
\end{equation}
for functions $\tau_0,r$ of $\rho$. In fact both equations
for $Y$ give
\[
 s^2Y=\tfrac12(C_1-\zeta u)s^2+r u+\tfrac12\chi u^2+r_0+
 \begin{cases}
  \displaystyle\frac{\tau_0((s-b)^2+a_0 u)}{2a_0\Delta^2},
                       & a_0\ne0,\\[5pt]
  \displaystyle\frac{\tau_0 u(s-b/2)}{b^3(s-b)^2},
                       & a_0=0,\ b\ne0 ,
 \end{cases}
\]
where $r_0$ depends only on $\rho$. Indeed, the partial derivatives
of the last term in $s,u$ are respectively
$-s u\tau_0/\Delta^3$ and
$\tau_0\{s(s-b)-\Delta/2\}/\Delta^3$.
Fix $(s,u)$ with $s\Delta\ne0$. After shrinking the $\rho$-disc,
this inequality persists. Evaluation at this pair determines
$\tau_0,r,r_0$ successively as holomorphic functions of $\rho$.
Thus \eqref{plane-G}, including the transverse
derivatives, consists of rational identities in $s,u$.
We can compare Laurent coefficients without extending the leaf to a pole.

We first show that $\tau_0=0$ by comparing terms along $\Delta=0$.
This line is distinct from $s=0$ in both cases above. If $a_0\ne0$,
it is the graph $u=b(s-b)/a_0$, and if $a_0=0$, it is $s=b\ne0$.
Suppose $\tau_0\ne0$. At a general point of $\Delta=0$ with $s\ne0$,
write $Z=\Delta^{-2}Z_0+O(\Delta^{-1})$.
Comparing $\Delta^{-3}$ in $X_s+Y_u=\nu_0$ gives
$\partial_{Z_0}\Delta=-\tau_0/2$. For a constant vector $a\in I$,
\eqref{plane-B}--\eqref{plane-G} give
\[
  G(a)=-\Delta^{-2}L(Z_0,a)+O(\Delta^{-1}),\qquad
  Ba=-\frac{2\,\partial_a\Delta}{s\Delta^3}Z_0+O(\Delta^{-2}) .
\]
Since $p=\partial_\rho+s^{-1}\partial_Z$, the derivative at fixed
$z$ has order at most three. The coefficient of $\Delta^{-5}$ in
$p(G(a))+G(Ba)=0$, multiplied by $s/2$, is therefore
\[
             (\partial_{Z_0}\Delta)L(Z_0,a)
                  +(\partial_a\Delta)Z_0^2=0.
\]
Taking $a=Z_0$ at this point gives $-\tau_0 Z_0^2=0$, a contradiction.

It remains to eliminate the polar terms of $Z$ along $s=0$.
With $\tau_0=0$ we have $X=R/s+\xi+\tfrac32\zeta s$ and
$Y=H/s^2+(C_1-\zeta u)/2$, where $H=r u+\chi u^2/2+r_0$
and $R=H_u$. At $s=0$,
\begin{align*}
 G(e)&=-H D_0/s^3+O(s^{-1}),&
 G(h)&=(R D_0-Hh^2)/s^2+O(s^{-1}),\\
 Be&=(X_s/s)e+(Y_s/s-Y/s^2)h,&
 p&=\partial_\rho+(X/s)\partial_s+(Y/s)\partial_u .
\end{align*}
As $\partial_uD_0=-h^2$, the coefficient of $s^{-6}$ in
$p(G(e))+G(Be)=0$ is
\[
       (2RH D_0+H^2h^2)+(-2RH D_0+3H^2h^2)=4H^2h^2 .
\]
Thus $H=0$ and $r=\chi=r_0=0$.

We now determine the lift. By \eqref{plane-sol} and $H=0$,
\[
 X=\xi+\tfrac32\zeta s,\quad Y=(C_1-\zeta u)/2,\quad
 Be=\frac{3\zeta}{2s}e-\frac{Y}{s^2}h,\qquad
 Bh=\nu h,\quad \nu=\frac{\xi}{s^2}+\frac{\zeta}s .
\]
The coefficient of $2eh$ in $G(h)$ is
$P_0=B_0+s\zeta-(1-b/s)X=b(\xi/s+\zeta/2)-\zeta s/2$. Hence
\[
 0=(p+\nu)P_0=-\tfrac12\dot\zeta s+\tfrac12 b\dot\zeta
           -\tfrac34\zeta^2+\frac b s(\dot\xi+\zeta^2/2).
\]
The linear and constant terms give $\dot\zeta=\zeta=0$.
The $h^2$ component of $G(h)$ is now $C_1/2-u\xi/s$.
Applying $p+\nu$ gives $\dot C_1/2-u\dot\xi/s=0$, so
$\dot C_1=\dot\xi=0$. Thus
\[
 T(e,h)=s^{-2}h,\quad T(p,e)=-C_1 h/(2s^2),\quad
 T(p,h)=\xi h/s^2,\quad L(h,p)=\xi L(h,e)+C_1h^2/2.
\]
The lift $p-\xi e-C_1 h/2$ of the class of $p$ annihilates $I$ under
$T$, is parallel on the three-dimensional leaf, and is annihilated by
$L(h,\cdot)$.

We now compare the lifts in different transverse directions.
Let $U=T(I,I)$. This line is parallel on every three-dimensional
leaf just used, hence is parallel in the ambient slice. A parallel
class modulo $I$ has a unique lift $v$ satisfying $T(v,I)=0$,
because the restriction of $T$ to the two-plane has zero radical.
It depends holomorphically and linearly on the class, by solving with
a nonzero minor. To see that the conclusion is uniform in the transverse parameters,
use the injective map $I\to\Hom(I,I)$, $u\mapsto T(u,\cdot)|_I$.
The solvability condition for the lift is the vanishing of the
augmented minors. They vanish on each of the leaves considered above,
including the exceptional coordinate loci by continuity. The same
minor therefore defines the lift for nearby leaves. Apply the result
on three-dimensional leaves to a basis of the quotient and to the
pairwise sums. For the resulting lifts $v,w$ and parallel $a\in I$,
we have
\[
 T(v,I)=0,\quad L(U,v)=0,\quad D_a v=D_v v=0,\quad
 D_v w+D_w v=0,\quad [a,v]=0 .
\]
Put $j=D_v w$, $t=T(v,w)$ and $k=[v,w]=2j-t$, all in $I$.
Flatness and the Jacobi identity give $D_a j=0$, $[a,k]=0$,
$D_a k=T(a,k)$ and $D_a t=-T(a,k)$. Choose an ambient parallel
basis $e,h$ of $I$ with $h\in U$. Write $T(e,h)=\alpha_0 h$,
where $\alpha_0\ne0$. Differentiating $L(h,w)=0$ along $v$ gives
$2L(h,j)=-L(t,h)$, that is,
\[
                             L(h,k)=-2th .
\]
Write $k=\beta_0 e+\gamma_0 h$ and $S=L(h,e)$. Then
$e(\beta_0)=0$, $e(\gamma_0)=\alpha_0\gamma_0$,
$D_e S=-\alpha_0 S$ and $D_e t=-\alpha_0\gamma_0 h$.
Differentiation along $e$ and division by $\alpha_0$ give
$-\beta_0 S+\gamma_0 h^2=2\gamma_0 h^2$. Hence $L(h,k)=0$ and $t=0$.
Since $S\notin\C h^2$, we have $k=j=0$. All the lifts are
therefore parallel and in the radical of $T$. For each lift $v$,
\eqref{cyc} gives $D_vT=0$. It follows that $\Jc$ reduces to its
restriction to $I$, which vanishes by Lemma~\ref{small}.
\end{proof}

\subsection{Invariant hyperplanes and the three-dimensional case}
To treat the case of an invariant hyperplane with $T(I,I)=0$,
we use the following calculation from the proof of
\cite[Lemma 10.2]{WZ}.
\begin{lemma}\label{Jordan}
If $D_0,B$ are linear maps on a vector space with a bilinear map $L$
of diagonal $x^2$ and $L(D_0x,x)=(Bx)^2$ for every $x$, then $D_0=B^2$
and the space is the direct sum of $\im B$ and $\ker B$.
\end{lemma}
\begin{proof}
For a Jordan chain $x_0,\ldots,x_{l-1}$ of $D_0$ at $\sigma$,
with $(D_0-\sigma\Id)x_j=x_{j-1}$ for $1\le j<l$, put
$X=\sum_{i=0}^{l-1}t^i x_i$. Modulo $t^l$ we have
$(BX)^2=(\sigma+t)X^2$. If $\sigma=0$ then $Bx_0=0$ and the linear
term forces $l=1$. Otherwise choose $f^2=\sigma+t$ locally with
$Bx_0=f(0)x_0$. The constant coefficient of $BX+fX$ is nonzero,
so $BX=fX$ modulo $t^l$ by successive comparison of coefficients.
Applying $B$ again gives $B^2=D_0$. On this chain the matrix of
$B$ is triangular with diagonal $f(0)\ne0$. On the zero eigenspace,
which is semisimple, $B=0$. This proves the direct sum assertion.
\end{proof}

\begin{lemma}\label{abel}
Let $I$ be an invariant hyperplane on an open set of a slice, with
$T(I,I)=0$. On a smaller open set either $\Jc=0$ or there is an
invariant line in $V$.
\end{lemma}
\begin{proof}
Choose a parallel transverse $p$. Set $Bi=T(p,i)$ and
$H(i,j)=(D_iT)(p,j)$ on $I$. By \eqref{cyc}, $H$ is symmetric.
If $H=0$, then \eqref{square} for $p,i$ gives
\[
             L(Qi,i)=(Bi)^2,\qquad Q=-\tfrac23(D_p B+B^2/2).
\]
Lemma~\ref{Jordan} gives $D_pB=-2B^2$. Together with
$D_IB=0$ and $T(I,I)=0$ this yields $\Jc=0$.

Suppose $H\ne0$. For parallel $a,b,i\in I$,
$2(D_bL)(p,i)=L(Bb,i)+L(Bi,b)$. Commuting $a,b$ and using
$D_I L|_{I\otimes I}=0$ gives
\begin{equation}\label{abel-H}
                    L(H(a,i),b)=L(H(b,i),a).
\end{equation}
We verify that the solutions of $L(Ra,b)=L(Rb,a)$ in $\End I$
span at most a line. For such $R$, $\im R\cap\ker R=0$ since
$v=Ra$, $Rv=0$ would give $v^2=0$. Choose $R$ of maximal positive
rank and put $U=\im R$, $K=\ker R$. Then $I=U\oplus K$, $L(U,K)=0$
and $G(ij)=L(Ri,j)$ maps $S^2U$ isomorphically to $S^2U$, since
the image contains $S^2U$ by polarization. For another solution $R'$,
the minors of size $\rk R+1$ of $R+tR'$ give $R'K\subset U$ to first
order. If $i\in U$ and $k=\pr_K R'i$, then
$k^2=L(R'i,k)=L(R'k,i)\in S^2U$, hence $k=0$.
Now $L(R'k,i)=0$ for $k\in K$, $i\in U$, so $R'K=0$.
Applying $G^{-1}$ on $U$ gives
$(R^{-1}R'i)j=(R^{-1}R'j)i$, proving the assertion.
By \eqref{abel-H} and symmetry of $H$, $R$ has rank one.
In particular $U$ is the image line of $H$ and $K$ its radical.
These two spaces vary holomorphically on the open set in question,
by a nonzero minor of $H$. For a local generator $v$ of $U$ we have
$H(v,v)=\tau_0 v$,
$\tau_0\ne0$, $H(K,I)=0$, $L(v,k)=0$ and $L(k,v)=2vk$ for $k\in K$.

Write $B_s i=T(s,i)$. Differentiating $L(v,k)=0$ gives
\[
 L(D_sv-B_sv/2,k)+L(v,D_sk)+L(B_sk,v)/2=0 .
\]
Project modulo $v$ and choose $k$ equal at the point to the
$K$-component of $D_sv-B_sv/2$. This component is zero. Comparing
the $vK$ components gives $B_sk\in\C v$. For the pair $p,k$ we have
$\kappa_k=0$ in \eqref{def-J}, so $L(\kappa_p,k)\in\C v^2$ by \eqref{square}.
For the product $\widetilde L=(S^2\pr_K)L|_{K\otimes K}$, which
has diagonal $k^2$, this says $\widetilde L(\pr_K \kappa_p,k)=0$.
The map $k\mapsto\pr_K \kappa_p$ is linear, so Lemma~\ref{Jordan} with
zero right hand side gives $\kappa_p\in\C v$.
Thus $L(\kappa_p,k)=0$ and \eqref{square} gives $Bk=0$. Returning to the
differentiated equation gives $D_V K\subset K$, $D_Iv\in\C v$.
The space $K$ is parallel and annihilates the torsion, so $D_KT=0$.

Normalize $v$ by a parallel covector, so that $D_Iv=0$. Replace the
pair $p,v$ in \eqref{square} by $p,v+k$. Both corrected derivative
vectors are unchanged, whence $L(\kappa_p,k)=0$ for all $k\in K$ and
$\kappa_p\in\C v$ for the original pair, by taking $k$ equal to its
$K$-component. Write $Bv=\mu v+b$ with $b\in K$.
Then $v(\mu)=\tau_0$, $D_vb=0$ and $\kappa_v=\tau_0 v$. It follows that
\[
              \tau_0 L(v,p)\equiv 3\mu v b+\tfrac32 b^2\pmod{\C v^2}.
\]
Differentiate along $v$ using $D_v(L(v,p))=-L(Bv,v)$. If $b\ne0$,
the $S^2K$ part gives $v(\tau_0)=0$ and the $vK$ part gives
$3vb=-2vb$, a contradiction. Thus $L(v,p)\in\C v^2$ and $\C v$
is invariant in $V$.
\end{proof}

We can now exclude invariant subbundles of rank two. When $n\ge4$
their codimension is at least two, so Lemma~\ref{det} applies.
When $n=3$ these subbundles are hyperplanes. Here we must also
consider the possibility of a line invariant only inside the
two-plane.
\begin{lemma}\label{no-plane}
Under the non-K\"ahler assumption there is no invariant two-plane
bundle on a nonempty open set.
\end{lemma}
\begin{proof}
Suppose $I$ is such a bundle. We first work on $M$.
Shrink about a point where $\Jc\ne0$ and there is no ambient
invariant line, by Lemmas~\ref{Jzero} and \ref{det}. By
Lemma~\ref{preserve} we may complexify and keep both exclusions
throughout a smaller product neighbourhood. For $n\ge4$ we can
also impose $T(I,I)\ne0$ and exclude lines invariant in $I$, by
Lemma~\ref{det} with $q=n-2\ge2$. Lemma~\ref{two-plane} then gives a
contradiction on every slice.

\smallskip
\noindent\emph{The case $n=3$.}
If $T(I,I)$ vanishes on a real open set, it vanishes on
a product and both alternatives of Lemma~\ref{abel} are impossible
there. Thus we can shrink where $T(I,I)\ne0$. At any point without
a line invariant in $I$ the same holds in a neighbourhood by
compactness of the projective fibre. Lemma~\ref{two-plane} excludes
this. Hence the internal line exists and is unique and analytic by
the graph argument in Lemma~\ref{preserve} applied within $I$.

On a slice let $v$ generate this line. Lemma~\ref{preserve} on the
leaves gives $T(I,I)=\C v$ and $D_Iv\in\C v$. Normalize $v$ by a fixed
parallel covector, so $D_Iv=0$. Choose $w\in I$ by $T(w,v)=v$ and
$L(v,w)=0$. These conditions determine $w$ uniquely, since $L(v,v)=v^2$.
Lift a nonzero parallel quotient vector to $p$ by requiring
$L(w,p)=Fv^2$. The lift is unique since $L(w,v)=2vw$ and
$L(w,w)=w^2$. Write
\begin{equation}\label{frame3}
 \begin{aligned}
 L(v,p)&=A v^2+2Bvw+Cw^2,& L(w,p)&=Fv^2,\\
 T(p,v)&=d_0v+g_0 w,& T(p,w)&=a_0v+bw,\\
 D_pv&=\alpha_0v+\beta_0w,& D_pw&=rv+tw,\quad D_s p=x_s v+y_s w.
 \end{aligned}
\end{equation}
At every point $(B,C)\ne(0,0)$, since otherwise $\C v$ would be
an invariant line in $V$ at that point. Differentiating $L(v,w)=0$ along $v,w$
gives $D_vw=v+\ell w$, $D_ww=\ell_2w$. For the pair $w,v$ in \eqref{square},
$\kappa_v=-\ell v$, $\kappa_w=(1/2-\ell_2)v$, so $\ell_2=2$. Thus
\[
       [v,w]=2v+\ell w,\qquad w(\ell)=-4\ell,
\]
the latter by commuting $D_v,D_w$ on $w$. The derivative of
$L(v,w)=0$ along $p$ gives $b=B$, $2\beta_0=g_0+C$, $2r=A-a_0$.

Since $[v,p],[w,p]\in I$, flatness implies $D_vD_pv=D_wD_pv=0$.
Hence $v(\beta_0)=-\ell\beta_0$, $w(\beta_0)=-2\beta_0$.
The $vw,w^2$ components of the derivatives of $L(v,p)$ along $v,w$
in \eqref{transport} are
\[
 \begin{array}{ll}
 v(B)=-2\beta_0-\ell B,&w(B)=-3B,\\
 v(C)=-2\ell C,&w(C)=-4C-\beta_0 .
 \end{array}
\]
For example, $2v(B)+2\ell B+2C=-2g_0$. Evaluating $[v,w]B$ in two ways
gives $2\beta_0-4\ell B=-4\beta_0-5\ell B$, or $6\beta_0+\ell B=0$.
The two terms have $w$-derivatives equal to $-2$ and $-7$ times
themselves. It follows that $\beta_0=\ell B=0$, $g_0=-C$.
The normalization of $v$ gives $\alpha_0=0$, so $v$ is parallel.

Differentiate $L(w,p)=Fv^2$ along $v,w,p$ and take its $vw,w^2$
components. Next differentiate $L(v,p)$ along $p$. This gives
\begin{align}
 D_vp&=-Bv-2Cw,\quad D_wp=Bw,\quad D_pp=(a_0-r)(Bv+Cw),\notag\\
 p(B)&=-(t+d_0)B-Cr,\quad p(C)=-(2t+d_0)C,\label{pB}\\
 p(A)&=-d_0A+CF+(a_0-3r)B.\notag
\end{align}
For the last line use
$D_p(L(v,p))=-d_0L(v,p)+CFv^2+x_p v^2$.
In particular
\[
 [v,p]=(d_0-B)v-3Cw,\qquad [w,p]=(a_0-r)v+(2B-t)w .
\]
The two commutators $[D_v,D_p]w$ and $[D_w,D_p]w$ therefore give
\begin{equation}\label{rt}
 \begin{array}{ll}
 v(r)=d_0-B-t+\ell r,&v(t)=p(\ell)+(d_0-B)\ell -6C,\\
 w(r)=r+a_0,&w(t)=(a_0-r)\ell +4B-2t .
 \end{array}
\end{equation}

Suppose $BC\ne0$ on an open set. Then $\ell=0$, so $v(B)=v(C)=0$
and $v(t)=-6C$. We evaluate the same bracket on $C$ and $B$.
By \eqref{pB},
\[
       -(2v(t)+v(d_0))C=-3Cw(C)=12C^2,
\]
whence $v(d_0)=0$. By \eqref{pB} and \eqref{rt} we also have
\[
 \begin{aligned}
 9BC=-3Cw(B)=[v,p]B
  &=-(v(t)+v(d_0))B-Cv(r)\\
  &=6BC-C(d_0-B-t).
 \end{aligned}
\]
Since $C\ne0$, this implies $t-d_0=2B$. Applying $v$ gives
$-6C=0$, a contradiction.

Next suppose $C=0$ and $B\ne0$ on an open set. Again $\ell=0$. The $w$ component of
$[D_w,D_p]p=D_{[w,p]}p$ gives $-p(B)-Bt=d_0B=(2B-t)B$, so
$d_0+t=2B$ and $p(B)=-2B^2$. Evaluating $[w,p]B$ gives
$6B^2=-3B(2B-t)$ since $v(B)=0$. Thus $t=4B$, which is incompatible
with $w(t)=4B-2t$ and $w(B)=-3B$.

If $B$ were nonzero at a point, it would be nonzero in a
neighbourhood. The first case would force $C=0$ there, and
the second would give a contradiction. Thus $B=0$ and $C\ne0$
throughout the neighbourhood. By \eqref{pB},
$r=0$. Equation~\eqref{rt} gives $a_0=0$, $d_0=t$. Hence $A=F=0$
by $2r=A-a_0$ and the equation for $p(A)$. We have $D_pp=D_wp=0$.
The $w$ component of $[D_v,D_p]p=D_{[v,p]}p$ gives
$2(p(C)+tC)=-2d_0C$. With \eqref{pB} this forces $t=d_0=0$.
The frame now satisfies
\begin{equation}\label{special}
 \begin{gathered}
 T(w,v)=v,\quad T(v,p)=Cw,\quad T(w,p)=0,\\
 L(v,w)=L(w,p)=0,\quad L(v,p)=Cw^2,\\
 D_vw=v+\ell w,\quad D_ww=2w,\quad D_pw=0,\quad [v,p]=-3Cw.
 \end{gathered}
\end{equation}

\smallskip
\noindent\emph{The global obstruction.}
We now return to the compact manifold $M$.
Choose the initial covector and quotient frame parallel and holomorphic
in the slice parameters. The normalizations in \eqref{frame3} use
linear equations of constant rank. The preceding identities thus
hold on a product neighbourhood. In particular $\beta_0=0$, $B=0$
and then $C\ne0$ on a real open set, since we have excluded an
ambient invariant line there. Taking traces in \eqref{special} gives
\[
 Wv=v,\qquad Ww=2w,\qquad Wp=3p,\qquad
 \eta(v)=\eta(p)=0,\quad \eta(w)=1 .
\]
By Lemma~\ref{analytic} the characteristic polynomial of $W$ is the
same everywhere. Write $E_1,E_2,E_3$ for its global real analytic
eigenline bundles.

If $k=3,4$, then $U^\flat=\Ric^{(4)}-\Ric^{(1)}$ is Hermitian and
closed. Thus $W$ is self-adjoint by \eqref{W} and
$\Omega=\ii W^\flat$ is a positive closed form. Moreover
$\psi=\partial\eta$ satisfies $\dbar\psi=0$. Stokes' theorem gives
\[
  0=\int_M\partial(\eta\wedge\bar\psi\wedge\Omega)
    =\int_M\psi\wedge\bar\psi\wedge\Omega .
\]
Hence $\psi=0$, contrary to $\partial\eta(v,p)=3C$ in \eqref{special}.

Let $k=1$. We first show that $\eta$ has a zero. Indeed $\eta$ annihilates
$E_1$ and $E_3$ everywhere. If $\eta$ were nowhere
zero, there would be a global real analytic $w\in E_2$ with $\eta(w)=1$.
On the initial open set $\tr(D_\bullet w)=3$ and thus $\divg_g w=4$.
Analytic continuation contradicts \eqref{div}.

At a zero $o$ of $\eta$ take local real analytic frames $V_1,E,Y$ of
the three eigenlines and let $\epsilon$ be dual to $E$ in this frame.
Put $b=\eta(E)$. Rewriting \eqref{special} under arbitrary rescalings
of the eigenvectors and extending the resulting tensor identities gives
\[
 \begin{gathered}
 \eta=b\epsilon,\quad T(E,V_1)=b V_1,\quad
 T(V_1,Y)=b\tau E,\quad T(E,Y)=0,\\
 L(E,Y)=0,\quad L(E,V_1)=2EV_1,\quad L(V_1,Y)=\tau E^2 .
 \end{gathered}
\]
Here $\tau$ is the $E^2$ coefficient of $L(V_1,Y)$, so no division by
$b$ is involved. At $o$, $T=0$. Define
$\langle B_0,X\rangle=(\dbar b)(\bar X)/(2d)$ at $o$.
All derivatives of frame vectors in the barred derivative of these
torsion equations are multiplied by $b$ or $T$. Thus \eqref{L} gives
\[
 \begin{aligned}
 0&=(E+\Pi E)Y-(\Pi Y)E,\\
 2EV_1&=(E+\Pi E)V_1-(\Pi V_1)E-B_0V_1,\\
 \tau E^2&=(V_1+\Pi V_1)Y-(\Pi Y)V_1-\tau B_0 E .
 \end{aligned}
\]
The first two equations give $\Pi E=\rho E$, $\Pi Y=(1+\rho)Y$,
$\Pi V_1=\rho_1 V_1$ and $B_0=(\rho-1-\rho_1)E$. The $V_1Y$
coefficient in the last equation gives $\rho_1=\rho$, so $B_0=-E$.
Consequently $U/(2d)=-E\otimes\epsilon$. In the adjoint of \eqref{W}
pair each of $V_1,E$ with itself. For either eigenvector $a$,
$\langle W^*a,a\rangle=\langle a,Wa\rangle$. Dividing by the
respective squared norms gives $h\rho=1$ and $h\rho-1=2$ without
assuming that the eigenlines are orthogonal. This is impossible.
\end{proof}

\subsection{Relations between two columns of \texorpdfstring{$L$}{L}}\label{sec-rel}
We can now study the kernel of the restriction of $L$ to
$V\otimes P$. For an $r$-plane $P\subset V$ put
$K_P=\ker(L|_{V\otimes P})$.
We call $L_x$ the column of $x$. When $P=\Span\{x,y\}$,
the map on $V\otimes P$ has columns $L_x,L_y$.
In \cite[Proposition B.1]{WZ} a relation between these columns
leads either to a proper invariant subspace or to a symmetry of
$L$. The first case is excluded there by \cite[Proposition A.1]{WZ}.
We have so far excluded only invariant lines and two-planes.
For an invariant subspace of higher dimension we shall use the
dependence of the relation on $x$ and $y$.

We introduce the first variation along the ray of velocity $x$ on a
slice. Parallel translation identifies the tangent spaces with $V$.
Along $p_t=\exp_o(tx)$ let $\Phi_x(t)$ solve
\[
 \Phi_x(0)=0,\qquad \Phi'_x(0)=\Id,\qquad
                  \Phi_x''(t)=-\Phi'_x(t)\,T_x(p_t).
\]
Write $w_x(t)=t\Phi_x(t)^{-1}-\Id$ with the removable value at zero.
We use the following facts for the potential constructed after
Lemma~\ref{analytic}.
\begin{lemma}[{\cite[Lemma 4.1, (9) and Lemma 4.5]{WZ}}]\label{variation}
The space $I_x$ stays fixed along $p_t$. For $w=w_x(t)y$ and
$P=\Span\{x,y\}$ we have
\begin{equation}\label{variation-eq}
 w=\tfrac t2 v+\tfrac{t^2}6 \kappa_x+O(t^3),\qquad
              w^2-L(\tfrac t2v-w,y)\in I_x .
\end{equation}
In particular $w^2\in L_P$.
\end{lemma}
To check the normalization, the equation for $\Phi_x$ gives
\[
 \Phi_x(t)=t\Id-\tfrac{t^2}{2}T_x+
       \tfrac{t^3}{6}\big(T_x^2-(D_xT)(x,\cdot)\big)+O(t^4).
\]
Inverting $\Phi_x(t)/t$ gives the coefficient $\kappa_x/6$ in
\eqref{variation-eq}, with the sign convention of \eqref{chern}.
Comparing the coefficients of degree three for both orders gives
\begin{equation}\label{third}
                         v\kappa_x,\ v\kappa_y\in L_P.
\end{equation}
For internal pairs in a parallel invariant subspace $I$ the same
calculation gives membership in $L(I,P)$ on its leaves.

Suppose now that $K_P\ne0$ for general $P$ on an open set of
base points.
By Lemma~\ref{gauss} this kernel is a line. For a general ordered basis
$x,y$ write its generator as
\[
 a_x(y)\otimes y-a_y(x)\otimes x,\qquad
                 L(a_x(y),y)=L(a_y(x),x).
\]
Both coefficients are nonzero since the individual columns are
injective. Rescaling either basis vector or the generator leaves
the directions $[a_x(y)]$ and $[a_y(x)]$ unchanged.
Let $I$ be the span of all $a_x(y)$ for general $x,y$, and $m=\dim I$.

\Needspace{6\baselineskip}
\begin{lemma}\label{relation}
One has $L(I,V)=S^2 I$. For $m>1$ one of the following holds.
\begin{enumerate}
\item There is a linear map $\Theta:V\to I$ onto $I$ with
$L(\Theta x,y)=L(\Theta y,x)$.
\item For a fixed general $x$, $[a_x(y)]$ varies with $y$, the vectors
$a_x(y)$ span $I$, and $m<n$. For general $y,z$ one has
\begin{equation}\label{pencil}
 a_x(y+tz)\in\Span\{a_x(y),a_x(z)\},\qquad
 L(a_x(y),V)\subset L(I,x)+L(I,y)
\end{equation}
where the first inclusion is for general $t$.
\end{enumerate}
\end{lemma}
\begin{proof}
We follow the dimension argument of \cite[Lemma B.3]{WZ},
keeping $m=\dim I$ throughout. The last dimension count excludes
$m=n$ in the second alternative, so that this alternative still
has to be treated when $I$ is proper.
Polarization gives $S^2I\subset L(I,V)$.
The directions of the two coefficients are rational by minors.
If the first depends on $x$ alone, write it as
$[a(x)]$. A constant direction gives $m=1$ and $L(I,V)$ has dimension
one by the kernel relation. Otherwise for fixed general $x$,
$L_x^{-1}L(a(x),\cdot)$ represents the nonconstant projective map
$[a(y)]$. Choose one linear representative $\Theta$. For each general
$x$, $L_x^{-1}L(\Theta x,\cdot)$ is proportional to $\Theta$, since
two such linear maps are proportional by evaluating on sums of vectors
with independent images. Evaluation at $x$ fixes the factor as one.
The symmetric bilinear map $(x,y)\mapsto L(\Theta x,y)$ factors
through $V/\ker\Theta$ in both arguments. Hence its image spans a
space of dimension at most $\binom{m+1}2$. This proves the equality
in the first alternative.

If $[a_x(y)]$ varies with $y$, take the coefficient of $y$ in the second
slot of $K_{\Span\{x,y,z\}}$. By \eqref{dimension} its image has dimension
at most two, since $K_{\Span\{x,z\}}$ is in the kernel. The image contains
$a_x(y+tz)$, including the limiting directions at zero and infinity,
which are distinct for general $y,z$. It also contains $a_z(y)$.
This proves the first inclusion of \eqref{pencil}. As $y,z$ vary,
the vectors $a_z(y)$ span $I$, so the vectors $a_x(y)$ already span
$I$ with $x$ fixed. Differentiating the kernel relation with respect to $y$
gives the second inclusion, since both coefficients vary in $I$.
Choose general $y_1,\ldots,y_m$ such that $a_i=a_x(y_i)$ form a basis
of $I$. Starting with $L(I,x)$, add $L(a_i,V)$ in order.
By \eqref{pencil}, the $i$th addition increases the dimension
by at most $m-i$, since the independent elements $L(a_j,y_i)$
for $j\le i$ are already present. Here the last one lies in $L(I,x)$
by the kernel relation and independence follows from injectivity of
$L_{y_i}$. Thus $\dim L(I,V)\le m+\sum_i(m-i)=\dim S^2I$, proving
equality. If $m=n$, the first increment is at most $n-2$, since
$L(a_1,\cdot)$ modulo $L(I,x)$ kills $x,y_1$. This is impossible.
\end{proof}

All choices can be made on a smaller open set. In a chart a polynomial
generator of the kernel is obtained by clearing denominators of minors.
The span of its first coefficients equals the span of the coefficients
of the polynomials in the two velocities. Take the maximal rank of
this finite family. Variation of the direction is detected by taking
the wedge of the coefficients for two different second velocities.
We can thus make the alternative constant locally. By Lemmas
\ref{det} and \ref{no-plane}, $m\geq3$. By Lemma~\ref{preserve},
$D_V I\subset I$ and $T(V,V)\subset I$, also trivially if $I=V$.

\begin{lemma}\label{symrel}
The first alternative in Lemma~\ref{relation} implies $\Jc=0$ on an
open set.
\end{lemma}
\begin{proof}
Put $N=\ker\Theta$. Then $L(I,N)=0$ and $I\cap N=0$ by the diagonal
condition. Hence $V=I\oplus N$ and $N=\{w:L(I,w)=0\}$. In particular
$N$ varies smoothly. Denote by $Q$ the projection onto $I$ along $N$,
put $H=(\Theta|_I)^{-1}$ and define $G(ij)=L(\Theta i,j)$ for $i,j\in I$.
Since its image contains all squares, $G:S^2I\to S^2I$ is invertible.
We have
\begin{equation}\label{Gin}
           L(i,y)=G((Hi)(Qy)),\qquad G^{-1}(i^2)=(Hi)i.
\end{equation}

For $i,j\in I$, put $P=\Span\{i,j\}$, $v=T(i,j)$. On the leaf,
\eqref{square} gives
\[
             \tfrac32(Hv)v=(H \kappa_j)i-(H \kappa_i)j.
\]
If $v\notin P$, projecting modulo $P$ gives $Hv\in P$. Moreover
$2G^{-1}(v \kappa_i)=(Hv)\kappa_i+(H\kappa_i)v\in PI$ by \eqref{third}, so
$H\kappa_i\in P$ and similarly $H\kappa_j\in P$. The right hand side would
lie in $S^2P$ and the left hand side would not. Thus
$T(i,j)=\mu(i)j-\mu(j)i$ on $I$, with $(m-1)\mu(i)=\tr_I T_i$.
For three independent inputs \eqref{cyc} gives symmetry of $D\mu$ on
$I$. Set $F(i,j)=(D_i\mu)(j)+2\mu(i)\mu(j)$. Substitution in
\eqref{square} and $L(v,v)=v^2$ yield
\[
            2F(i,j)ij-F(i,i)j^2-F(j,j)i^2=0.
\]
Hence $F=0$ and $\Jc$ vanishes on internal pairs.

For $w\in N$ differentiate $L(i,w)=0$ along $i$. Using
\eqref{transport} and \eqref{Gin} gives
\[
                 (Hi)(QD_iw)=(HT(w,i))i .
\]
If $H$ is nonscalar, then $Hi$ and $i$ are generally independent, so
$T(w,i)$ is proportional to $i$ for all $i$. On an open set where $H$
is scalar we have $L(i,j)=ij$. There $(D_wL)(i,j)=0$, so
$T(w,i)j=T(w,j)i$ by \eqref{transport}. The scalar case is characterized
intrinsically by $L(i,j)=ij$, by the symmetry of $L(\Theta i,j)$.
Thus, also at boundary points by continuity, there exists a linear
form $\chi$ on $N$ satisfying
\[
             T(w,i)=QD_iw=\chi(w)i .
\]
Differentiating $L(i,w)=0$ along $j\in I$ further gives
$\chi(w)(L(i,j)-ij)=0$. For $s,w\in N$ both corrected derivatives in
\eqref{square} belong to $I$. Thus $T(s,w)=0$, and differentiation
of $L(i,w)=0$ along $s$ gives $L(i,QD_sw)=0$ for all $i$, whence
$D_s w\in N$.

If $\chi=0$ identically, $N$ is parallel and annihilates $T$.
Equation~\eqref{cyc} gives $D_NT=0$, so the internal conclusion suffices.
This includes $I=V$. Otherwise work where $\chi\ne0$.
Here $L(i,j)=ij$, and $0=(D_iL)(i,j)=L(T(i,j),i)$ implies $T(I,I)=0$.
Extend $\chi$ by zero on $I$. Then
\[
  T(x,y)=\chi(x)Qy-\chi(y)Qx,\qquad (D_s Q)y=-\chi(y)Qs .
\]
The two derivatives of $Q$ cancel in $D_sT$. Since $\rk Q=m\geq3$,
\eqref{cyc} on triples with $Qx,Qy,Qs$ independent gives symmetry of
$D\chi$. Put $F(s,x)=(D_s\chi)(x)+2\chi(s)\chi(x)$.
Substitution in \eqref{square} now gives
\[
 2F(x,y)(Qx)(Qy)-F(x,x)(Qy)^2-F(y,y)(Qx)^2=0.
\]
Again $F=0$, so $\Jc=0$.
\end{proof}

\subsection{The case of a varying coefficient}
We shall first recover an exterior product on $I$ by factoring
out the image of one column. This will give the explicit expression
\eqref{shift-table}. The important case is again that of a
hyperplane, where we shall use the zeros of the torsion form.
Assume the second alternative in Lemma~\ref{relation} and fix a general
$x$. Write $U=L(I,x)$ and $B(i,y)=L(i,y)\bmod U\in S^2I/U$.
Then $\dim(S^2I/U)=\binom m2$. For general $y$ the kernel of $B(\cdot,y)$
is $\C a_x(y)$, by injectivity of $L_x$ and uniqueness of the relation.

\begin{lemma}\label{wedge}
There exist a surjection $A_x:V\to I$ and an isomorphism
$F_x:\Lambda^2I\to S^2I/U$ such that
\[
                A_xx=0,\qquad B(i,y)=F_x(i\wedge A_xy).
\]
\end{lemma}
\begin{proof}
Choose general $y_i$ so that $a_i=a_x(y_i)$ form a basis of $I$.
In \eqref{pencil} the two coordinates of $a_x(y_i+t y_j)$ in
$\Span\{a_i,a_j\}$ are generally nonzero, by the distinct limiting
directions. Since $B(a_i,y_i)=0$, the equation for the kernel gives
collinearity of $B(a_i,y_j)$ and $B(a_j,y_i)$. Both are nonzero.
By \eqref{pencil}, $B(a_i,V)\subset B(I,y_i)$, which is spanned
by $B(a_j,y_i)$ for $j\ne i$. Since all $B(a_i,V)$ together span
$S^2I/U$, the $\binom m2$ lines just obtained form a direct sum.

Choose generators $b_{ij}=-b_{ji}$ and write
$B(a_i,y)=\sum_{j\ne i}c_{ij}(y)b_{ij}$. The linear form $c_{ij}$
is nonzero on $y_j$ and vanishes on $y_l$ for $l\ne j$.
For a general kernel vector $\sum t_i a_i$, all $t_i$ are nonzero
and $t_i c_{ij}=t_j c_{ji}$. Thus for distinct $i,j,k$,
\[
                c_{ij}c_{jk}c_{ki}=c_{ji}c_{kj}c_{ik}.
\]
Unique factorization and evaluation on the $y_l$ show that $c_{ij}$
is proportional to $c_{kj}$. Here $m\ge3$ is essential. Write
$c_{ij}=u_{ij}\ell_j$ for nonzero constants $u_{ij}$. At a general
$y_*$ put $d_i=t_i(y_*)/\ell_i(y_*)$, so $d_i u_{ij}=d_j u_{ji}$.
Now take
\[
 A_x y=\sum_i d_i\ell_i(y)a_i,\qquad
 F_x(a_i\wedge a_j)=u_{ij}b_{ij}/d_j.
\]
The values on $y_l$ give surjectivity and $B(I,x)=0$ gives $A_xx=0$.
\end{proof}

\begin{lemma}\label{shift}
In the second alternative of Lemma~\ref{relation}, $m=n-1$ and there
is a smooth local frame $e_0,e_1,\ldots,e_m$ with $I=\Span\{e_1,\ldots,e_m\}$
and
\begin{equation}\label{shift-table}
 L(e_i,e_j)=
 \begin{cases}
  \displaystyle\sum_{k=i}^j e_k e_{i+j-k},&i\le j,\\[3pt]
  \displaystyle-\sum_{k=j+1}^{i-1}e_k e_{i+j-k},&i>j .
 \end{cases}
\end{equation}
\end{lemma}
\begin{proof}
Use the maps of Lemma~\ref{wedge}. For general $y,z$ write
$L(a,z)=L(b,y)$ for the kernel relation. Reducing modulo $U$ gives $a\wedge A_xz=b\wedge A_xy$. Whether this
is zero or not, $a,b$ lie in $\Span\{A_xy,A_xz\}$. But $a$ is
proportional to $A_yz$. In the quotient by $\C A_xy$, the maps
$z\mapsto A_yz$ and $z\mapsto A_xz$ are pointwise proportional, and
the latter has rank $m-1\ge2$. Thus the two quotient maps are
proportional by a constant. Putting $z=x$ gives
$A_yx\in\C A_xy$. For general $x,y$ both are nonzero.
The relation for $x,y$ therefore has proportional first coefficients.

Write $A=A_x$. We have $L(Ay,y)=f(y)L(Ay,x)$ for a rational homogeneous
function $f$ of degree one. The linear components of $L(Ay,x)$ span
at least two dimensions and have no common factor. Thus $f$ is linear.
Substitution of $y+tx$ gives $f(x)=1$. With $H=\ker f$ we obtain
\begin{equation}\label{shift-alt}
       A(H)=I,\quad L(Ai,i)=0,\quad L(Ai,j)=-L(Aj,i)\quad(i,j\in H).
\end{equation}
There is no eigenline of $A$ in $D_0=H\cap I$. Indeed a nonzero
eigenvalue is impossible by the diagonal identity. If $Ai=0$ there,
then $L(I,i)=0$ by \eqref{shift-alt}, so $i=0$. Hence $D_0$ has
codimension one in $I$. Put $D_{-1}=I$ and
$D_{j+1}=\{i\in D_j:Ai\in D_j\}$. The dimension decreases by at
most one since $AD_j\subset D_{j-1}$, and it must decrease while
$D_j\ne0$, for otherwise there is an eigenline. Take
$0\ne e_1\in D_{m-2}$ and put $e_i=A^{i-1}e_1$ for $1\le i\le m$.
These vectors cross the successive spaces of the flag, giving a basis
of $I$ with $D_0=\Span\{e_1,\ldots,e_{m-1}\}$. Take $e_0\in H$ with
$Ae_0=e_1$. It is outside $I$ by the same flag.

For $i>0,j<m$, $L(e_i,e_j)=-L(e_{j+1},e_{i-1})$. Adjacent reversed
entries vanish, and the formula for $i\le j$ follows by adding
$2e_ie_j$ to the inner sum, using polarization. This proves
\eqref{shift-table} on the indicated vectors. Contraction over $I$
gives $W_Ie_i=(m+1-i)e_i$ for $i>0$, since each $j\ge i$ contributes
$e_i$ and each $j<i$ contributes zero. Thus $\det W_I=m!$ on an
open set. If $n-m\ge2$, this contradicts \eqref{det-int} by analyticity.

We now have $W e_i=(n-i)e_i$ for $0\le i\le m$. Choose smooth nonzero
$e_0,e_1$ in the first two eigenlines and determine $e_{i+1}$ in its
eigenline by $L(e_{i+1},e_{i-1})=-e_i^2$. Existence follows from
the pointwise frame just obtained. If the initial rescalings are
$a_0,a_1$, the subsequent ones are $a_0(a_1/a_0)^i$, and so preserve
every entry of \eqref{shift-table}.
\end{proof}

\begin{lemma}\label{no-table}
The table \eqref{shift-table} cannot hold on a nonempty open subset
of $M$ for any $m=n-1\ge3$.
\end{lemma}
\begin{proof}
Suppose otherwise. By analyticity, the characteristic polynomial
of $W$ is $\prod_{j=1}^n(t-j)$ on $M$. The spectral projectors are
polynomials in $W$. Write $E_i=\ker(W-(n-i)\Id)$ for the resulting
global real analytic line bundles. In a frame as in Lemma~\ref{shift} put
\[
 J=\bigoplus_{i=0}^{m-1}E_i,\quad z=e_m,\quad
 r=e^m,\quad \lambda=e^{m-1},\quad A e_i=e_{i+1}\quad(0\le i<m).
\]
Contracting \eqref{shift-table} gives
\[
 \begin{gathered}
 \iota_r L(x,y)=r(y)x\quad(x,y\in V),\qquad
 \iota_\lambda L(x,i)=\lambda(i)x\quad(x,i\in J),\\
  \iota_\lambda L(x,z)=Ax,\quad L(Ax,y')=-L(Ay',x)\quad(x,y'\in J).
 \end{gathered}
\]
Put $\rho_s=D_s r$. Differentiating the first identity and using
\eqref{transport} yields
\begin{equation}\label{right}
 2\rho_s(y)x-2\iota_{\rho_s}L(x,y)
        =r(y)T(x,s)+r(s)T(x,y)+r(x)T(s,y).
\end{equation}
For $s\in J$ take $x=e_{i+1}$, $y=e_i$, $0\le i\le m-2$.
The corresponding entries vanish, so $\rho_s|_J=c_s\lambda|_J$.
Taking $x,s\in J$ and $y=z$ gives $T(x,s)=-2c_sAx$. Putting $x=s$
shows $c_s=0$ by injectivity of $A$. Now \eqref{right} with $s=z$
and $x,y\in J$ similarly gives $\rho_z|_J=b\lambda|_J$. Taking
$s=y=z$ finally gives
\begin{equation}\label{shift-T}
                 T(J,J)=0,\qquad T(z,i)=bAi\quad(i\in J).
\end{equation}

Now put $y=e_{m-1}$. Since $r(y)=0$, we have $r(D_z y)=-\rho_z(y)=-b$.
Taking traces in \eqref{shift-T} gives $\eta=-b\lambda$.
In particular $\eta$ annihilates $E_i$ for $i\ne m-1$. These
vanishings hold everywhere by analyticity. We claim that $\eta$
has a zero.

If not, there is a unique global real analytic section $y$ of
$E_{m-1}$ with $\eta(y)=-1$. On the initial open set, rescale
all frame vectors by the same function so that $e_{m-1}=y$.
Then $b=1$, $T(y,z)=-z$ and $r(D_z y)=-1$ in this frame.
For $s\in J$, \eqref{transport} gives $D_sL=0$. Indeed this is
immediate on $J\times J$, and on $(z,i)$ for $i\in J$ the two
remaining terms add up to $L(As,i)+L(Ai,s)=0$.
Consequently $D_sW=0$ and $D_s$ preserves every eigenline.
Write $D_y y=\tau y$. As $D_y z\in\C z$, we get
\[
 (D_yT)(y,z)=\tau z,\qquad \kappa_y=(\tau+\tfrac12)z
\]
for the ordered pair $y,z$. Contracting \eqref{square} with $r$
gives $-\kappa_y=3z/2$, so $\tau=-2$. Therefore
\[
   \divg_g y=\tr(D_\bullet y)+\eta(y)=\tau+r(D_z y)-1=-4 .
\]
By analyticity this holds on $M$, contrary to \eqref{div}.

The following identities are independent of the choice of frame.
For $z\in E_m$ and $i\in J$ we have
\[
   T(J,J)=0,\qquad T(z,i)=\iota_\eta L(z,i)-\eta(i)z .
\]
Indeed $\iota_\lambda L(z,i)=\lambda(i)z-Ai$ by polarization.
Thus both identities extend to $M$, including the zero set of
$\eta$. At a zero $o$ we obtain $T=0$. Differentiating $T(i,j)=0$
for sections $i,j$ of $J$ in barred directions now gives
$(\nabla''T)(i,j)=0$ at $o$, since all terms involving derivatives
of the sections contain $T(o)$. Hence
\[
       L(i,j)=ij+(\Pi i)j-(\Pi j)i \qquad(i,j\in J_o).
\]
Take $0\ne Z_j\in E_j(o)$ for $j=0,1,2$. All three lie in $J_o$
because $m\ge3$. By \eqref{shift-table} and the analytic spectral
projectors,
\[
   L(Z_1,Z_0)=L(Z_2,Z_1)=0,\qquad L(Z_2,Z_0)\in\C Z_1^2 .
\]
The two zero products imply successively that $\Pi Z_j=(a_0-j)Z_j$
for some $a_0$. Thus $L(Z_2,Z_0)=-Z_2Z_0$, which is not in
$\C Z_1^2$. This proves the lemma.
\end{proof}

\begin{lemma}\label{inject}
At a general point and for a general two-plane $P$, the map
$L:V\otimes P\to S^2V$ is injective. In particular the non-K\"ahler
assumption forces $n\ge4$.
\end{lemma}
\begin{proof}
Suppose injectivity fails for general $P$ on a real open set.
After shrinking, we are in one of the alternatives of
Lemma~\ref{relation}, with $m\ge3$. The first contradicts Lemmas
\ref{symrel} and \ref{Jzero}. The second gives \eqref{shift-table}
by Lemma~\ref{shift}, contrary to Lemma~\ref{no-table}.
Failure for general $P$ is
an analytic condition on the base point, by expansion of the maximal
minors in plane coordinates. This proves the first assertion.
For $n=3$ work on a real open set where $\Jc\ne0$ and a plane
$P=\Span\{x,y\}$ can be chosen with $T(x,y)\notin P$ and injective
restriction. Such a set exists by the first assertion and
Lemma~\ref{Jzero}, since the two open conditions on the plane are
both dense. The domain and range have dimension six. At each such
real point Lemma~\ref{small}(2), applied on the slice through that
point, gives $\Jc=0$ at the point itself, a contradiction.
\end{proof}

\section{First variations of geodesic triangles}\label{sec-rays}
We continue under the assumption that $g$ is not K\"ahler.
By Lemma~\ref{inject}, $n\ge4$. We specify the open set on which
we shall work in the rest of the proof. For each rank, the locus
of invariant subspaces is analytic by Lemma~\ref{preserve}. If it
is proper, avoid it. Otherwise let $I$ denote the corresponding
global subbundle. In this case $T(I,I)\ne0$ on a dense open set.
For codimension at least two this follows from Lemma~\ref{det}.
In codimension one, vanishing on a real open set would give the
same identity on a product neighbourhood where $\Jc\ne0$ and
there is no invariant line, contrary to Lemma~\ref{abel}.
Here and below we use Lemmas~\ref{det} and \ref{Jzero} to exclude
an invariant line and the identity $\Jc=0$ on open sets.

There are only finitely many ranks to consider. Start at a real
point satisfying these exclusions, with $\Jc\ne0$, and with a
two-plane as in Lemma~\ref{inject} on which the torsion is not
tangent. Such a plane exists by Lemma~\ref{Jzero}. After shrinking,
all these open conditions persist throughout a product neighbourhood.
The continuing subbundles there are unique by Lemma~\ref{preserve}.
Thus we may work on the slices of this neighbourhood, including
when we pass to an open subset of a slice. We follow
\cite[Section 8]{WZ} in proving that the variations associated with
a general two-plane span a three-dimensional space.

\subsection{The rank of the torsion}
To exclude rank one, Wang--Zheng \cite[Lemma 8.8]{WZ} use
a curvature identity modulo the image line of $T$. In our case the terms
$(\Pi x)y-(\Pi y)x$ in \eqref{L} need not disappear in this quotient.
We compare instead the variation of the image line with the rank of
$L(v_0,\cdot)$, where $v_0$ spans the line.
\begin{lemma}\label{rank}
At a general point, $\rk T_x\ge2$ for general $x\in V$.
\end{lemma}
\begin{proof}
Suppose otherwise on an open set. We can assume the general rank is
one. Then the image of $T:\Lambda^2 V\to V$ is a line. Indeed, fix
a rank one $T_x$. The linear terms of the two-rowed minors of
$T_x+tT_z$ give $T_z(\ker T_x)\subset\im T_x$ for all $z$.
Modulo $\im T_x$ the alternating map factors through the exterior
square of a one-dimensional space. Write
\[
        T(x,y)=\psi(x,y)v_0,\quad \ell(v_0)=1,\quad
        Ax=D_xv_0,\quad Bx=L(v_0,x),
\]
with $\ell$ parallel. Set $t=\rk A$, $r=\rk B$ and $R_0=\rad\psi$.
We have $r\ge2$ by Lemma~\ref{inject}, and $\im A\subset\ker\ell$.

Suppose first that $t=0$. Let $\Lambda$ be any linear functional
on $S^2V$ taking value one on
$v_0^2$. Put $\nu=\Lambda B$, $\gamma=\psi(v_0,\cdot)$. Since $\kappa_s$
is a multiple of $v_0$, applying $\Lambda$ to \eqref{square} for
$x,y\in\ker\nu$ gives $\psi(x,y)=0$. Thus $\psi=\nu\wedge\gamma$,
as $\nu(v_0)=1$. In particular every such $\nu$ annihilates $R_0$,
so $B(R_0)=0$. We have
$\gamma(y)x-\gamma(x)y-\psi(x,y)v_0\in R_0$. Consequently replacing
$D_s\psi$ by $2\gamma(s)\psi$ in \eqref{square} gives an identity,
with $\kappa_s=\frac32\gamma(s)\psi(x,y)v_0$. Subtraction, with
$C_s=D_s\psi-2\gamma(s)\psi$, gives
\[
                 C_y(x,y)Bx=C_x(x,y)By .
\]
The vectors $Bx,By$ are generally independent. Hence $C_x(x,y)=0$
identically and $\Jc=0$, a contradiction.

We can now assume $t>0$.
By \eqref{cyc} modulo $v_0$, $A\wedge\psi=0$. Taking any nonzero
component of $A$ shows that $\psi$ is decomposable. Hence $R_0$ has
codimension two, $A(R_0)=0$ and $t\le2$. Reducing \eqref{square}
modulo $B(V)$ and cancelling $\psi(x,y)$ gives
$L(Ay,x)\equiv L(Ax,y)$. The resulting symmetric map factors through
$S^2(V/\ker A)$. With $F=\C v_0+\im A$ it follows that
\begin{equation}\label{rank-count}
 \binom{t+2}2=\dim S^2 F\le\dim L(F,V)\le r+\binom{t+1}2.
\end{equation}
Here the first inequality follows by polarization. Thus $r\ge t+1$,
with equality only if $F$ is invariant. In the equality case $t=1$
is impossible since the restriction to $F\otimes P$ would map four
dimensions into three. In particular $r\ge3$ in all cases.

If $\psi(x,y)=0$, \eqref{square} gives
$(D_y\psi)(x,y)Bx=(D_x\psi)(x,y)By$. For fixed general $x$, $B$
maps the hyperplane $\ker\psi(x,\cdot)$ onto a space of dimension
at least two. Hence $(D_x\psi)(x,y)$ vanishes on this hyperplane.
It follows that
\[
                  (D_x\psi)(x,y)=c_0(x)\psi(x,y)
\]
for a linear form $c_0$. Indeed, in coordinates with
$\psi(x,y)=x_1y_2-x_2y_1$, the two possibly nonzero coefficients of
the left side as a form in $y$ satisfy $x_1a_1+x_2a_2=0$. The relatively
prime factors $x_1,x_2$ give $a_1=-x_2c_0$, $a_2=x_1c_0$.
Put $E x=A x+(c_0(x)+\psi(x,v_0)/2)v_0$. Cancelling one factor
$\psi(x,y)$ in \eqref{square} now gives
\begin{equation}\label{rank-E}
           L(Ey,x)-L(Ex,y)=\tfrac32\psi(x,y)v_0^2 .
\end{equation}

If $c_0(z)\ne0$ for some $z\in R_0$, take $x=z$, $y\in\ker A$ in
\eqref{rank-E}. Then $B(\ker A)\subset\C Bz$, so $r\le t+1$.
By \eqref{rank-count} we must have $t=2$, $r=3$, and $F$ is an invariant three-plane.
Also $E(V)=F$ and $N=\ker E\subset\ker A=R_0$. Thus $T(N,V)=0$
and $L(F,N)=0$ by \eqref{rank-E}. By the diagonal identity $V=F\oplus N$
and $N=\{w:L(F,w)=0\}$. Lemma~\ref{preserve} and differentiation
of $L(F,N)=0$ by \eqref{transport} give $D_VN\subset N$. Equation
\eqref{cyc} then gives $D_NT=0$.

For general $P$, Lemma~\ref{inject} makes $L:F\otimes P\to S^2 F$
an isomorphism. Let $P_F$ be the projection of $P$ along $N$.
Since $L(F,N)=0$, this isomorphism factors through $F\otimes P_F$.
Hence $\dim P_F=2$ and the determinant of the internal map is
nonzero at $P_F$, and therefore at a general two-plane in $F$. Also $T(F,F)=\C v_0$ since $T(N,V)=0$.
A general plane in $F$ avoids $v_0$ and has nonzero restriction
of $\psi$. Thus $T(i,j)\notin\Span\{i,j\}$ for a general basis
$i,j$ of such a plane. By Lemma~\ref{small}(2) on the leaves
of $F$, we have $\Jc=0$ on internal pairs. Since both summands
are parallel, $T(N,V)=0$ and $D_NT=0$, we obtain $\Jc=0$ on $V$,
a contradiction.

We have $c_0|_{R_0}=0$ and $E(R_0)=0$. Polarization shows that
$D\psi-c_0\otimes\psi$ is a three-form. Its cyclic sum vanishes by
applying $\ell$ to \eqref{cyc}, since $\psi$ is decomposable and
$c_0\wedge\psi=0$. Thus $D\psi=c_0\otimes\psi$ and $R_0$ is parallel.
Put
\[
                    Y=\{a:L(a,R_0)=0\}.
\]
Then $\im E\subset Y$ by \eqref{rank-E}, $Y\cap R_0=0$ by the
diagonal, and $v_0\notin Y$ since $r\ge3$. In particular
$1\le\dim Y\le2$. Differentiating $L(a,z)=0$ for sections $a\in Y$,
$z\in R_0$ gives, by \eqref{transport},
\begin{equation}\label{move-Y}
                 D_s a\equiv\tfrac12\psi(s,a)v_0\pmod Y .
\end{equation}
Since the second argument factors through $V/R_0$,
$\dim L(Y,V)\le2\dim Y$. Polarization and \eqref{rank-E} imply
\[
                 L(Y,V)=S^2Y\oplus\C v_0^2=:\mathcal B .
\]
Differentiate \eqref{rank-E} for parallel $x,y$ in direction $s\in Y$
and then reduce modulo $\mathcal B$ at the point. The contribution of
$D_s(Ey)$ from \eqref{move-Y} cancels the term
$\frac12\psi(Ey,s)L(v_0,x)$ from \eqref{transport}, giving
\[
   2D_s(L(Ey,x))\equiv\psi(Ey,x)L(v_0,s)+\psi(s,x)L(v_0,Ey).
\]
As $L(v_0,a)\equiv2v_0a$ for $a\in Y$, subtraction yields
\[
 3\psi(x,y)v_0 Es\equiv
 (\psi(Ey,x)-\psi(Ex,y))v_0s+v_0\{\psi(s,x)Ey-\psi(s,y)Ex\}.
\]
On the two-dimensional quotient by $R_0$ the two coefficients on
the right are $-(\tr E)\psi(x,y)$ and $-\psi(x,y)Es$, respectively.
Since $v_0Y\cap\mathcal B=0$, we obtain $4Es+(\tr E)s=0$ on $Y$.
Taking the trace on $Y\supset\im E$ gives $E|_Y=0$.
Putting $x=Ey\ne0$ in \eqref{rank-E} now gives
$x^2=\frac32\psi(x,y)v_0^2$, which is impossible.
\end{proof}

\subsection{The space of first variations}
For a general plane $P=\Span\{x,y\}$ let $\Gamma:L_P\to V\otimes P$
be the inverse given by Lemma~\ref{inject}. Let $\Gamma_x,\Gamma_y$
be the two coefficients relative to the indicated basis of $P$.
In particular, by \eqref{variation-eq},
\begin{equation}\label{quadratic}
                w+\Gamma_y(w^2)=tv/2,\qquad w=w_x(t)y .
\end{equation}
Here and below we extend the coefficients linearly to $S^2 V$ when
necessary. A projective closure of a germ will mean its Zariski
closure.

\begin{lemma}[{\rm cf.\ \cite[Lemmas 8.5 and 8.6]{WZ}}]\label{common}
For a general point $o$ and a general pair $x,y$ there exists $u\ne0$
with $u^2\in I_x$ such that $[u]$ belongs to the projective closure
of $[w_x(t)y]$. With $o,x$ fixed the same $[u]$ belongs to the
corresponding closure for general second velocity $z$.
\end{lemma}
\begin{proof}
We apply the argument of \cite[Sections 8.6--8.7]{WZ}.
Choose a basis of general second velocities. The equations
\eqref{quadratic} for the corresponding columns have identity
Jacobian in these columns at zero. Thus the Zariski closure of the
germ $[1:r:w_x(r^2)]$ is an irreducible algebraic curve.

The proof of \cite[Lemma 8.6]{WZ} uses the flat coframe identities
and assertions (ii) and (iii) of \cite[Section 7.3]{WZ}, which
follow here from Lemmas~\ref{inject} and~\ref{Jzero}. The growth
comparison at two origins of the same geodesic does not use
assertion (i), which excludes proper invariant subspaces.
In particular, the coefficient of
$st$ in the inverse divided difference
\[
       \left(\frac{\Phi_x(t)-\Phi_x(s)}{t-s}\right)^{-1}
\]
is $\Jc_{x\,\cdot}/6$, which is nonzero for general $x$. The argument
therefore gives a point $[0:0:\Theta]$ on the curve with $\Theta y\ne0$.
Homogenizing \eqref{variation-eq} gives $(\Theta z)^2\in I_x$ for every
$z$. By Lemma~\ref{gauss}, $\im\Theta$ is a line. Its direction is
in the required closure for each $z\notin\ker\Theta$.
\end{proof}

We return to the variations associated with a fixed two-plane.
For general $x,y$, the direction of $v=T(x,y)$ avoids the finitely
many square directions of $I_x$ by Lemma~\ref{rank}. If $\kappa_x$ were
proportional to $v$, then $\Gamma_y(v^2)=-2\kappa_x/3$ by \eqref{square}.
Equation~\eqref{quadratic} would admit a small solution on $\C v$.
Uniqueness at zero would force the variation to have constant
direction, contrary to Lemma~\ref{common}. Hence
\begin{equation}\label{tangent}
                         v\wedge \kappa_x\ne0 .
\end{equation}
Fix a general $P$ and let $\varepsilon$ be the alternating form on $P$
with $\varepsilon(x,y)=1$. Since $w_p(1)p=0$, there exists a holomorphic
map $\Psi$ near zero in $P$ such that
\begin{equation}\label{Psi}
  2w_p(1)z=\varepsilon(p,z)\Psi(p),\qquad
              \Psi(tp)=v+\tfrac t3 \kappa_p+O(t^2)\quad(p,z\in P).
\end{equation}
Indeed, for $p=ax+by$ the two columns are divisible by $-b$ and $a$,
respectively, with the same quotient. Use $w_{tp}(1)=w_p(t)$ for
the expansion. Write $\varsp_P$ for the linear span of this germ and $Y_P$
for the projective closure of $[\Psi]$.

\begin{lemma}\label{surface}
For general $o,P$, the map $p\mapsto[\Psi(p)]$ has rank two at points
arbitrarily close to zero.
\end{lemma}
\begin{proof}
The proof of \cite[Lemma 8.9]{WZ} applies once we verify the three
inputs from \cite[Lemma 8.8]{WZ}. For general data we have
$\rk T_x\ge2$, $v\wedge\kappa_x\ne0$ and $v\notin P$ by
Lemma~\ref{rank}, \eqref{tangent} and Lemma~\ref{Jzero}, respectively.
The algebraicity of the variation along a ray and the common
direction are given by Lemma~\ref{common} and its proof.
For the transport of the square directions, recall that $I_x$
is constant along the $x$-geodesic by Lemma~\ref{variation}.
If $L(a(t),x)=u^2$ with $u$ parallel, differentiation and
\eqref{transport} give $L_x(D_xa-T(x,a))=0$. Thus
$D_xa=T(x,a)$ by injectivity of $L_x$, as in \cite[(27)]{WZ}.
The remaining ingredients are \eqref{square}, \eqref{variation-eq}
and Lemmas~\ref{gauss} and~\ref{inject}. In particular, the exclusion
of an invariant two-plane $A$ in the last rank argument follows
from injectivity alone, since $\dim(A\otimes P)=4>\dim S^2A=3$.
No exclusion of higher dimensional invariant subspaces is needed.
\end{proof}

\begin{lemma}\label{three-W}
For general $o,P$, we have
\begin{equation}\label{W-space}
 \dim \varsp_P=3,\qquad Y_P=\PP \varsp_P,\qquad S^2 \varsp_P\subset L_P,\qquad
 L_P\cap uV=u\varsp_P\quad\text{for general }u\in \varsp_P.
\end{equation}
The space $\varsp_P$ depends holomorphically on $o$ and rationally on $P$
in a Grassmannian chart. It is the unique three-space whose symmetric
square is contained in $L_P$.
\end{lemma}
\begin{proof}
By \eqref{variation-eq}, $Y_P\subset Z_P:=\{[u]\in\PP V:u^2\in L_P\}$.
The Zariski closure of the image of the holomorphic germ is
irreducible, and Lemma~\ref{surface} gives $\dim Y_P\ge2$.
Since $L(x,x)=x^2$, the algebraic result \cite[Lemma 8.4]{WZ}
applies. It identifies $Y_P$ with the unique projective plane
in $Z_P$ and gives the last equality of \eqref{W-space}.
Polarization gives $S^2\varsp_P\subset L_P$. Three independent
Taylor coefficients of \eqref{Psi} span $\varsp_P$, proving
the asserted dependence on $o$ and $P$.
\end{proof}

\subsection{Moving the vertex of a triangle}
We next compare $\varsp_P$ at two vertices of a geodesic triangle.
If no invariant three-plane exists, this comparison will determine
the restriction of $L$ to an invariant subbundle modulo a line.
We begin with the displacement of the triangle.

Let $\ell(p,q)$ denote the parallel velocity of the short geodesic
from $p$ to $q$ in unit time. For $p_t=\exp_o(tx)$ and
$q_s=\exp_o(sy)$ put
\[
 M_{pq}=2\ell(p,q)(\cdot)-\mathcal F(q)+\mathcal F(p),\qquad
 \Delta(t,s)=sy+\ell(q_s,p_t)-tx .
\]
Here $\mathcal F$ is the potential constructed after Lemma~\ref{analytic}.
We denote the tensor at a point $p$ by $L^p$, suppressing $o$.
We use the following statements for a holomorphic parallel coframe
with potential of diagonal $x^2$.

\begin{lemma}[{\cite[Lemmas 2.2, 4.1 and 4.5, Triangle identity 4.3 and Corollary 4.9]{WZ}}]\label{triangle}
The two endpoint derivatives of $\ell$ are invertible and
\[
 M_{pq}(\dd_2\ell(p,q))a=L^q(a,\ell(p,q)),\qquad
 \Delta(t,s)=-s w_x(t)y+O(s^2).
\]
Moreover,
\begin{equation}\label{triangle-eq}
 \begin{aligned}
 \Delta^2={}&L_x\{s(\Phi_x(t)-t\Id)y-\Phi_x(t)\Delta\}\\
            &+L_y\{t(\Phi_y(s)-s\Id)x+\Phi_y(s)\Delta\}.
 \end{aligned}
\end{equation}
If $L:V\otimes P\to S^2V$ is injective and a three-space $B\supset P$
satisfies $T(B,B)\subset B$, $L(B,B)\subset S^2 B$ at $o$, then
$\exp_o B$ is locally a parallel leaf on which the restricted tensors
satisfy \eqref{transport} and \eqref{square}.
\end{lemma}

For an invariant subbundle $I$ we need the square of each
displacement to lie in $L(I,P)$. We therefore keep track of
both first arguments in \eqref{triangle-eq}.
\begin{lemma}\label{move}
For general $o,P$, every sufficiently small triangle with both initial
velocities in $P$ has $\Delta\in \varsp_P$. If $I$ is an invariant subbundle,
then
\begin{equation}\label{restrict}
                  \varsp_P\subset I,\qquad S^2 \varsp_P\subset L(I,P).
\end{equation}
For $v(t)=w_x(t)y$, put $P_r=\Span\{x,y+v(r)\}$ and
$\varsp_r=\varsp_{P_r}(p_r)$. For small $t,r$,
\begin{equation}\label{move-eq}
  v(t)\in \varsp_P\cap \varsp_r,\qquad
  L^{p_r}(V,P_r)=I_x+\im\{L_y+2v(r)(\cdot)\}.
\end{equation}
\end{lemma}
\begin{proof}
As in \cite[Lemma 9.1]{WZ}, the projective closure of the
nonzero displacements is irreducible by holomorphic dependence on
the two initial velocities in $P$. By \eqref{triangle-eq} this
closure lies in $\{[u]\in\PP V:u^2\in L_P\}$. Shrinking one side
shows that it contains $Y_P=\PP\varsp_P$, so it equals that plane by
\cite[Lemma 8.4]{WZ}.

For an invariant $I$, the parallel coframe modulo $I$ is closed by
\eqref{parallel}, so $\Delta\in I$. The equation for $\Phi_x'$,
or its restriction to $I$, shows that $\Phi_x'$ preserves $I$ and
induces the identity on $V/I$. Thus $w_x(t)V\subset I$, and both
arguments inside braces in \eqref{triangle-eq} lie in $I$.
Divide by $s^2$, let $s\to0$ and use $Y_P=\PP \varsp_P$ to get
\eqref{restrict}.

We give the details of the change of vertex in
\cite[Sections 9.1--9.3, (29)--(30)]{WZ}, since the new plane
depends on the triangle. Work in a neighbourhood of $(o,P)$
where $L|_{V\otimes P}$ is injective and three fixed Taylor
coefficients of \eqref{Psi} remain independent. Adjoin any other Taylor coefficient, or the displacement
$\Delta$ for two small velocities in the plane, to these three
columns. All $4\times4$ minors vanish for general data and hence
throughout the neighbourhood by holomorphicity. The same argument, adjoining
the pairwise products of the three coefficients to the columns
of $L|_{V\otimes P}$, gives $S^2\varsp_P\subset L_P$ throughout.

At $p_r$ the sides to $p_t$ and $q_s$ have velocities
$(t-r)x$ and $sy-rx-\Delta(r,s)$. Thus
\[
 P_{r,s}=\Span\{x,y-\Delta(r,s)/s\},\qquad
 \Delta(t,s)-\Delta(r,s)\in\varsp_{P_{r,s}}(p_r).
\]
Here $\Delta(r,s)/s$ extends across $s=0$ and $P_{r,0}=P_r$,
so the planes remain in the chosen neighbourhood. The inclusion
holds first for $s\ne0$, $t\ne r$ and then by continuity. Since
the plane is independent of $t$, subtracting the relation at $t=0$
and dividing by $-s$ gives
$v(t)\in\varsp_r$ in the limit. At the original vertex the
same limit gives $v(t)\in\varsp_P$.

For the second assertion of \eqref{move-eq}, set
$u(s)=\ell(q_s,p_r)$ and $M(s)=M_{q_s p_r}$. Then
\[
 u'(0)=-y-v(r),\qquad
 M'(0)=2u'(0)(\cdot)+L(y,\cdot)=-L_y-2v(r)(\cdot).
\]
Differentiate $L^{p_r}(\cdot,u(s))=M(s)\dd_2\ell(q_s,p_r)$ at
$s=0$. Since $u(0)=rx$ and $\im L^{p_r}(\cdot,x)=I_x$ by
Lemma~\ref{variation}, the endpoint formula gives
$\im M(0)\subset I_x$. Modulo $I_x$
we obtain
\[
 L^{p_r}(\cdot,y+v(r))\equiv
 \big(L_y+2v(r)(\cdot)\big)\dd_2\ell(o,p_r).
\]
The last factor is invertible, proving \eqref{move-eq}.
\end{proof}

We distinguish the condition
\begin{equation}\label{WP-special}
                          L(\varsp_P,P)=S^2 \varsp_P
\end{equation}
at a general point $o$ and for a general plane $P$. We first relate
this condition to the behaviour of $\varsp_P$ under a change of vertex.

\begin{lemma}\label{inside}
If $\varsp_r=\varsp_P$ for all small $r$ and general data, then \eqref{WP-special}
holds. Moreover $P\not\subset \varsp_P$ for general data. If $\varsp_P$ is
independent of the general plane at a vertex, it is invariant there.
\end{lemma}
\begin{proof}
As in \cite[Lemma 9.2]{WZ}, suppose $\varsp_r=\varsp_P$. For $G\in S^2\varsp_P$, \eqref{move-eq} gives
\[
             G\equiv L_y b(r)+2v(r)b(r)\pmod{I_x}.
\]
Here $b(0)=\Gamma_yG$ and $b(r)$ is holomorphic by a nonzero minor.
Then $v(r)b(r)\in L_P$. For a general basis of $P$ and
all sufficiently small $r\ne0$, the last equality in
\eqref{W-space} applies to $v(r)$.
Indeed, for $u\in\varsp_P$ the kernel of $a\mapsto ua\bmod L_P$
contains $\varsp_P$ and equals it off the common zero set of the
minors of order $n-3$. Some such minor has a nonzero Taylor coefficient
on a ray, since the union of the rays is Zariski dense in
$\PP\varsp_P$. This coefficient remains nonzero for general bases.
Thus $b(r)\in\varsp_P$ for such $r$. Let $r\to0$ and
interchange $x,y$. We get $\Gamma(S^2\varsp_P)\subset\varsp_P\otimes P$,
which gives equality by dimension.

Suppose $P\subset\varsp_P$ for general data. This inclusion
extends by minors to the neighbourhood in Lemma~\ref{move}.
Thus $P_r\subset\varsp_r$ and \eqref{move-eq} gives
$x,y,v(r)\in\varsp_P\cap\varsp_r$. Choose a general basis
with $v\notin P$ and $\Jc_{xy}\ne0$. Both conditions are open
and dense by our choice of neighbourhood in Section~\ref{sec-rays}
and polynomiality in $x,y$. Since $v(r)=rv/2+O(r^2)$, the
three vectors are independent for small $r\ne0$. Hence
$\varsp_r=\varsp_P$, so \eqref{WP-special} holds and
$\varsp_P=P+\C v$. Polarization gives
$L(\varsp_P,\varsp_P)\subset S^2\varsp_P$.

For every plane $P'\subset\varsp_P$ sufficiently close to $P$,
the map on $\varsp_P\otimes P'$ remains an isomorphism onto
$S^2\varsp_P$. To see that $\varsp_{P'}=\varsp_P$ also for these
planes, choose three general complements $Q_j$ of $P$ for which
the lines $\varsp_P\cap Q_j$ span $\varsp_P$. By Lemma~\ref{gauss},
$L_P+S^2Q_j=S^2V$. This equality and injectivity persist for
$P'$ near $P$, so $\dim(L_{P'}\cap S^2Q_j)=1$ by \eqref{dimension}.
We have $S^2\varsp_P\subset L_{P'}$ by the isomorphism above
and $S^2\varsp_{P'}\subset L_{P'}$ by Lemma~\ref{move}.
Both three-spaces meet each $Q_j$ nontrivially. Their intersection
lines with $Q_j$ must coincide, since their squares lie in the
same one-dimensional space $L_{P'}\cap S^2Q_j$. This proves the claim.
Now $T(P',P')\subset\varsp_{P'}$ by \eqref{Psi}. Varying $P'$
gives $T(\varsp_P,\varsp_P)\subset\varsp_P$. Lemma~\ref{triangle}
gives a parallel three-dimensional leaf, and Lemma~\ref{small}(2)
on this leaf contradicts $\Jc_{xy}\ne0$.

Finally suppose $\varsp_P=\varsp_0$ is fixed at a vertex for general $P$.
For $G\in S^2 \varsp_0$ write $G=L(a,x)+L(b,y)$. Vary $x,y$ separately,
holding $G$ fixed. Differentiation gives $L(a,V),L(b,V)\subset L_P$.
The span $U_0$ of these coefficients at a fixed general $P$ has
dimension at least three since $\dim S^2\varsp_0=6$. We have
$S^2 U_0\subset L_P$, so uniqueness gives $U_0=\varsp_0$.
Thus $L(\varsp_0,P)=S^2\varsp_0$, and varying $P$ proves invariance.
\end{proof}

\subsection{Varying the initial plane}
We may suppose that no invariant three-plane exists on an open set.
We shall prove \eqref{WP-special} under this supposition. By Lemma
\ref{inside}, $\varsp_P$ varies with $P$ at a general vertex. Suppose
\eqref{WP-special} fails in general. Then $\varsp_r\ne\varsp_P$
for general data and all sufficiently small $r\ne0$. Indeed,
equality is tested by the $4\times4$ minors of the matrix
formed by the two triples of columns in Lemma~\ref{move}. Some Taylor coefficient in
$r$ of one of these minors must be nonzero, by Lemma~\ref{inside}.
It is holomorphic in the vertex and rational in the ordered basis
$x,y$, by \eqref{Psi} and the definition of $P_r$. Thus it is
nonzero for general data. By \eqref{move-eq} the ray $v(t)$ lies in their
intersection, which must be $\Span\{v,\kappa_x\}$ by \eqref{tangent}.
In particular its projective closure is a line. The next two lemmas adapt \cite[Section 10]{WZ} to possible invariant
subspaces.

\Needspace{10\baselineskip}
\begin{lemma}\label{E-map}
Suppose there is no invariant three-plane and \eqref{WP-special}
fails for general data. Then there are a linear map $E:V\to V$ of rank at least two, a nonzero
linear form $\lambda$ and a nonzero alternating form $\phi$, depending
holomorphically on the vertex on an open set, with the following
properties. Put
\[
 U=\im E,\quad N=\ker E,\quad z=\lambda(x)y-\lambda(y)x,\qquad
 \cA(x,y)=L(Ex,y)-L(Ey,x).
\]
Then
\begin{align}
 \varsp_P&=\Span\{v,Ex,Ey\},\qquad
 -\tfrac23\kappa_s=\lambda(s)v+\phi(x,y)Es\quad(s\in P),\label{E-one}\\
 L(E^2x,x)&=(Ex)^2,\qquad
 v^2=L(v,z)+\phi(x,y)\cA(x,y),\label{E-two}\\
 V&=U\oplus N,\qquad L(U,N)=0 .\label{E-three}
\end{align}
Here the assertion about $\varsp_P$ holds for general planes.
\end{lemma}
\begin{proof}
The lines $\PP\Span\{v,\kappa_s\}$ for general $s\in P$ together span
$\PP \varsp_P$. Thus $s\mapsto \kappa_s\bmod v$ is an isomorphism from $P$
onto $\varsp_P/\C v$. With $x$ fixed, intersect the spaces
$\Span\{T(x,y),\kappa_x\}$ over general $y$. By Lemma~\ref{common}
the intersection contains a vector whose square lies in $I_x$.
If its dimension were two generally, it would equal $T_xV$ by
Lemma~\ref{rank}. In this case $\dim\im T\le3$. Indeed the
linear terms of the three-rowed minors of $T_x+tT_b$ give
$T(V,\ker T_x)\subset T_xV$, leaving only the exterior square of
a two-space modulo $T_xV$. But then $\varsp_P=\Span\{v,\kappa_x,\kappa_y\}=\im T$
would be fixed.

The intersection is therefore a line $C_x$. Taking coefficients in
$y$ of $u\wedge T(x,y)\wedge \kappa_x=0$ gives linear equations defining
$C_x$. In particular it is rational in $x$. Represent it by homogeneous
polynomials $u(x)$ without a common factor. On a general projective
line these have no common zero, since the common zero set has
codimension at least two. Equivalently, two relatively prime linear
combinations of the components have nonzero resultant on a general
line. On $\PP P$ we have, for every $s\ne0$,
\[
                   u(s)^2\in I_s,\qquad u(s)\in\Span\{v,\kappa_s\}.
\]
Indeed $L_s$ is injective for every such $s$ and $\kappa_s$ is independent
of $v$, so both conditions extend by minors. In the basis $s,b$ of
$P$ the $b$-coefficient of $\Gamma(v^2)$ is a nonzero multiple of
$\kappa_s$ by \eqref{square}. Hence $v^2\notin I_s$.
The coordinates of $u(s)$ modulo $v$ are thus without common zero
on $\PP P$ and are proportional to the relatively prime linear
coordinates of $\kappa_s$ modulo $v$. The multiplier must be a homogeneous
polynomial without zeros there, hence constant. This proves $u(x)=Ex$
with $\rk E\ge2$.

Modulo $\C v$, the linear maps $s\mapsto Es$ and
$s\mapsto\kappa_s$ from $P$ to $\varsp_P/\C v$ are isomorphisms
with the same projectivization. They therefore differ by a
scalar independent of $s$. Thus
$-2\kappa_s/3=\ell_P(s)v+\phi(x,y)Es$ with $\ell_P$ linear. For fixed $s\in P$, a change of ordered
basis multiplies $v$ and $\kappa_s$ by its determinant. Hence
$\ell_P$ is independent of that basis. For fixed general $x$,
the rank of $T_x$ modulo
$Ex$ is at least two, since otherwise the spaces $\Span\{v,Ex\}$
would have a common two-plane. Taking $s=x$ modulo $Ex$ and comparing
two independent images and their sum shows that $\ell_P(x)$ depends
only on $x$. This rational function restricts to a linear form on
each general plane. Thus it is additive on general pairs and homogeneous.
It has no pole, since translation by a general vector would preserve
its polar set. Hence it is a linear form $\lambda$. The identity at
$s=x$ now makes $\phi$ linear in $y$. Interchanging $x,y$ changes the signs
of $v$ and $\kappa_s$, hence also that of $\phi(x,y)$. Thus
$\phi$ extends to an alternating bilinear form. Substitution
in \eqref{square} gives
the second identity of \eqref{E-two}. If $\lambda=0$, then $T(x,y)=0$
whenever $\phi(x,y)=0$, contrary to Lemma~\ref{rank}. Also
$\phi\ne0$ by \eqref{tangent}.

The rational homogeneous function $C(x)=L_x^{-1}((Ex)^2)$ has
degree one. It is regular off zero on a general two-plane, since
there $L_s$ is injective for every nonzero $s$. Any uncancelled
irreducible denominator would give a pole on a general projective
line, by the same codimension argument. Thus $C$ is linear.
Lemma~\ref{Jordan} gives $C=E^2$ and the direct sum in \eqref{E-three}.
Polarization with one argument in $N$ gives $L(U,N)=0$.
Finally the coefficients defining $C_x$ give a finite linear system
for $E$ by requiring $Ex\in C_x$ identically. Its solution space is
a line since $\rk E\ge2$. Choosing a representative by minors and
solving for $\lambda,\phi$ gives the asserted holomorphic dependence.
\end{proof}

\begin{lemma}[{\rm cf.\ \cite[Proposition 10.4]{WZ}}]\label{E-alg}
With the notation of Lemma~\ref{E-map}, write $V_0=\ker\lambda$.
Then $\dim T(V_0,V_0)\le1$. If $\im T\subset U$, then
$L(U,V)\subset S^2 U$. Let $Q$ be the projection onto $U$ along $N$.
Suppose that $\im T\subset U$, $\dim U\ge4$,
\[
     T(V,N)=0,\qquad \lambda(N)=0,\qquad \phi(V,N)=0
\]
and $v\notin QP$ for a general pair. Then $\varsp_P=QP+\C b$ for
some $0\ne b\in U$ independent of $P$ at the given vertex.
\end{lemma}
\begin{proof}
On $V_0\times V_0$ the second equation in \eqref{E-two} reads
$T(x,y)^2=\phi(x,y)\cA(x,y)$. If $\phi|_{V_0\times V_0}=0$,
then $T(V_0,V_0)=0$. Otherwise this restricted polynomial is
irreducible, since a factorization of a bilinear form of bidegree
$(1,1)$ would give rank one, impossible for a nonzero alternating
form. Thus it divides each component of $T$ on $V_0\times V_0$,
and comparison of bidegrees proves the first assertion.

We apply the pointwise proposition of Wang and Zheng
\cite[Proposition 10.4]{WZ}. Its two algebraic hypotheses
\cite[(34)]{WZ} are precisely \eqref{E-two}. We have $n\ge4$,
$L(x,x)=x^2$, $\rk(T:\Lambda^2 V\to V)\ge2$ by Lemma~\ref{rank},
and $\lambda,\phi$ are nonzero by Lemma~\ref{E-map}. The first
conclusion of the proposition therefore gives $L(U,V)\subset S^2U$
when $\im T\subset U$.

In their proof of Proposition~7.4, Wang and Zheng use
\cite[Proposition A.1]{WZ} at this point to conclude that $U=V$.
Here $U$ may be proper. Under the additional hypotheses we apply
\cite[Proposition 10.4]{WZ} a second time, now \emph{on $U$}. Indeed $L$ takes values in $S^2U$ there, $E|_U$
is invertible by \eqref{E-three}, and $\dim U\ge4$. Both identities
in \eqref{E-two} restrict to $U$. Since $T,\phi$ vanish on
$V\times N$ and $\lambda(N)=0$, the restrictions preserve the rank
of $T$ and the nonvanishing of $\lambda,\phi$. Also $T(x,y)=T(Qx,Qy)$
lies outside $\Span\{Qx,Qy\}$ for some pair. The second conclusion
of the proposition, \cite[(35)]{WZ}, provides $0\ne b\in U$ and
$\sigma\ne0$ such that
\[
 Ei-\sigma i\in\C b,\qquad
 T(i,j)-\lambda(i)j+\lambda(j)i\in\C b \qquad(i,j\in U).
\]
Taking $i=Qx$, $j=Qy$ gives $\Span\{v,Ex,Ey\}\subset QP+\C b$.
By \eqref{E-one} the left side has dimension three for general $P$,
so equality holds.
\end{proof}

\begin{lemma}\label{null-pair}
Let $V=U\oplus N$ be a local holomorphic splitting on a slice with
$U\ne0$ and $L(U,N)=0$. Let $Q$ be the projection onto $U$. There is a
linear form $\chi$ on $N$ such that for $u,i\in U$ and $w\in N$,
\[
        T(w,u)=\chi(w)u,\qquad D_wU\subset U,\qquad QD_u w=\chi(w)u .
\]
Moreover
\begin{equation}\label{aux-N}
 L(j,w)=-\chi(w)\{L(i,u)-iu\},\qquad
 j=(\Id-Q)(D_u i+T(i,u)/2).
\end{equation}
If $\chi=0$ identically, then $N$ is parallel and $T(N,V)=0$.
\end{lemma}
\begin{proof}
As in the proof of \cite[Lemma 10.7]{WZ}, set $x=u+w$
with $u\in U$ and $w\in N$. We have $L(Qx,x)=(Qx)^2$.
For general $x$, the column image $I_x$ is constant along the
$x$-ray and has only finitely many square directions
(Lemmas~\ref{variation} and~\ref{gauss}). Hence $[Qx]$ is
constant along this ray. Put $a=(D_xQ)x$. Since $a\in\C Qx$,
$L(a,x)=a(Qx)$. Differentiating $L(Qx,x)=(Qx)^2$ and using
\eqref{transport} gives $L(a+T(w,u),x)=0$. By injectivity of $L_x$,
\[
             (D_xQ)x=-T(w,u),\qquad T(w,u)=\chi(w)u
\]
for a linear form $\chi$ on $N$, since the linear map in $u$ preserves
every line. Polarizing in $u,w$ and separating the two summands gives
\[
                     D_w U\subset U,\qquad QD_u w=\chi(w)u .
\]

Differentiating $L(i,w)=0$ along $u$ by \eqref{transport} gives
\eqref{aux-N}, since $L(i,u)+L(u,i)=2iu$.
Let $\chi=0$ and differentiate $L(i,w)=0$ along $p\in N$.
With $s=QD_p w$, $t=T(p,w)/2$ we obtain
\[
                       L(i,s-Qt)+2ti=0 \quad(i\in U).
\]
Taking $i=s-Qt$ if nonzero, or using the equation directly otherwise,
gives $t\in U$ and $s=-t$. It follows that $T(N,N)\subset U$.
For $p,w\in N$ both corrected derivatives in \eqref{square} belong
to $U$, since $T(N,U)=0$ and $D_NU\subset U$. Thus $t=0$ by
$L(U,N)=0$. Together with $QD_u w=0$ this proves the assertion.
\end{proof}

\begin{lemma}\label{must-special}
In the absence of an invariant three-plane on an open set,
\eqref{WP-special} holds for general $o,P$.
\end{lemma}
\begin{proof}
Suppose \eqref{WP-special} fails generally, as above.
If $E$ is invertible, $Q=\Id$ and $v\notin P$ generally.
Lemma~\ref{E-alg} gives $P\subset \varsp_P$, contrary to
Lemma~\ref{inside}. We may assume that $N\ne0$.
Write $x=u+w$ with $u\in U$, $w\in N$, and let $\chi$ be as in
Lemma~\ref{null-pair}.

If $\chi\ne0$, let $N_0\subset N$ be the span of all $j$ in
\eqref{aux-N}.
Then $L(N_0,\ker\chi)=0$, so $\dim N_0\le1$. If $N_0=0$ then
$L(i,x)=iQx$, making $L(Qx,y)=L(Qy,x)$ contrary to Lemma~\ref{inject}.
Hence $N_0=\C b$ with $\chi(b)\ne0$. Since $(\Id-Q)i=0$,
the expression for $j$ in \eqref{aux-N} is tensorial in $u,i$.
Its image $N_0$ is therefore a holomorphic line subbundle. Evaluating \eqref{aux-N} at
$w=b$ and then at arbitrary $w$ gives
\[
             L(i,u)-iu\in\C b^2,\qquad L(b,N)\subset\C b^2 .
\]
Since $L(b,i)=2bi$, the space $I=U+\C b$ satisfies
$L(I,V)\subset S^2I$.

Write $y=u'+w'$ in the same decomposition as $x$.
Whether $I$ is proper or equals $V$, \eqref{restrict} gives
$S^2\varsp_P\subset L(I,P)$. In the quotient by $B=\Span\{u,u',b\}$,
the double projection of every element of $L(I,P)$ vanishes by the
last formulas. Thus $\varsp_P=B$ by dimension. The same formulas now
yield $L(\varsp_P,P)\subset S^2\varsp_P$, and injectivity gives
\eqref{WP-special}, a contradiction.

If $\chi=0$, then $N$ is parallel and $T(N,V)=0$ by
Lemma~\ref{null-pair}. By Lemma~\ref{E-alg}, $N\subset\ker\lambda$, since
otherwise $V=N+\ker\lambda$ would give $\dim\im T\le1$.
For $w\in N$ the corrected derivative for $x,w$ in direction $x$
vanishes, since $N$ is parallel and in the radical of $T$.
Equation~\eqref{E-one} thus gives $\phi(V,N)=0$. Replace $y$ by
$y+w$ in \eqref{E-two}, noting that $\cA(x,w)=0$. This gives
$\lambda(x)L(T(x,y),w)=0$, first yielding $L(T(x,y),w)=0$ for
$\lambda(x)\ne0$ and then for all $x$. Take $w=(\Id-Q)T(x,y)$
and use \eqref{E-three} to get $w^2=0$.

We have proved $\im T\subset U$, so Lemma~\ref{E-alg} gives
$L(U,V)\subset S^2U$. Since $\varsp_P\subset U$ by \eqref{E-one} and
$\varsp_P$ varies with $P$, we have $\dim U\ge4$. By \eqref{parallel}
both $U$ and $N$ are now parallel on the slice. Thus $DQ=0$.
Also $D_NT=0$ by \eqref{cyc}, since $T(N,V)=0$ and $N$ is parallel.
It follows that $\Jc_{xy}=\Jc_{Qx,Qy}$.

If $v\in QP$ for general pairs throughout an open set, then
$T(i,j)\in\Span\{i,j\}$ for all $i,j\in U$, by polynomial
continuation of $v\wedge Qx\wedge Qy=0$. Hence
$T(i,j)=\mu(i)j-\mu(j)i$ on $U$, as in Lemma~\ref{Jzero}.
For clarity, \eqref{cyc} on independent triples in $U$ implies that
$D\mu$ is symmetric there. Setting
$F(i,j)=(D_i\mu)(j)+2\mu(i)\mu(j)$, \eqref{square} on $U$ gives
\[
          2F(i,j)ij-F(i,i)j^2-F(j,j)i^2=0
\]
as in Lemma~\ref{symrel}. Thus $F=0$, which implies $\Jc=0$,
a contradiction.

We may therefore take general data with $v\notin QP$.
Lemma~\ref{E-alg} gives $\varsp_P=QP+\C b$. In particular,
$Qx,Qy\in\varsp_P$. These inclusions extend by minors to the
neighbourhood of Lemma~\ref{move}. Since $Q$ is parallel and
$v(r)\in\varsp_P\subset U$, we obtain
\[
       Qx,\ Qy+v(r)\in \varsp_r,\qquad v(r)\in \varsp_P\cap \varsp_r
\]
by \eqref{move-eq}. Hence both spaces contain $Qx,Qy,v(r)$.
These vectors are independent for all sufficiently small $r\ne0$,
since $v(r)=\tfrac r2v+O(r^2)$ and $v\notin QP$. Consequently
$\varsp_r=\varsp_P$. Lemma~\ref{inside} now gives \eqref{WP-special},
the required contradiction.
\end{proof}

\subsection{The restriction of \texorpdfstring{$L$}{L} modulo a line}
Wang--Zheng \cite[Proposition 9.3]{WZ} exclude
\eqref{WP-special} using the absence of proper invariant subspaces.
Suppose there is no invariant three-plane. For general $P$,
$\varsp_P$ has dimension three and hence cannot be invariant.
We show that as $P$ varies, these spaces together span a proper
invariant subspace $I$ of dimension at least four. We first determine
$L$ on $I\otimes V$ modulo a line, then recover the remaining terms
in Section~\ref{sec-proof}.
\Needspace{8\baselineskip}
\begin{lemma}\label{model}
If there is no invariant three-plane throughout the chosen neighbourhood,
there is an invariant subbundle $I$ of rank $4\le m<n$ with the following
representation on an open set. There are $0\ne e\in I$, a projection
$Q_0:V\to I$, linear forms $\ell$ on $I$ and $\rho$ on $V$, and
a bilinear form $A$ on $I\times V$, with $\rho|_I=\ell$, such that
\begin{equation}\label{model-eq}
     L(i,x)=i Q_0x+e\{\ell_i Q_0x-\rho_x i\}+A(i,x)e^2
                \quad(i\in I,\ x\in V).
\end{equation}
They can be chosen holomorphically on the slices.
\end{lemma}
\begin{proof}
By Lemma~\ref{must-special}, \eqref{WP-special} holds. Define
\[
                R_x=\bigcap_{y\ {\rm general}}\varsp_{\Span\{x,y\}} .
\]
It is nonzero by Lemma~\ref{common} and rational in $x$ by clearing
denominators and taking coefficients in $y$. We have
$L(R_x,x)\subset S^2R_x$ by intersecting \eqref{WP-special} over
$y$. If $R_x$ were fixed it would be invariant, contrary to our
assumptions and Lemmas~\ref{det} and \ref{no-plane}. Hence $\dim R_x$
is one or two, since the variation spaces are not fixed.

For $a\in R_x$, differentiating $L(a,y)\in S^2\varsp_{\Span\{x,y\}}$ in
$y$ gives $L(a,z)\in \varsp_{\Span\{x,y\}}V$ for every $z$. Modulo $R_x$,
the double projection of $L(a,z)$ lies, for general $z$, in
$S^2(\varsp_{\Span\{x,z\}}/R_x)$. This is a symmetric square in at most
two variables. If nonzero, it factors into two linear factors over
$\C$. For each general $y$ one of these factors must lie in
$\varsp_{\Span\{x,y\}}/R_x$. By irreducibility of the parameter space
one factor lies in every such space, contradicting the definition
of $R_x$. Thus $L(R_x,V)\subset R_x V$.

If $\dim R_x=2$, then $\varsp_P=R_x+R_y$ for general $x,y$ and $R_x,R_y$
meet in a line. The corresponding projective lines are concurrent
or coplanar. In fact a line meeting two distinct intersecting lines
passes through their intersection or lies in their plane, and the
family is irreducible. Coplanarity would make $\varsp_P$ fixed. Thus the
$R_x$ have a common line $A_0$. When $\dim R_x=1$ set $A_0=0$.
In either case $R_x/A_0$ is a varying line.

Let $\pi:V\to V/A_0$. For $e\in A_0$, $(S^2\pi)L(e,x)$ takes
values in the squares of the varying lines $R_x/A_0$. A linear
family consisting of squares spans at most one dimension, by taking
the sum of two independent squares. Thus it is zero. For a rational
generator $a_x$ of $R_x/A_0$ write
\[
                  (S^2\pi)L(a,y)=a_x B_xy,\qquad \pi a=a_x .
\]
This is independent of the lift. The operator $B_x$ is rational and
bounded. Indeed take the orthogonal lift and use
$\|a_x B_xy\|\ge\|a_x\|\|B_xy\|/\sqrt2$ in an auxiliary Hermitian
product. A bounded rational function on a general affine line is
constant. Hence $B_x=B$ does not depend on $x$. Put $I=\sum_x R_x$.
The relation $L(R_x,x)\subset S^2 R_x$ gives $Bx\in R_x/A_0$.
Taking $y=a$ and using the diagonal for all lifts gives
$B|_I=\pi|_I$, so that $\im B=I/A_0$. If $A_0=0$ this implies
$L(Bx,y)=L(By,x)$, contrary to Lemma~\ref{inject}. Thus $A_0=\C e$.
For general $x,y$, the distinct two-planes
$R_x,R_y$ span $\varsp_{\Span\{x,y\}}$. In particular
\[
 I=\sum_{x\ \mathrm{general}} R_x
   =\sum_{P\ \mathrm{general}}\varsp_P .
\]
Now $L(R_x,y)\subset S^2(R_x+R_y)$ gives $L(I,V)\subset S^2 I$.
We have
\[
       \pi \varsp_P=\Span\{Bx,By\},\qquad (S^2\pi)L(i,x)=(\pi i)(Bx).
\]
Variation of $\varsp_P$ gives $m=\dim I\ge4$. If $I=V$, we would have
$\varsp_P=P+A_0$, contrary to Lemma~\ref{inside}.

We lift this identity to $I$.
Choose $Q_0$ with $\pi Q_0=B$ and $Q_0|_I=\Id$. Write
$L(i,x)-iQ_0x=eC_0(i,x)$ and $C=\pi C_0$. For general $i,x$,
$C(i,x)\in\Span\{\pi i,Bx\}$. Indeed take $i=Q_0y$ for general $x,y$. Then
$i\in R_y$ and $Q_0x\in R_x$, so \eqref{WP-special} gives
$eC_0(i,x)\in S^2(R_x+R_y)$. Since $0\ne e\in R_x+R_y$,
we have $C_0(i,x)\in R_x+R_y$. This proves the assertion
as $Q_0$ is onto $I$.
For fixed general $i$, the projection of $B$ modulo $\pi i$ has
rank $m-2\ge2$. Pointwise proportionality modulo $\pi i$ gives
$C(i,x)=\ell_i Bx-\rho_i(x)\pi i$. Comparing $i,j,i+j$ with
$\pi i,\pi j,Bx$ independent shows $\rho_i=\rho_j=\rho$. Now
$C(i,\cdot)+\rho(\cdot)\pi i$ lies in the fixed line $\C B$ for
all $i$ by linearity, including $i=e$. Its coefficient $\ell_i$
is linear and the diagonal gives $\rho|_I=\ell$. Restoring the
multiple of $e^2$
yields \eqref{model-eq}. All spaces can be obtained by finitely many
constant rank operations, using finitely many general $x$ to span $I$
and two of them to find $A_0$. The linear equations for the lifts
and coefficients can likewise be solved locally by minors.
\end{proof}

\section{Proof of Theorem~\ref{main}}\label{sec-proof}

By Lemma~\ref{model}, it suffices to exclude \eqref{model-eq}
and then an arbitrary invariant subbundle of rank three. We treat
\eqref{model-eq} for all $3\le m<n$, since the same formula
reappears in rank three at the end of the proof. We first record
what can be deduced on a three-dimensional leaf alone.

\begin{lemma}\label{internal}
On a parallel invariant three-dimensional leaf, $\dim T(I,I)\le2$.
If $L:I\otimes P\to S^2 I$ is an isomorphism for general two-planes
$P\subset I$, then $\Jc_{ij}=0$ for $i,j\in I$.
\end{lemma}
\begin{proof}
In the isomorphism case, use Lemma~\ref{small}(2) where the torsion
is not vectorial, and the calculation following \eqref{Gin} on any
open set where it is vectorial. This gives the second assertion by
continuity. Lemma~\ref{projection} then gives the first. If the
internal columns have a kernel generically, use only the algebraic
part of the proof of Lemma~\ref{relation} on the leaf. The restriction
has the same diagonal, and Lemma~\ref{gauss} gives a one-dimensional
kernel for a general internal plane. We do not apply the ambient
exclusion of invariant lines or two-planes to this leaf. The
construction of the span of the kernel coefficients in
Lemma~\ref{relation} uses only the diagonal identity. If this span is proper, it contains
the internal torsion by Lemma~\ref{preserve}. If it is the whole
three-space, the second alternative in Lemma~\ref{relation} is
impossible, since it requires a proper span.
In the latter case the proof of Lemma~\ref{symrel} with $N=0$ gives
$\Jc=0$ on the leaf. All arguments can be made on open sets of
constant ranks, and rank three for the torsion would be an open
condition.
\end{proof}

\subsection{The terms involving the distinguished line}
The quotient by $\C e$ in \eqref{model-eq} sees only the product
$iQ_0x$. We now use \eqref{transport} to recover information from
the coefficients in $eI$ and $\C e^2$. In particular we must allow
the line $\C e$ to vary with the base point.
Suppose that \eqref{model-eq} holds on an open set for an invariant
$I$ of rank $3\le m<n$. By the choice at the start of
Section~\ref{sec-rays}, $T(I,I)\ne0$ for each such $I$.
In the next three lemmas write $h=\ell_e$ and $\sigma=1+h$.
We have $\sigma\ne0$ after shrinking, since otherwise $\C e$ is
invariant. Put $E=I/\C e$, $\pi:I\to E$, $Q=\pi Q_0$, and write
$X=Qx$, $Y=Qy$, $S=Qs$. The restriction of $A$ to $I\times I$
is alternating.

\begin{lemma}\label{normal}
After rescaling $e$ and changing the projection and the coefficient
of $e^2$, there are a projection $P:V\to I$, a linear form $\lambda$
on $V$ with $\lambda|_I\ne0$, a bilinear form $A$ on $I\times V$,
alternating forms $\nu,B$ on $V$, and tensors $r\in V^*$,
$p\in V^*\otimes V^*$ such that
\begin{align}
 L(i,x)&=iPx+e(\lambda_i Px-\lambda_x i)+A_{ix}e^2,\label{normal-L}\\
 T(x,y)&=\lambda_x Py-\lambda_y Px+\nu_{xy}e,\label{normal-T}\\
 D_s e&=Ps+r_s e,\quad (D_sP)x=p_{sx}e,\quad p_{si}=0,\label{normal-D}\\
 (D_s\lambda)(x)&=-2\lambda_s\lambda_x+B_{sx} .\label{normal-B}
\end{align}
Here $i\in I$, $x,y,s\in V$, $h=\lambda_e$, and $\pi P=Q$.
Until the end of Lemma~\ref{no-model}, $P$ denotes a projection.
\end{lemma}
\begin{proof}
By \eqref{parallel}, $T$ and $\kappa_s$ are $I$-valued. Projecting
\eqref{square} to $S^2(E/\Span\{X,Y\})$ shows that
$\pi T(x,y)\in\Span\{X,Y\}$, even if $X,Y$ are dependent. Hence
\begin{equation}\label{proj-T}
                    \pi T(x,y)=\lambda_x Y-\lambda_y X .
\end{equation}
Indeed for $w\in\ker Q$, $\pi T(w,\cdot)$ factors through $E$ and
preserves every line, so it is $\lambda_w Q$. For a lift of a basis
vector of $E$ in the first argument, reduce modulo that vector and
apply the same argument. Alternation gives the formula on a basis
and uniqueness since $\dim E\ge2$.

Set $\delta_s=\pi D_s e$. Take $i,x$ parallel and differentiate
\eqref{model-eq} before projecting to $S^2 E$. The derivative of
$A_{ix}e^2$ still has a factor $e$, whereas the terms linear in
$e$ contribute terms involving $\delta_s$. By \eqref{transport},
\begin{equation}\label{two-proj}
 (\pi i)\,\pi((D_sQ_0)x)+\ell_i\delta_s X-\rho_x(\pi i)\delta_s
                     =\lambda_i SX-\lambda_x S(\pi i).
\end{equation}
Reducing modulo $\C\pi i$ and varying $X$ gives
$\ell_i\delta_s-\lambda_i S\in\C\pi i$ for every $i\in I$.
Taking $i=e$ gives $h\delta_s=\lambda_e S$.

Suppose first that $\ell=0$ on an open set.
Then \eqref{two-proj} gives $\lambda|_I=0$.
Write $T(i,j)=\nu_{ij}e$ for $i,j\in I$. On internal inputs,
$L(i,j)=ij+A_{ij}e^2$. In $eI/\C e^2$, \eqref{transport} gives
\[
        4A_{ij}\delta_s=\nu_{is}\pi j+\nu_{ij}\pi s+\nu_{sj}\pi i
                         \quad(s\in I).
\]
Setting $s=i$ shows that $A$ cannot vanish identically on $I\times I$
and that $\delta_i=t\pi i$ for a scalar $t$, with $\nu=2t A$ internally.
Choose $i,j$ with $e,i,j$ independent and $\nu_{ij}\ne0$.
For this ordered pair $\kappa_i=t\nu_{ij}i+c_i e$ and
$\kappa_j=t\nu_{ij}j+c_j e$ for some scalars $c_i,c_j$, since
$D_i e\equiv t i\bmod e$. The $ei,ej$ terms in \eqref{square}
give $c_i=c_j=0$. Comparing $e^2$ now gives
$\frac32\nu_{ij}^2=-2t\nu_{ij}A_{ij}=-\nu_{ij}^2$, a contradiction.

We may therefore assume $\ell\ne0$.
If $h\ne0$, we get $\delta_s=\gamma S$ and
$\lambda_i=\gamma\ell_i$ from \eqref{two-proj}, with
$\gamma=\lambda_e/h$. If $h=0$ identically, then $\lambda_e=0$.
The map $i\mapsto\ell_i\delta_s-\lambda_i S$ descends to an
endomorphism of $E$ preserving every line, and hence is scalar.
Since $\ell\ne0$ and $\dim E\ge2$, take $0\ne\pi i$ in the kernel
of the induced form $\ell$. For $S$ independent of $\pi i$, the
value $-\lambda_i S$ can be proportional to $\pi i$ only if it
vanishes. The scalar thus vanishes for general $s$, hence for all
$s$. The same formulas follow using any $i$ with $\ell_i\ne0$.
If $\gamma=0$ identically, $\C e$ is parallel and $T(I,I)\subset\C e$.
Both $\kappa$ terms for the pair $i,j$ lie in $\C e$. Reducing
\eqref{square} modulo $e^2$ and using
$L(e,i)\equiv\sigma ei\bmod e^2$ shows that both terms vanish for
general $i,j$. This would give $T(I,I)=0$.

Replace $e$ by $e/\gamma$ and rescale $\ell,\rho,A$ accordingly.
Now $\ell_i=\lambda_i$ and $\delta_s=S$. Put
$Px=Q_0x+(\lambda_x-\rho_x)e$. Since $\rho|_I=\lambda|_I$,
this is a projection onto $I$. Substitution gives \eqref{normal-L}
after absorbing $-\lambda_i(\lambda_x-\rho_x)$ into $A_{ix}$.
Equation~\eqref{proj-T} gives \eqref{normal-T}. Equation
\eqref{two-proj} gives $\pi((D_sQ_0)x)=(\rho_x-\lambda_x)S$,
so $\pi((D_sP)x)=0$. This proves \eqref{normal-D}. Finally
in the projection of $\kappa_x$ to $E$ the coefficient of $Y$ is
$(D_x\lambda)(x)+\lambda_x^2/2$. The term $\nu_{xy}D_xe$ projects
to a multiple of $X$. Thus the $Y^2$ coefficient of the projection
of \eqref{square} gives $\frac32\lambda_x^2=-(D_x\lambda)(x)-
\frac12\lambda_x^2$ for independent $X,Y$. Polarization proves
\eqref{normal-B}.
\end{proof}

We first determine the restriction of $L$ to $I\otimes I$.
\begin{lemma}\label{internal-A}
For $i,j\in I$ we have
\[
              r_i=\lambda_i,\qquad A_{ij}=\nu_{ij}=B_{ij}=0 .
\]
\end{lemma}
\begin{proof}
Take $s,i,j\in I$. In \eqref{transport} compare the terms in
$eI/\C e^2$ after cancelling the common terms without $e$.
The terms on the left, divided by $e$ and reduced modulo $e$, are
\[
 2\{(D_s\lambda)(i)+r_s\lambda_i\}\pi j
 -2\{(D_s\lambda)(j)+r_s\lambda_j\}\pi i+4A_{ij}\pi s.
\]
On the right we obtain
\[
 -2\lambda_s\lambda_i\pi j+2\lambda_s\lambda_j\pi i
   +\sigma\{\nu_{is}\pi j+\nu_{ij}\pi s+\nu_{sj}\pi i\}.
\]
Consequently
\begin{equation}\label{plucker}
 U_{si}\pi j-U_{sj}\pi i+C_{ij}\pi s=0,\quad
 \begin{cases}
 U_{si}=2B_{si}+2(r_s-\lambda_s)\lambda_i+\sigma\nu_{si},\\
 C_{ij}=4A_{ij}-\sigma\nu_{ij}.
 \end{cases}
\end{equation}
Take $s=i$ and general independent $\pi i,\pi j$. The coefficient
of $\pi j$ gives $2(r_i-\lambda_i)\lambda_i=0$.
Since $\lambda|_I\ne0$, this yields $r_i=\lambda_i$ for all $i$.
The other coefficient gives $U_{ij}=C_{ij}$, first for independent
images and then for all $i,j$ by polynomiality.

When $m=3$, \eqref{plucker} alone does not imply $C=0$.
Indeed, it holds whenever $U=C$ is the pullback of an alternating
two-form on $E$, since $\dim E=2$. To determine $U$ in every
rank, take $i,j$ parallel in $I$. As $D_i e=i+\lambda_i e$,
flatness gives
\[
 \begin{aligned}
  0&=[D_i,D_j]e+D_{T(i,j)}e\\
   &=\lambda_j i-\lambda_i j+2B_{ij}e+T(i,j)+\lambda(T(i,j))e
     =(2B_{ij}+\sigma\nu_{ij})e .
 \end{aligned}
\]
Since $r_i=\lambda_i$, the coefficient of $e$ is precisely $U_{ij}$.
Thus $U_{ij}=C_{ij}=0$, including when $\dim E=2$. In particular
\begin{equation}\label{err}
 4A_{ij}=\sigma\nu_{ij},\qquad
 2B_{ij}=-\sigma\nu_{ij},\qquad
 D_i h=(1-h)\lambda_i+B_{ie}.
\end{equation}
Here the last identity follows by differentiating $h=\lambda(e)$.
It gives $D_eh=(1-h)h$, so neither $h=3$ nor $h=-3$ can hold
on a nonempty open set.

We next use the square identity. For the ordered pair $i,j$ write
$v_0=\lambda_i j-\lambda_j i$ and $a_0=\nu_{ij}$, so
$v=v_0+a_0 e$. For $p=i,j$ the identities
\eqref{normal-T}--\eqref{normal-B} and \eqref{err} yield
\[
 \begin{aligned}
  (D_pT)(i,j)&=-2\lambda_p v_0+(a_0-B_{ij})p
                  +\{(D_p\nu)(i,j)+\lambda_p a_0\}e ,\\
  T(p,v)&=\lambda_p v_0-ha_0 p+a_0(2\lambda_p+\nu_{pe})e ,\\
  \kappa_p&=-\tfrac32\lambda_p v_0+\tfrac32a_0p+\epsilon_p e .
 \end{aligned}
\]
The coefficient of $a_0p$ is $1+\sigma/2-h/2=3/2$.
We have not divided by $a_0$. Substitution in \eqref{square}, using
$L(e,p)=\sigma ep+(A_{ep}-\lambda_p)e^2$, gives
\[
 \begin{aligned}
 \tfrac32(v_0+a_0e)^2={}&\tfrac32v_0^2-3a_0 e v_0-3a_0 A_{ij}e^2\\
 &+\sigma e(\epsilon_j i-\epsilon_i j)
   +\{\epsilon_j(A_{ei}-\lambda_i)-\epsilon_i(A_{ej}-\lambda_j)\}e^2 .
 \end{aligned}
\]
For $e,i,j$ independent, comparison of $ei,ej$ gives
$\sigma\epsilon_p=-6a_0\lambda_p$ for $p=i,j$. The coefficient
of $e^2$ and \eqref{err} then give
\[
             (2+\sigma)\nu_{ij}^2
             =2\nu_{ij}(\lambda_i\nu_{ej}-\lambda_j\nu_{ei}).
\]
This is a polynomial identity in $i,j$ and hence holds also at
$i=e$. We obtain $(3-h)\nu_{ej}^2=0$. Thus $\nu(e,I)=0$ by the
equation for $D_eh$ and continuity. Returning to the same identity
gives $(3+h)\nu_{ij}^2=0$, whence $\nu_{ij}=0$ by the same argument.
The two other vanishings follow from \eqref{err}.
\end{proof}

\begin{lemma}\label{no-model}
Under the non-K\"ahler assumption, no invariant subbundle of rank
$3\le m<n$ can satisfy \eqref{model-eq} on an open set.
\end{lemma}
\begin{proof}
Work in the normalization of Lemma~\ref{normal}, using Lemma
\ref{internal-A}. Put $N=\ker P$.

We first show that $P$ is parallel.
Take parallel fields $s,x,y$. By flatness and $[s,x]=-T(s,x)$,
\[
 0=D_s((D_xP)y)-D_x((D_sP)y)+(D_{T(s,x)}P)y .
\]
Substitute \eqref{normal-D} before projecting modulo $e$. This gives
\[
                  p_{xy}\,\pi Ps=p_{sy}\,\pi Px .
\]
For fixed $y$, a nonzero value of $p_{xy}$ would force $\pi P$ to
have rank at most one. Since $m-1\ge2$, it follows that $DP=0$.
In particular $N$ is parallel.

Apply the same formula to $e$. Since $PT(s,x)=T(s,x)$, we get
\[
 \begin{aligned}
 0={}&(r_x-\lambda_x)Ps-(r_s-\lambda_s)Px\\
     &+\{(D_sr)(x)-(D_xr)(s)+\nu_{sx}+r(T(s,x))\}e .
 \end{aligned}
\]
Projection modulo $e$ gives $r=\lambda$ by the same rank argument.
The remaining coefficient is
$2B_{sx}+\sigma\nu_{sx}+\lambda_s\lambda(Px)-\lambda_x\lambda(Ps)=0$.
For a parallel $w\in N$, put $u=\lambda_w$. Then
\begin{equation}\label{Bwi}
                     2B_{wi}=\sigma\nu_{iw}-u\lambda_i .
\end{equation}

Take parallel $i,j\in I$ with $e,i,j$ independent at the point.
In $2(D_wL)(i,j)$ the $e^2$ coefficient is zero since $D_we=ue$
and $A|_{I\times I}=0$. The three terms on the right of
\eqref{transport} contribute $-\nu_{iw}\lambda_j$,
$\lambda_i A_{jw}-\lambda_j A_{iw}$ and $\nu_{jw}\lambda_i$.
Consequently
\begin{equation}\label{Aw}
 \lambda_i(A_{jw}+\nu_{jw})-\lambda_j(A_{iw}+\nu_{iw})=0 .
\end{equation}
In $2(D_jL)(i,w)$ the $ej$ coefficient is $4A_{iw}$. On the
right, $L(T(i,j),w)$ contributes $-u\lambda_i$ and the other
two terms together contribute $\sigma\nu_{iw}$. These identities
hold for all $i,j$ by polynomial continuation. Thus by \eqref{Bwi},
\[
              \sigma\nu_{iw}=4A_{iw}+u\lambda_i,\qquad
              B_{wi}=2A_{iw}.
\]
Substitution in \eqref{Aw} gives
$(1+4/\sigma)\lambda\wedge A(\cdot,w)=0$ on $I$. The value
$\sigma=-4$ cannot persist since $D_e h=(1-h)h$. Choose any
parallel $w\in N$. There are functions $t,z$ such that
\begin{equation}\label{tz}
 \sigma z=4t+u,\qquad
 T(i,w)=-u i+z\lambda_i e,\qquad
 L(i,w)=-u ei+t\lambda_i e^2 .
\end{equation}
For parallel $i,j\in I$, \eqref{normal-B} and $D_we=ue$ give
\begin{equation}\label{du}
 \begin{aligned}
 D_i u&=-2(u+t)\lambda_i,& D_w u&=-2u^2,\\
 D_i\lambda_j&=-2\lambda_i\lambda_j,& D_w\lambda_j&=2(t-u)\lambda_j,\\
 D_i h&=(1-h)\lambda_i,& D_w h&=(2t-u)h .
 \end{aligned}
\end{equation}
Using \eqref{du}, the commutator
$[D_i,D_w]\lambda_j=-D_{T(i,w)}\lambda_j$ reads
\[
 \{2D_i(t-u)+4(t-u)\lambda_i\}\lambda_j=2(-u+zh)\lambda_i\lambda_j .
\]
It follows that $D_i t=(-u-4t+zh)\lambda_i=-z\lambda_i$.
Differentiating $\sigma z=4t+u$ gives
\begin{equation}\label{dz}
             \sigma D_i z=\{6t-(6+\sigma)z\}\lambda_i.
\end{equation}

For the ordered pair $(i,w)$ we obtain from \eqref{def-J}
\[
  \kappa_i=U_1\lambda_i i+V_1\lambda_i^2 e,\qquad
  \kappa_w=\tfrac32 u^2 i+K_1\lambda_i e ,
\]
where
\[
 \begin{aligned}
  U_1&=2(u+t)+z-zh/2,\qquad K_1=D_w z+2zt-z^2h/2,\\
  \sigma V_1&=6t-(6+\tfrac32\sigma)z .
 \end{aligned}
\]
Indeed $T(i,T(i,w))=z\lambda_i(\lambda_i e-h i)$ and
$T(w,T(i,w))=-u^2 i+(2uz-z^2h)\lambda_i e$.
As $L(e,i)=\sigma ei-\lambda_i e^2$ and $L(e,w)=(-u+th)e^2$,
the $ei$ and $e^2$ coefficients of \eqref{square}, for
$i\notin\C e$ with $\lambda_i\ne0$, give after cancelling the
respective powers of $\lambda_i$
\[
 0=3uz+\sigma K_1+uU_1,\qquad
 0=-\tfrac32 z^2-K_1-tU_1+(u-ht)V_1 .
\]
Multiply the second equation by $\sigma$ and add the first one.
This cancels $K_1$, including the derivative $D_w z$. Substituting
$u=\sigma z-4t$ gives $-3\{\sigma z(z-t)-2t^2\}=0$. Thus
\begin{equation}\label{residue}
                          \sigma z(z-t)-2t^2=0 .
\end{equation}
Choose $i$ with $\lambda_i\ne0$ and denote $D_i/\lambda_i$ by a
prime. Write $F_0=\sigma z(z-t)-2t^2$ in this calculation. From
\eqref{du} and \eqref{dz} we have $\sigma'=2-\sigma$, $t'=-z$ and
$\sigma z'=6t-(6+\sigma)z$. Hence
\[
 0=3F_0-F_0'=-5z\{(\sigma+4)t-(\sigma+2)z\}.
\]
If $z\ne0$ at a point, then $\sigma(z-t)=4t-2z$ there.
Substitution in \eqref{residue} yields
\[
       0=z(4t-2z)-2t^2=-2(z-t)^2 .
\]
Thus $z=t$, and \eqref{residue} forces $t=0$, a contradiction.
Hence $z=0$, and \eqref{residue} and \eqref{tz} give $t=u=0$.
This holds for every parallel $w\in N$.

We have $T(I,N)=L(I,N)=0$. Applying \eqref{square} on $N\times N$
gives $T(N,N)=0$ since the corrected derivatives are in $I$.
As $N$ is parallel, \eqref{cyc} gives $D_NT=0$. Consequently
$\Jc$ is determined by the internal torsion
$T(i,j)=\lambda_i j-\lambda_j i$ with $D_i\lambda_j=-2\lambda_i\lambda_j$.
Thus $\Jc=0$, contrary to the choice of neighbourhood in Section~\ref{sec-rays}.
\end{proof}

\subsection{An invariant subbundle of rank three}
Combining Lemmas~\ref{model} and \ref{no-model}, we conclude that
there must be an invariant subbundle $I$ of rank three. By Lemma
\ref{inject}, at a general point
\begin{equation}\label{ambient}
                 L:I\otimes P\longrightarrow S^2 I
                  \quad\text{is an isomorphism}
\end{equation}
for a general two-plane $P$ in $V$. Here and henceforth $P$
again denotes a two-plane. We do not know whether \eqref{ambient}
holds for a general two-plane contained in $I$. Indeed, a nonzero
determinant on the ambient Grassmannian could restrict identically to
zero on $\operatorname{Gr}(2,I)$. We will use an internal isomorphism
only after checking surjectivity on such a plane.

Recall that $T(I,I)\ne0$ by the choice of neighbourhood at the
start of Section~\ref{sec-rays}. To rule out the existence of $I$
we shall use both variables of $L:I\otimes V\to S^2 I$.
For $b\in I$ consider the linear map $x\mapsto L(b,x)$ and
write
\[
               W_b=L(b,V),\qquad N_b=\ker L(b,\cdot).
\]
Thus $W_b$ is obtained by fixing the first argument of $L$, whereas
$I_x$ is obtained by fixing the second. By Lemmas~\ref{three-W}
and \ref{move}, for a general plane $P$,
\begin{equation}\label{incidence}
                  \varsp_P=I,\qquad Y_P=\PP I .
\end{equation}
For general $x$ we claim that
\[
                         I_x\cap S^2I=L(I,x).
\]
One inclusion follows from invariance. For the reverse inclusion,
choose a general plane $P$ containing $x$. If $L(a,x)\in S^2I$,
then \eqref{ambient} gives a preimage in $I\otimes P$. By injectivity
on $V\otimes P$ this preimage must be $a\otimes x$, so $a\in I$.

By Lemma~\ref{common} and \eqref{incidence} there exists $0\ne u\in I$
with $u^2\in I_x$. The claim therefore gives
\begin{equation}\label{lift}
                    L(b(x),x)=u(x)^2,\qquad 0\ne b(x)\in I .
\end{equation}

\Needspace{7\baselineskip}
We first rule out two possible splittings of $V$.
\begin{lemma}\label{zero}
Neither of the following splittings can occur on an open set.
\begin{enumerate}
\item $V=U\oplus N$ with $U\subset I$, $\dim U=2$ or $3$, and
$L(U,N)=0$.
\item $V=I\oplus N$ with $N$ parallel and $T(N,V)=0$.
\end{enumerate}
\end{lemma}
\begin{proof}
We prove (2) first. Let $Q$ project onto $I$ along $N$.
Parallel fields in $I$ commute with those in $N$. Thus the
$x$-geodesic is obtained from the $Qx$-geodesic by the flow
of the parallel field $x-Qx$. Since $T(N,V)=0$ and
$D_NT=0$ by \eqref{cyc}, uniqueness for the variation equation gives
$\Phi_x(t)=\Phi^I_{Qx}(t)\oplus t\Id_N$ and hence
$w_x(t)y=w^I_{Qx}(t)Qy$, where the superscript denotes
restriction to the parallel leaf of $I$. By Lemma~\ref{variation}
its square is in $L(I,QP)$. As the ordered basis of a general
plane $P$ and the ray parameter vary, $QP$ stays fixed. By
\eqref{incidence} the resulting directions are Zariski dense in
$\PP I$, so their squares span $S^2I$. Hence $I\otimes QP\to S^2I$ is
onto, thus an isomorphism by dimension. Its determinant is then
nonzero for general planes in $I$. Lemma~\ref{internal}
gives $\Jc=0$ internally, hence on $V$ since $N$ is parallel,
$T(N,V)=0$ and $D_NT=0$.

For (1) use Lemma~\ref{null-pair}. If $\chi=0$, then $N$ is
parallel and $T(N,V)=0$. For $U=I$ this contradicts (2), and
for $\dim U=2$ the torsion factors through $\Lambda^2 U$,
contrary to Lemma~\ref{rank}. Suppose $\chi\ne0$. In \eqref{aux-N}, $j\in I\cap N$
since $I$ is parallel. If all $j$ vanish, then $L(i,x)=iQx$ for
$i\in U$, contradicting Lemma~\ref{inject}. Thus $\dim U=2$ and
$N\cap I=\C z$. Taking $w=z$ in \eqref{aux-N} gives $\chi(z)\ne0$
and $L(i,u)-iu\in\C z^2$ for $i,u\in U$, with some nonzero value.
It follows that $L(I,U)=S^2 I$, since $L(U,U)$ contains $S^2U$ and
$z^2$, and $L(z,u)=2zu$. Lemma~\ref{internal} gives $\Jc=0$
internally and $\dim T(I,I)\le2$. But $T(z,u)=\chi(z)u$, so
$T(I,I)=U$. Thus $D_IU\subset U$ by Lemma~\ref{projection} on the
leaf. This forces $j=0$ in \eqref{aux-N}, a contradiction.
\end{proof}

We now study \eqref{lift} by fixing each argument of $L$ in turn.
For fixed general $x$ only finitely many directions $[u]$ occur.
For fixed $b$ the directions with $u^2\in W_b$ may form a curve.
Comparing these fibres will determine the possible dimensions of $W_b$.
\begin{lemma}\label{first-rank}
At a general vertex, for general $b\in I$, one of the following holds.
\begin{enumerate}
\item $W_b=L(b,I)$ has dimension three.
\item $\dim W_b=4$ and $W_b$ contains $S^2 U_b$ for a unique
two-plane $U_b\subset I$.
\end{enumerate}
\end{lemma}
\begin{proof}
Let $B$ be a small connected open set of pairs $(o,[x])$ on
which $L_x$ is injective and the set of square directions in
$L(I,x)$ is finite. This is possible by Lemma~\ref{gauss} and
upper semicontinuity of fibre dimension for proper holomorphic maps.
In the projective bundle over $B$ with fibre $\PP I_o$, consider
the reduced analytic space
\[
 Z=\{(o,[x],[u]):u^2\in L(I_o,x)\}.
\]
The projection $Z\to B$ is proper with finite fibres. Its image
is closed and dense by \eqref{lift}. By properness and local
finiteness, only finitely many irreducible components meet the
inverse image of a smaller relatively compact open set. Their
images are closed analytic subsets by the proper mapping theorem.
After shrinking $B$ to a connected product chart, one component
maps onto $B$, since finitely many proper analytic subsets cannot
cover $B$. This component has dimension $\dim B$ by finiteness.
On its smooth locus the maximal rank of the projection is $\dim B$,
for otherwise the constant rank theorem would give a positive-dimensional
fibre. At a point of maximal rank a local inverse gives $[u]$
holomorphic jointly in $o$ and $[x]$. This argument on the reduced
space requires no simple-root assumption on the original equations.
Choose affine representatives $x,u$ and solve $L(b,x)=u^2$
using a fixed nonzero minor of $L_x$.

On a smaller open set take $t$ to be the constant rank of
$[x]\mapsto[b(x)]$ in the velocity variable and $r=\dim W_{b(x)}$
constant. If the square directions of $W_b$ form a set of dimension
$s$, then
\begin{equation}\label{rank-inc}
                             r-1-s\le t\le2 .
\end{equation}
Indeed a fibre of $[x]\mapsto[b(x)]$ has dimension $n-1-t$.
For fixed $b$ the linear projection $[x]\mapsto[L(b,x)]$ has fibres
of dimension $n-r$ off its centre. Hence $n-1-t\le n-r+s$.
If $s=2$ we would have $r=6$ and $t\geq3$, impossible. Thus $r\le4$.
If $s=1$, choose an irreducible curve in the common zero set of the
$6-r\geq2$ independent ternary quadratics. Its irreducible equation
divides each quadratic. Its degree cannot be two, since the quadratics
would then be proportional. The curve is therefore a line. Hence
$S^2 U_b\subset W_b$ for a two-plane $U_b$, unique since the sum of
the symmetric squares of two distinct two-planes has dimension five.

We claim that $t=2$.
The case $r=1$ would give an invariant line since $b^2\in W_b$.
If $t=0$, the vector $b$ is projectively fixed in the velocity
variable and $L(b,x)$ is a square for an open set of $x$. Then
all elements of $W_b$ have rank at most one, forcing $r=1$ by
taking sums. For $t=1$ and $r=3$ we have $W_b=S^2U_b$ with $b\in U_b$.
For two general values $b,b'$,
$2bb'\in S^2U_b+S^2U_{b'}$. Contracting with the two normal covectors
gives $b\in U_{b'}$ or $b'\in U_b$. The planes depend holomorphically
on the parameters, since they are spanned by single contractions of
$W_b$. On a connected product chart one of the conditions therefore
holds identically and, by interchange, both do. Thus the span of the varying $b$ is contained in every $U_{b'}$.
Since $t=1$, the span has dimension at least two and equals each
$U_{b'}$. Two fixed velocities giving independent values still do so
at nearby vertices. Their span is an invariant two-plane there,
a contradiction.

If $t=1$ and $r=2$, let $J$ be the span of the $b(x)$ on our
connected velocity chart and $m=\dim J\ge2$. Choose a basis
$b_1,\ldots,b_m$ from this family. By \eqref{ambient},
\[
        2m=\dim L(J,P)\le\dim L(J,V)\le\sum_j\dim W_{b_j}=2m
\]
for general $P$. Thus the $W_{b_j}$ are in direct sum. Some
$b=b(x)$ has all coordinates nonzero in this basis, since none
of the coordinate functions vanishes identically on the chart.
Then $L(b,w)=0$ implies
$L(b_i,w)=0$ for every $i$. Since these kernels all have codimension
two they coincide with $N_b=N$. The diagonal gives $J\cap N=0$, so
$m=2$ and $V=J\oplus N$, contrary to Lemma~\ref{zero}(1).
For this argument shrink first so the dimension of the span
of the family is maximal and constant. Keep the finitely many
velocities giving the basis and the extra vector fixed in a local
trivialization. Independence and nonvanishing of the coordinates
persist. Thus $J$ and the common kernel are holomorphic on an
open set, as required in Lemma~\ref{zero}.

Thus $t=2$, so $[x]\mapsto[b(x)]$ is a submersion onto an open
subset of $\PP I$. The constant rank $r$ there is the generic
rank of $L(b,\cdot)$. Applying Lemma~\ref{gauss} to $L$ on $I$
with the arguments interchanged gives $\dim L(b,I)=3$ for
general $b$. If $r=3$ this proves (1). If $r=4$,
\eqref{rank-inc} forces $s=1$, giving the unique plane $U_b$
above. The existence of such a plane is a closed algebraic
condition on the constant rank locus, by projection from the
projective Grassmannian. This proves (2).
\end{proof}

\subsection{The case \texorpdfstring{$\dim W_b=3$}{dim W(b) = 3}}
Assume (1) of Lemma~\ref{first-rank}. Put
$C(i,j)=L(i,j)-ij$ on $I$, regarded as a map $\Lambda^2I\to S^2I$.
For general $b\in I$ let $H_b:V\to I$ be the unique linear map with
\[
               L(b,x)=L(b,H_bx),\qquad H_b|_I=\Id .
\]
It is rational of degree zero in $b$. If $\rk C\le1$, write
$C(i,j)=\phi(i,j)F$. A pole of $H_bx$ on an irreducible curve in
$\PP I$ would, after clearing denominators, give at a general point
of the curve $L(b,w)=0$ with $w\ne0$. Then $bw=-\phi(b,w)F$.
This is impossible since a nonzero fixed quadratic has at most two
linear factors up to scale. In reduced homogeneous coordinates
any nonconstant denominator would have such a divisor. Thus $H_b$
is constant in $b$. After shrinking in the vertex variable, use one
fixed general $b$ in a local frame to obtain this projection
holomorphically. Its kernel $N$ satisfies $L(I,N)=0$ by varying
$b$, contrary to Lemma~\ref{zero}(1).

\begin{lemma}\label{thin}
If $\rk C\ge2$ and $W_b=L(b,I)$ for general $b$, then
$W_b\cap b I=\C b^2$ for general $b$.
\end{lemma}
\begin{proof}
Otherwise for general $b$ there is $i\notin\C b$ with
$C(b,i)\in bI$. If $C(b,i)=0$, the nonzero bivector $b\wedge i$ spans
$\ker C$ since $\dim\ker C\le1$. This would confine $b$ to the
fixed two-plane of that bivector. Thus $C(b,i)\ne0$ for general
$b$. Identify $p=b\wedge i$ with a covector in $I^*$ by a volume
form. Each $[C(p)]$ has at most two possible factor directions $[b]$.
Thus $\rk C=3$ and the decomposable quadratics fill a dense subset
of $\PP(\im C)$. Indeed the incidence of a quadratic and one of its
linear factors has finite fibres over nonzero quadratics, so a family
of dimension at most one cannot cover an open subset of $\PP I$.
Hence every quadratic in $\im C$ is singular.

Such a three-dimensional space is either $S^2U$ for a two-plane $U$
or $eI$ for some $e\ne0$. To see this, choose a rank two element $uv$
and complete to a basis $u,v,w$. Rank at most one for all elements
is impossible by taking sums. In $\det(uv+tF)=0$ the linear term
excludes $w^2$ from $F$ and the quadratic term makes the product
of the $uw,vw$ coefficients zero. If the $uw$ coefficient occurs,
linearity excludes $vw$ throughout, and $\det F=0$ excludes $v^2$
as well. This gives $uI$. The other case with a $w$ term is symmetric.
If no $w$ term occurs we obtain $S^2\Span\{u,v\}$.

Every linear factor of a nonzero element of $S^2U$ belongs to $U$,
so this case cannot supply a general $b$. In the case $\im C=eI$,
write $C(p)=e(Ap)$ with $A:I^*\to I$ invertible. Generally
$b$ must be proportional to $Ap$ and $p(b)=0$. Thus $p(Ap)=0$
on a dense set. This would make $A$ a skew-symmetric matrix of order
three and hence singular.
\end{proof}

\begin{lemma}\label{no-three-image}
Alternative (1) of Lemma~\ref{first-rank} is impossible.
\end{lemma}
\begin{proof}
By the preceding argument take $\rk C\ge2$. For $w\in N_b$, vary
$b$ at the fixed vertex, extending $w$ in the kernel. Differentiation
of $L(b,w)=0$ gives $L(I,w)\subset W_b$. Next keep $b$ parallel
while moving the vertex, extending $w$ in the kernel again.
Equation~\eqref{transport} gives
\begin{equation}\label{Nb}
                    L(T(b,w),s)+2b\,T(s,w)\equiv0\pmod{W_b}.
\end{equation}
Here $L(T(b,s),w)\in W_b$ by the first differentiation, while
$L(T(s,w),b)\equiv 2bT(s,w)\bmod W_b$ by polarization.
Putting $s=b$ gives $4bT(b,w)\in W_b$. By Lemma~\ref{thin},
$T(b,w)\in\C b$. Applying the same lemma again in \eqref{Nb}
yields
\begin{equation}\label{Tb}
                  T(V,x-H_bx)\subset\C b\qquad(x\in V).
\end{equation}

Write $F=T(I,I)$ for the span of the internal values.
By Lemma~\ref{internal}, $\dim F\le2$. If $\dim F\le1$, the image of
$T(i,x-H_bx)$ in $I/F$ is independent of $b$ for fixed $i\in I,x\in V$.
By \eqref{Tb} and $\dim(I/F)\ge2$ it is zero. Since $b\notin F$
generally, $T(I,N_b)=0$. For a general $b_0$ we have
$V=I\oplus N_{b_0}$, so every vector in the radical of the internal
torsion annihilates the ambient torsion as well. The differences
$H_bx-H_{b_0}x$ belong to this radical. Thus $T(V,x-H_bx)$ is
independent of $b$ and vanishes by \eqref{Tb}. This would give
$\dim\im T\le1$, contrary to Lemma~\ref{rank}.

Suppose $\dim F=2$. Write $F=\ker f$ in $I$ and normalize $f(b)=1$.
Then
\[
      T(i,y-H_by)=\phi_y(i)b,\qquad \phi_y(i)=f(T(i,y)).
\]
The internal torsion has zero radical since otherwise it factors
through the exterior square of a two-space. If every $\phi_y=0$
on an open set, $H_b$ is independent of $b$ there. Taking one fixed
general $b$ locally makes the common kernel a subbundle, contrary to
Lemma~\ref{zero}(1). Otherwise shrink and fix $x$ with $\phi_x\ne0$.
Comparing $b$ with $b_0$ in the affine
chart gives, for each $y\in V$, a linear map $A_y:F\to I$ with
\[
 H_by=H_{b_0}y+A_y(b-b_0),\qquad T(A_y p,i)=\phi_y(i)p .
\]
Indeed $T(H_by-H_{b_0}y,i)=\phi_y(i)(b-b_0)$. The right side as
a map in $i$ belongs to the image of the injection
$a\mapsto T(a,\cdot)|_I$ for general differences, hence for all
$p\in F$. This also gives linear dependence on $y$. At $b=b_0+tp$
the quadratic term of $L(b,H_by)=L(b,y)$ gives $L(p,A_y p)=0$.

Put $A=A_x$, which is injective. For independent $p,q\in F$ we have
\[
          \phi_y(Ap)q=T(A_y q,Ap)=-\phi_x(A_y q)p.
\]
Hence every $\phi_y$ annihilates $AF=\ker\phi_x$ and
$\phi_y=\tau_y\phi_x$, $A_y=\tau_y A$, with $\tau|_I=0$.
There is no eigenline of $A$ in $F$ since $L(p,Ap)=0$.
Choose $0\ne e_1\in F$ with $e_2=Ae_1\in F$. These vectors are
independent, and $e_3=Ae_2\notin F$ since otherwise $A$ would
preserve $F$. Rescale together so that $f(e_3)=1$. By polarization
\[
        L(e_1,e_2)=L(e_2,e_3)=0,\qquad L(e_1,e_3)=-e_2^2 .
\]
Define $By=H_{b_0}y+A_y(e_3-b_0)$, so $B|_I=\Id$.
The polynomial identity extends to $b=e_3+tp$ even if $H_{e_3}$
was undefined. Comparing the constant and linear terms gives
\[
    L(e_3,y)=L(e_3,By),\qquad L(p,y)=L(p,By)+\tau_y L(e_3,Ap).
\]
Every two-plane contains $0\ne y$ with $By=s e_3+t e_2$.
Writing $r=\tau_y$, we obtain
\[
 \begin{aligned}
 L(e_3,y)&=s e_3^2+2t e_2e_3,\\
 L(e_2,y)&=t e_2^2+r e_3^2,\\
 L(e_1,y)&=-s e_2^2+2r e_2e_3.
 \end{aligned}
\]
Consequently $L(-r e_3+s e_2+t e_1,y)=0$, while if $r=s=t=0$
we have $L(I,y)=0$. Either possibility contradicts \eqref{ambient}.
\end{proof}

\subsection{The case \texorpdfstring{$\dim W_b=4$}{dim W(b) = 4}}
It remains to exclude the second alternative of Lemma~\ref{first-rank}.
Thus for general $b\in I$ the space $W_b$ has dimension four and
contains $S^2U_b$ for a unique two-plane $U_b\subset I$. We study
the dependence of $U_b$ on $b$ at a fixed vertex and then allow
the vertex to vary.

For general $b\in I$, write $U_b=\ker p(b)$ with $p(b)\in I^*$.
Then $\iota_{p(b)}W_b$ is a line, say $\C t(b)$, since the kernel of
this contraction is $S^2 U_b$. Equivalently, in the algebraic dual,
\[
                      W_b^\circ=p(b)\,\operatorname{Ann}(t(b)).
\]
Solving the equations for $W_b^\circ$ by a fixed nonzero minor,
we obtain a basis $Q_1,Q_2$ depending rationally on $b$.
Write $Q_j=p(b)\ell_j$. The equation
\[
                  a_1Q_1+a_2Q_2=0,\qquad a_1,a_2\in I^*,
\]
has solution space $\C(\ell_2,-\ell_1)$ since the independent
linear forms $\ell_1,\ell_2$ are relatively prime. Solving this
linear system by minors recovers $(\ell_1,\ell_2)$ up to a common scalar.
Since multiplication by $\ell_1$ is injective, $Q_1=p(b)\ell_1$
determines $[p(b)]$ rationally. Finally,
$\C t(b)=\ker\ell_1\cap\ker\ell_2$, so $[t(b)]$ is rational as well.
Take homogeneous polynomial representatives with no common factor
among the coordinates of each representative. Write their degrees
as $d_p,d_t$.

The key estimate is \eqref{degree-bound}. One description of
$W_b$ uses four columns linear in $b$. The other uses its annihilator,
in which $p(b)$ occurs twice. Comparing the degrees of the two
sets of exterior coordinates limits the possible variation of $U_b$.
\begin{lemma}\label{degree}
One has $p(b)=Hb$ for a linear $H:I\to I^*$ of rank at least two.
Writing $B(b,i)=(Hb)(i)$ and $q(b)=B(b,b)$, we have
\begin{equation}\label{contraction}
                   \iota_{Hb}L(b,x)=f(b,x)t(b).
\end{equation}
If $q$ is not identically zero then $t(b)=b$ can be chosen.
If $q=0$ then $t$ is constant or linear. The function $f$ is linear
in $x$ and homogeneous polynomial of degree $2-d_t$ in $b$.
\end{lemma}
\begin{proof}
The exterior coordinates of $W_b^\circ$ are obtained from the
two-fold exterior coordinates of $\operatorname{Ann}(t(b))$, namely
the entries of $t(b)$ up to signs, by applying
$\Lambda^2(\xi\mapsto p(b)\xi)$. They have degree $2d_p+d_t$ with no
common factor. Indeed at a general point of any irreducible curve in
$\PP I$ both representatives are nonzero and multiplication by $p(b)$
is injective. On the other hand, choose four fixed general $x_j$ for
which $L(b,x_j)$ span $W_b$ generally. Their exterior product has
degree four and represents the same coordinates under duality.
Indeed, after fixing a volume element the two coordinate vectors
are proportional over the rational function field. A denominator
of the proportionality factor in lowest terms would divide all the
coordinates of the first vector, hence is constant. Thus
\begin{equation}\label{degree-bound}
                         2d_p+d_t\le4 .
\end{equation}
Similarly $\iota_{p(b)}L(b,x)=f(b,x)t(b)$ with $f$ homogeneous of
degree $1+d_p-d_t$ in $b$, by coprimality.

If equality holds in \eqref{degree-bound}, no nonzero fixed tensor
can lie in $W_b$ for general $b$. Indeed the maximal minors of the
four chosen columns have no common factor, as the two exterior
products differ by a constant. Cramer's rule in every nonzero minor
shows that the coefficients expressing a fixed tensor in these columns
can have no irreducible denominator. Being homogeneous of degree $-1$,
they vanish.

Suppose $d_p=0$ and denote the fixed covector by $p_0$.
Since $p_0(b)\ne0$ for general $b$, the diagonal gives
$[t(b)]=[b]$. Hence $\iota_{p_0} L(b,x)=c(x)b$ with $c|_I=p_0$.
For general $x$ in \eqref{lift} we have $c(x)\ne0$ and
$p_0(u)u=c(x)b$, whence $[u]=[b]$.
On the branch of Lemma~\ref{first-rank}, the map
$[x]\mapsto[b(x)]$ has rank two. Its general fibre has dimension
$n-3$, yet lies in the fibre $[L(b,x)]=[b^2]$ of dimension
$n-4$ since $\dim W_b=4$. This is impossible. If $d_p=2$,
then $t$ is fixed and $t^2\in W_b$, contradicting the equality case
since $\iota_{p(b)}t^2$ is a multiple of $t$.

We must have $d_p=1$ and $\rk H\ge2$ by coprimality. If $q\ne0$
as a polynomial, the diagonal again gives $[t(b)]=[b]$.
Otherwise $H$ is alternating with kernel $\C e$, and
$\ker Hb=\Span\{b,e\}$ generally. Since $e^2\in W_b$, equality in
\eqref{degree-bound} is impossible. Thus $d_t\le1$.
\end{proof}

The representatives in Lemma~\ref{degree} can be chosen holomorphically
on an open set of vertices. For instance one may carry out the
polynomial operations over the field of meromorphic functions of the
vertex and clear denominators. The degrees and the absence of common
factors persist after shrinking. For the latter assertion, the
condition of having a common factor of specified positive degree
is closed, by the projective multiplication map on coefficient spaces.
This justifies the differentiations of the resulting lines below.

\begin{lemma}\label{nonalt}
The case $q\ne0$ as a polynomial cannot occur on an open set.
\end{lemma}
\begin{proof}
Now $\iota_{Hb}L(b,x)=f(b,x)b$ with $f$ bilinear. If $H$ is invertible,
then $f(I,x)=0$ implies $L(I,x)=0$. In fact the symmetric matrix
$M(y)=L(H^{-1}y,x)$ is linear in $y$ and $M(y)y=0$. Its coefficients
are symmetric in the first two indices and alternating in the last
two, hence zero. The map $x\mapsto L(b,x)$ would then factor through
$x\mapsto f(\cdot,x)$ of rank at most three. Thus $\rk H=2$.

Write $B=S+K$ with $S$ symmetric and $K$ alternating. The diagonal
gives $f|_{I\times I}=S+J$ for an alternating $J$. Contracting
$L(b,i)+L(i,b)=2bi$ with $Hb$ and $Hi$ gives
\[
 q(b)q(i)+B(b,i)B(i,b)=f(b,i)B(i,b)+f(i,b)B(b,i).
\]
Thus
\begin{equation}\label{SK}
       q(b)q(i)-S(b,i)^2=K(b,i)^2-2K(b,i)J(b,i).
\end{equation}
Every bivector in dimension three is simple, so this is an identity
of quadratic forms on $\Lambda^2 I$. The rank on the left is
$\binom{\rk S}2$ and the rank on the right is at most two.
Also $K\ne0$, since otherwise $\rk S=1$ contradicts $\rk H=2$.
If $\rk S=2$, the right side is a nonzero square up to scale.
In coordinates diagonalizing $S$ with kernel the third axis, it is
a nonzero multiple of the square of the first two-coordinate minor.
Thus $K$ has the same kernel as $S$.
If $\rk S=1$, write $S=\xi^2$ and let $e$ span $\ker K$.
Take $0\ne x\in\ker H$. If $\xi(e)\ne0$, then $B(x,e)=0$
gives $\xi(x)=0$, whence $x\in\ker K=\C e$, a contradiction.
Thus $S(e,\cdot)=0$ in this case as well. In either case the
left and right kernels of $B$ coincide with $\ker K=\C e$.

Let $E=I/\C e$ and $\pi:I\to E$ be the quotient. In products on $E$
we suppress $\pi$ on internal arguments. Since $He=0$,
\eqref{contraction} at $b=e$ gives $f(e,x)=0$.
Polarizing the same identity in $b,e$ now yields
$\iota_{Hb}L(e,x)=f(b,x)e$. As $H(I)=\operatorname{Ann}(e)$,
we obtain $L(e,V)\subset eI$.
By polarization $L(I,e)\subset eI$ as well.
Define $D_0,B_0$ on $E$ by
\[
   L(i,e)\equiv eD_0 i,\qquad L(e,i)\equiv e B_0i\pmod{e^2}.
\]
Then $B_0=2\Id-D_0$ and $f(b,i)=B(b,B_0i)/2$. In particular
$f(b,e)=0$ and $B(b,D_0 b)=0$.
If $D_0=0$ then $f|_{I\times I}=B$, and \eqref{SK} would give
$q(b)q(i)=B(b,i)B(i,b)$, contrary to nondegeneracy on $E$.
Hence $B(\cdot,D_0\cdot)$ is a nonzero alternating form on $E$
and $D_0$ is invertible. Put
$\epsilon(u,v)=B(D_0^{-1}u,v)$. This is an area form, since it is
nondegenerate and $\epsilon(D_0b,D_0b)=0$ for every $b$. Thus
$B(b,i)=\epsilon(D_0b,i)$. The map $D_0$ is nonscalar, since $q\ne0$.

Write $K=k_0\epsilon$, $\Delta=\det D_0$. Then
$k_0=\tr D_0/2$ and $J=(k_0-\Delta/2)\epsilon$. In coordinates of
area one we have $\det S=\Delta-k_0^2$. Thus \eqref{SK} gives
$\Delta-k_0^2=-k_0^2+k_0\Delta$. Consequently
\[
              \tr D_0=2,\qquad B_0=\adj D_0,\qquad
              B_0^{-1}=D_0/\Delta .
\]

Define $Q:V\to E$ by $f(b,x)=B(b,B_0 Qx)/2$. Then $Q|_I=\pi$.
Set $X=Qx$, $S_0=Qs$ and define
\[
 \mathcal B(uv)=\tfrac12\{(D_0u)v+u(D_0v)\},\qquad
 M(i,X)=iX+\tfrac12\{(D_0i)X-i(D_0X)\}.
\]
By Cayley--Hamilton, $D_0^2=2D_0-\Delta\Id$, so that
$\mathcal B M(i,X)=(D_0i)X$. These products span $S^2E$ since
$D_0$ is invertible. Thus $\mathcal B$ is invertible as well.
Writing $G=\mathcal B^{-1}$, we claim that
\begin{equation}\label{binary-D}
       (S^2\pi)L(i,x)=G((D_0i)X)=M(i,X).
\end{equation}
Indeed, four times the contraction of $M(i,X)$ with $Hi$ is
\[
 2 B(i,i)X+2B(i,X)i+B(i,X)D_0i-B(i,i)D_0X-B(i,D_0X)i.
\]
This equals $2B(i,B_0X)i$, using
$B(i,X)i=B(i,i)X+\epsilon(i,X)D_0i$ and its image under $D_0$.
Uniqueness follows from the three-index symmetry argument at the start
of this proof, now on $E$.

For $Qx=0$, $L(i,x)\in eI$ and $\iota_{Hi}L(i,x)=0$. Write
$L(i,x)\equiv eC_x(i)\bmod e^2$ with $C_x(i)\in E$.
Then $B(i,C_x(i))=0$, so $C_x(i)$ is proportional to $D_0i$ for
general $i$. Replacing $i$ by $i+e$ gives $C_x(e)=0$ since $D_0$
has rank two. By comparison on two independent vectors and their
sum, $C_x(i)=c(x)D_0i$ with $c$ linear in $x$. Since $c(e)=1$,
setting $N=\ker(c|_{\ker Q})$ gives $V=I\oplus N$ and
\begin{equation}\label{small-L}
      L(i,w)=\ell_w(i)e^2\quad(w\in N),\qquad
      L(e,x)\equiv e B_0X\pmod{e^2}.
\end{equation}
For the second equality, use $\iota_{Hb}L(e,x)=f(b,x)e$
and $2f(b,x)=B(b,B_0X)$.

Let $w$ be a section of $N$ and $i$ parallel in $I$. Set
$p_s=QD_s w$, $t_s=\pi T(s,w)$. Differentiate the first equality in
\eqref{small-L}, project to $S^2 E$ and apply $\mathcal B$. By
\eqref{transport} and \eqref{binary-D},
\[
             2(D_0i)p_s+(D_0t_i)S_0+(D_0t_s)i=0 .
\]
Take $s=i$. For general $i$, the vectors $\pi i,D_0\pi i$ are
independent. Factorization gives $t_i=\tau\pi i$, $p_i=-\tau\pi i$.
Replacing $i$ by $i+e$ shows that $t_e,p_e$ are proportional to
every general $\pi i$, hence both vanish. Linearity on $E$ then
makes $\tau$ independent of $i$.
Taking two independent internal arguments gives
$\tau\{(D_0S_0)i-(D_0i)S_0\}=0$, so $\tau=0$. For $s\in\ker Q$,
$2(D_0i)p_s=-(D_0t_s)i$ for all $i$, which forces $p_s=t_s=0$.
Thus we may write
\[
           T(s,w)=\tau_s e,\qquad D_s w\equiv\theta_s e\pmod N .
\]

Set $\delta_s=\pi D_s e$, $u_s=\pi T(s,e)$. Differentiate the second
equality in \eqref{small-L} along $s$ for parallel $x$. Double
projection gives
\[
 \delta_s B_0 X
   =G\{(D_0\delta_s)X-\tfrac12(D_0u_s)X-\tfrac12(D_0u_x)S_0\}.
\]
Taking $x=s$ and applying $\mathcal B$ yields
\[
         (D_0\delta_s)(D_0 S_0)=(\Delta\delta_s+2D_0u_s)S_0 .
\]
For general $S_0$, the vectors $S_0,D_0 S_0$ are independent.
Reducing modulo $S_0$ gives $D_0\delta_s\in\C S_0$. Since $Q$ has
rank two, comparison on independent images and their sum yields
$D_0\delta_s=\rho Qs$ with a common scalar. Replacing $s$ by $s+w$
for $w\in\ker Q$ also gives $\delta_w=0$. Thus $\delta_s=\rho B_0 S_0/\Delta$.

Returning to the first equality in \eqref{small-L}, retain the terms
linear in $e$ after differentiation. In $eI/\C e^2$ the derivative
of $\ell_w(i)e^2$ contributes $2\ell_w(i)eD_se$, which disappeared
in the double projection. The derivative of the second input gives
$\theta_s eD_0i$ modulo $e^2$. Thus
\[
 2\ell_w(i)\delta_s=\theta_s D_0 i+
                         \tfrac12(\tau_i B_0 S_0+\tau_s B_0 i).
\]
Apply $2B_0^{-1}$ to get
\begin{equation}\label{finite-lines}
  (4\rho\ell_w(i)/\Delta-\tau_i)S_0
                   =(2\theta_s B_0^{-1}D_0+\tau_s\Id)i .
\end{equation}
The endomorphism $C=B_0^{-1}D_0=(2D_0-\Delta\Id)/\Delta$ is
nonscalar. Write $a(i)=4\rho\ell_w(i)/\Delta-\tau_i$.
Equation~\eqref{finite-lines} with $i=e$ gives $a(e)=0$, so $a$
defines a single covector on $E$ independent of $s$.
If $a\ne0$, as $S_0$ runs over $E$ the maps $S_0\otimes a$ span a two-dimensional
space contained in $\Span\{\Id,C\}$. The two spaces must therefore
coincide. But every $S_0\otimes a$ kills $\ker a\ne0$, whereas the
identity does not. Hence $a=0$, and independence of $\Id,C$ gives
$\theta_s=\tau_s=0$ for every $s$. We have
$D_VN\subset N$ and $T(N,V)=0$, contrary to Lemma~\ref{zero}(2).
\end{proof}

\subsection{The alternating case}\label{sec-alt}
By Lemma~\ref{nonalt}, $B$ is alternating. Thus $\ker H=\C e$
and $B(i,j)=\epsilon(\pi i,\pi j)$ for an area form $\epsilon$
on $E=I/\C e$. We use the following observation in both cases.
If $M:I\to S^2 E$ is linear and $\iota_{Hb}M(b)=0$ for all $b$,
then $M=0$. In fact for $\pi b\ne0$ one has $M(b)\in\C(\pi b)^2$.
Taking $b,b',b+b'$ with $\pi b,\pi b'$ independent forces
$M(b)=M(b')=0$ by comparing the mixed coefficient. This gives
$M=0$ everywhere by linearity, including at $e$. We first consider
a fixed image line.
\begin{lemma}\label{fixed}
The direction $[t(b)]$ cannot be constant in $b$ on an open set.
\end{lemma}
\begin{proof}
Suppose $t(b)=v_0$ is fixed at each vertex. We have $\pi v_0\ne0$.
Otherwise $(S^2\pi)L(b,x)$ vanishes by this observation for
each $x$, contrary to the diagonal.
Choose a frame $v_0,w,e$ of $I$ and denote components by subscripts.
The contraction condition gives
\begin{equation}\label{constant-L}
 \begin{aligned}
 L(i,x)={}&c(i,x)v_0^2+h(i,x)e^2\\
 &+\lambda_x(2i_v v_0 w+i_w w^2)+\mu_x(i_v v_0+i_w w)e ,
 \end{aligned}
\end{equation}
where $i_v$ denotes the $v_0$ component. Indeed the $v_0w,w^2$
coefficients satisfy $-i_w[v_0w]/2+i_v[w^2]=0$ and the $v_0e,we$
coefficients satisfy $-i_w[v_0e]+i_v[we]=0$. Linearity and
coprimality of $i_v,i_w$ give the formula. The diagonal implies
$\lambda_i=i_w$, $\mu_i=2i_e$, $c(i,i)=i_v^2$, $h(i,i)=i_e^2$.

Set $f_x=c(e,x)$, $g_x=h(e,x)$, so $g_e=1$. Modulo
$\Span\{v_0^2,e^2\}$ identify the other four components with
$E\otimes\C^2$ by
\[
 (a v_0+b w)\otimes(r,s)\longmapsto
                   r(2a v_0w+b w^2)+s(a v_0+b w)e .
\]
Let $u_s=\pi D_s e$, $t_s=\pi T(s,e)$, $r_s=(D_s v_0)_w$ and
$l_s=(D_s v_0)_e$. Differentiate $L(e,x)=f_xv_0^2+g_xe^2$ along
$s$ with $x$ parallel. Retaining the derivatives of both squares
in the above quotient, \eqref{transport} gives
\begin{align}
 f_x r_s v_0&=(u_s-t_s/2)\lambda_x-t_x\lambda_s/2,\label{fixed-one}\\
 2 f_x l_s v_0+2g_x u_s
        &=(u_s-t_s/2)\mu_x-t_x\mu_s/2+\pi T(s,x).\label{fixed-two}
\end{align}
Here $v_0$ on the left denotes its class in $E$. The last term in
\eqref{fixed-two} comes from $L(T(s,x),e)/2$ since $\mu_e=2$.

For $\xi_s=(u_s)_w$ and $\zeta_s=(t_s)_w$, \eqref{fixed-one} gives
$(2\xi_s-\zeta_s)\lambda_x=\zeta_x\lambda_s$. Taking successively
$x=w$ and $s=w$ yields $\xi_s=\zeta_s=\gamma\lambda_s$. At $x=s$
the $w$ component of \eqref{fixed-two} is $2g_s\gamma\lambda_s=0$.
Hence $\gamma=0$ because both forms are nonzero. Returning to the
same component with arbitrary $x$ gives
\[
                 D_s e\in U,\qquad T(s,x)\in U,\qquad
                 U=\Span\{v_0,e\}.
\]
Write $T(x,y)=\eta_0(x,y)v_0+\theta_0(x,y)e$. By Lemma~\ref{rank},
$\eta_0\ne0$. Thus $(\kappa_s)_w=\eta_0(x,y)r_s$ for the pair $x,y$.
Since $v^2\in S^2U$, comparing both $w^2$ and $we$ in
\eqref{square} using \eqref{constant-L} gives
\[
    \eta_0(x,y)(r_y\lambda_x-r_x\lambda_y)=0,\qquad
    \eta_0(x,y)(r_y\mu_x-r_x\mu_y)=0 .
\]
Cancel $\eta_0$. The forms $\lambda,\mu$ are independent on $w,e$,
so $r=0$. Now $U$ is parallel and contains the torsion. The equation
for $\Phi_x$ modulo $U$ gives $t\Id$ there, so all variations lie
in $U$. This contradicts \eqref{incidence}.
\end{proof}

We are left with a varying line $[t(b)]$. The product induced
on $I/\C e$ differs from symmetric multiplication by an alternating
term. If this term is nonzero, we show that the variations lie
in a two-plane. If it vanishes, we recover \eqref{model-eq}.
\Needspace{6\baselineskip}
\begin{lemma}\label{varying}
If $H$ is alternating, the map $t$ cannot be linear of rank
at least two.
\end{lemma}
\begin{proof}
Write \eqref{contraction} as $\iota_{Hi}L(i,x)=f(i,x)t(i)$.
Here $f$ is bilinear and alternating on $I$ by the diagonal.
It is nonzero on $I\times I$, since otherwise for each internal $j$
the preceding observation would give $(S^2\pi)L(i,j)=0$ for all $i$,
contrary to the diagonal. Since $\dim I=3$, the radical of this
alternating form is a line. For $j$ in that line we obtain
$(S^2\pi)L(i,j)=0$ for all $i$. Setting $i=j$ gives $j\in\C e$.
Absorbing a scalar in $t$, we get
$f(i,j)=\epsilon(\pi i,\pi j)$.

Since $\iota_{Hi}L(i,e)=0$, for some scalar $\sigma$ we have
\[
         L(i,e)\equiv(2-\sigma)ei,\qquad
         L(e,i)\equiv\sigma ei\pmod{e^2}.
\]
Indeed the quotient product is zero and the coefficient of $e$
modulo $e$ is a linear map preserving every line. Polarizing the
contraction at $e,i$ gives
\begin{equation}\label{ef}
 \iota_{Hi}L(e,x)=f(e,x)t(i)+f(i,x)t(e),\qquad t(e)=\sigma e/2 ,
\end{equation}
the second formula by taking $x$ internal. The internal product
descends to $E$, where it has the form
\[
                  (S^2\pi)L(i,j)=ij+\epsilon(i,j)F,\qquad F\in S^2 E.
\]
As above, we suppress $\pi$ in products on $E$. Contraction gives
$\pi t(i)=i/2+\iota_{Hi}F$, an operator of trace one on $E$.
In \eqref{ef}, after projection, the operator on the left in $i$
has trace zero since its matrix is a product of symmetric and
skew-symmetric matrices. Thus $f(e,x)=0$. Also $\sigma\ne0$,
since otherwise $L(e,V)\subset\C e^2$.

Define $Q:V\to E$ by $f(i,x)=\epsilon(\pi i,Qx)$. Then $Q|_I=\pi$.
Write $X=Qx$, $S=Qs$. Equation~\eqref{ef} and the internal product
give
\begin{align}
 L(e,x)&\equiv\sigma e X\pmod{e^2},\label{be}\\
 (S^2\pi)L(i,x)&=G(i,X):=iX+\epsilon(i,X)F,\label{binary}\\
 L(i,w)&\equiv c_w ei\pmod{e^2}\qquad(w\in\ker Q).\label{kerq}
\end{align}
In \eqref{be} choose any lift of $X$ to $I$. Indeed for $w\in\ker Q$
the contraction is zero, so the double projection vanishes by
linearity and the coefficient of $e$ is proportional to $\pi i$.
This proves \eqref{kerq}, and subtracting an internal lift gives
\eqref{binary}.

First suppose that $F\ne0$ on an open set.
Put $\delta_s=\pi D_s e$ and $u_s=\pi T(s,e)$. Differentiating
\eqref{be} along $s$ with parallel $x$ and projecting twice gives
\[
 \sigma\delta_s X=G(\delta_s,X)-\tfrac12 G(u_s,X)-\tfrac12 G(u_x,S).
\]
At $x=s$ this yields
\[
        \{(\sigma-1)\delta_s+u_s\}S=\epsilon(\delta_s-u_s,S)F .
\]
A general $S$ is not a factor of $F$. Hence $u_s=(1-\sigma)\delta_s$
and $\epsilon(\delta_s,S)=0$ since $\sigma\ne0$. Thus
$\delta_s=\gamma S$. Interchanging $s,x$ in the preceding two-input
formula and subtracting gives $2\gamma\epsilon(S,X)F=0$. Consequently
$\delta_s=u_s=0$ and $\C e$ is parallel. In this argument one
only uses $F\ne0$. Even when $F$ is a square, its set of factor
directions is finite, and the identities in $s$ extend by linearity.

For a section $w\in\ker Q$ set $p_s=QD_s w$, $t_s=\pi T(s,w)$.
Differentiate \eqref{kerq} with parallel $i\in I$ and project.
As $\C e$ is parallel we get
\begin{equation}\label{mixq}
                   2G(i,p_s)+G(t_i,S)+G(t_s,i)=0 .
\end{equation}
At $s=i$ a general $i$ does not divide $F$, so $p_i=-t_i$ and
$\epsilon(\pi i,t_i)=0$. Hence $t_i=\tau\pi i$ for a scalar
$\tau$ independent of $i$, by linearity. Two independent internal
inputs in \eqref{mixq} give $-2\tau\epsilon(i,S)F=0$,
so $\tau=0$. For $s\in\ker Q$ we obtain
\[
              i(2p_s+t_s)+\epsilon(i,2p_s-t_s)F=0
\]
for all $i$, whence $p_s=t_s=0$. This proves
\[
                D_V\ker Q\subset\ker Q,\qquad
                T(V,\ker Q)\subset\C e .
\]

\Needspace{9\baselineskip}
Since $Q|_I=\pi$ and $I,\C e,\ker Q$ are parallel, the
identification $V/\ker Q\simeq I/\C e$ is parallel.
The distribution $\ker Q$ is integrable. Choose two parallel
fields in $I$ lifting a basis of $I/\C e$. Their brackets with
parallel fields in $\ker Q$ lie in $\ker Q$, so they project to a
holomorphic frame on the local leaf space. Declaring this frame
parallel gives a flat connection whose torsion is the projection
of $T$. For parallel $w\in\ker Q$ and $i,j\in I$, \eqref{cyc} gives
$(D_wT)(i,j)\in\C e$. Indeed the other two derivatives take values
in the parallel line $\C e$, and so do all three iterated torsions
since $e\in\ker Q$. Also $(D_wL)(i,j)\in eI$ by \eqref{transport},
using $L(I,\ker Q)\subset eI$ and $L(e,I)\subset eI$.
Thus the projected torsion and the internal product $G$ are constant
along the fibres. Changing an internal lift by a multiple of $e$
does not affect either projection. Since all torsion values
belong to $I$, parallel lifts in $I$ suffice to project every term of \eqref{transport} and
\eqref{square}. Together with $G(X,X)=X^2$, these are precisely
the identities needed in \cite[Section 5]{WZ}.

Write the quotient torsion as
$\bar T(X,Y)=\alpha(X)Y-\alpha(Y)X$. If $\dd\alpha=0$ on an open set,
Lemma~\ref{small}(1) gives $D_X\alpha=-2\alpha(X)\alpha$ and the
torsion lies in the parallel line $\ker\alpha$ or vanishes.
Where $\dd\alpha\ne0$, Lemma~\ref{small}(1) gives an invariant line,
which is parallel and contains the torsion by Lemma~\ref{preserve}.
Thus on a smaller open set the quotient torsion takes values in a
parallel line. If it vanishes identically, choose any parallel line.
Let $A\subset I$ be the inverse image of this line under
$I\to I/\C e$. This is a parallel two-plane, and $T(V,V)\subset A$
since $V=I+\ker Q$ and $T(V,\ker Q)\subset\C e$.
For the projection $q:V\to V/A$ we have $qT_x=0$. The equation
$\Phi_x''=-\Phi_x'T_x$ and uniqueness give $q\Phi_x'=q$, since
the constant map $q$ solves the projected equation with the same
initial value. Hence $q\Phi_x=tq$ and $q w_x(t)=0$.
All the variations therefore lie in $A$, contrary to
$\varsp_P=I$ in \eqref{incidence}.

It remains to treat $F=0$.
Choose a projection $Q_0:V\to I$ lifting $Q$. By \eqref{binary}
the coefficient of $e$ in $L(i,j)-ij$ modulo $e^2$ defines an
alternating map $\Lambda^2 I\to E$. On a complement of $\C e$ in $I$
it can be written uniquely as $\ell_i\pi j-\ell_j\pi i$, since on
a two-space the map from covectors to such alternating tensors is an
isomorphism. Taking $\ell_e=\sigma-1$ gives the same expression on
all internal pairs by \eqref{be}. On $\ker Q_0$ use \eqref{kerq}
and put $\rho_w=-c_w$, extending $\rho$ by $\rho|_I=\ell$. Restoring
the $e^2$ term gives exactly \eqref{model-eq} with $m=3$. All choices
are holomorphic locally. This contradicts Lemma~\ref{no-model}.
\end{proof}

\begin{proof}[Proof of Theorem~\ref{main}]
By Lemmas~\ref{lem-WZ} and \ref{Jzero}, a non-K\"ahler solution would
have $\alpha\ne0$ and $\Jc$ nonzero on a dense open set.
Lemma~\ref{inject} excludes $n=3$. For $n\ge4$, Lemmas~\ref{model}
and \ref{no-model} give an invariant subbundle $I$ of rank three,
so \eqref{ambient} holds. By Lemmas~\ref{first-rank} and
\ref{no-three-image}, $\dim L(b,V)=4$ for general $b\in I$.
In the notation of Lemma~\ref{degree}, the case $q\not\equiv0$
is excluded by Lemma~\ref{nonalt}. When $q\equiv0$, the direction
of $t$ is either fixed or varying. These two cases are excluded
by Lemmas~\ref{fixed} and \ref{varying}, respectively.
This contradiction proves Theorem~\ref{main}.
\end{proof}

\section{Proof of Theorem~\ref{example}}\label{sec-ex}

We construct an elliptic bundle with one vertical direction.
The two projective factors in the base have the same dimension.
We choose a line bundle whose two curvature contributions
have opposite signs. This
choice makes the horizontal contribution to $H$ depend only on
the total horizontal length. We shall see that the remaining
dependence on the vertical length cancels in the mixed curvature.

Let $B=\CP^m\times\CP^m$ and let $p_+$ and $p_-$ denote the two projections.
Consider the holomorphic line bundle
\[
 \mathcal L=p_+^*\mathcal O(-1)\otimes p_-^*\mathcal O(1)
\]
over $B$, equipped with the Hermitian norm induced by the standard norm
on $\C^{m+1}$. On the complement $\mathcal L^\times$ of the zero section,
let the group $\Z$ act by $v\mapsto2^jv$, $j\in\Z$. This action is free
and properly discontinuous, as is seen by taking the logarithm of the
norm. The quotient
\[
       \pi:M=\mathcal L^\times/2^{\Z}\longrightarrow B
\]
is a holomorphic fibre bundle with fibre
$\C^*/2^{\Z}\simeq\C/((\log 2)\Z+2\pi\ii\Z)$. In particular $M$ is compact
and $\dim_{\C}M=2m+1$.

We use the Fubini--Study metrics with local potentials
$\phi_\pm=\log(1+|z_\pm|^2)$ on the two factors. Denote the pullbacks of
their sum and of their respective fundamental forms to $M$ by $h$ and
$\omega_\pm$. Since $\log\|v\|^2$ changes by a constant under fibrewise
multiplication by $2$, the $(1,0)$-form $\theta=\partial\log\|v\|^2$
descends to $M$. In the usual affine charts, with $w$ the fibre coordinate
and $t=\log w$ locally, we have
\[
 \|v\|^2=|w|^2e^{\phi_+-\phi_-},\qquad
 \theta=\dd t+\partial(\phi_+-\phi_-).
\]
Thus $\omega_+-\omega_-=-\ii\,\dd\theta$ is exact. If $\Omega$ were a
K\"ahler form on $M$, Stokes' theorem would give
\[
 0=\int_M(\omega_+-\omega_-)\wedge\omega_+^{m-1}\wedge
             \omega_-^m\wedge\Omega
   =\int_M\omega_+^m\wedge\omega_-^m\wedge\Omega>0.
\]
Here $\omega_\pm^{m+1}=0$, and the strict inequality follows from
the positivity of $\Omega$ on the vertical line. Hence $M$ is
non-K\"ahler.

Consider the Hermitian metric
\[
                     g=h+\theta\otimes\bar\theta .
\]
It is positive definite since $\ker h$ is the vertical line and
$\theta(\partial_t)=1$. Fix a point $p\in M$. By unitary changes of
homogeneous coordinates we may suppose that $\pi(p)$ is the origin in
the two affine charts. These changes preserve the description of
the norm. No normalization of the fibre coordinate is needed, as the
metric coefficients in the $(z_+,z_-,t)$ chart are independent of
$t,\bar t$. Write $N=2m+1$ for the index of $t$. For $1\leq i\leq 2m$ put
$\varepsilon_i=1$ on the first factor and $\varepsilon_i=-1$ on the second,
and set $A_i=\partial_i(\phi_+-\phi_-)$. For horizontal indices,
\[
 g_{i\bar j}=h_{i\bar j}+A_i\bar A_j,\qquad
 g_{i\bar N}=A_i,\qquad g_{N\bar j}=\bar A_j,\qquad g_{N\bar N}=1 .
\]
At $p$ we have $g_{a\bar b}=\delta_{ab}$, $\partial h=0$ in components,
$A_i=\partial_r A_i=0$ and
$\partial_{\bar s} A_i=\varepsilon_i\delta_{is}$.
Consequently the only nonzero holomorphic first derivatives of $g$ are
$\partial_i g_{N\bar i}=\varepsilon_i$ (no summation).

We compute the curvature at $p$ using \eqref{chern}. For horizontal indices
$r,s,i,j$ the product of first derivatives in \eqref{chern} vanishes.
Differentiating the potentials gives
\begin{align*}
 -\partial_r\partial_{\bar s}h_{i\bar j}
   &=\begin{cases}
     \delta_{rs}\delta_{ij}+\delta_{rj}\delta_{is},
                            &\varepsilon_r=\varepsilon_i,\\
     0,                     &\varepsilon_r\ne\varepsilon_i,
     \end{cases}\\
 \partial_r\partial_{\bar s}(A_i\bar A_j)
   &=\varepsilon_i\varepsilon_j\delta_{is}\delta_{rj}.
\end{align*}
For the last pair $N,\bar N$ the curvature is
$\sum_{i=1}^{2m}(\varepsilon_i\delta_{ri})
(\varepsilon_i\delta_{si})=\delta_{rs}$, since $g_{N\bar N}=1$.
Thus
\begin{equation}\label{bundle-curv}
 R_{r\bar s i\bar j}=
 \begin{cases}
  \delta_{rs}\delta_{ij},&\varepsilon_r=\varepsilon_i,\\
  \delta_{rj}\delta_{is},&\varepsilon_r\ne\varepsilon_i,
 \end{cases}
 \qquad R_{r\bar s N\bar N}=\delta_{rs}.
\end{equation}
All other components vanish. Indeed, the coefficients are independent
of $t,\bar t$. With just one vertical index in the last pair
the product of first derivatives vanishes, and
$\partial_r\partial_{\bar s}A_i=\partial_r\partial_{\bar s}\bar A_j=0$
at the origin since the potentials have no cubic terms.

Let $X=(X',X_N)$ be a unit vector at $p$ and put $b=|X_N|^2$.
For each ordered pair $r,i$ of horizontal indices, exactly one
of the two cases in \eqref{bundle-curv} contributes
$|X_r|^2|X_i|^2$ to $R(X,\bar X,X,\bar X)$. Thus
\[
                     H(X)=|X'|^4+b|X'|^2=1-b .
\]
We compare the four contractions of \eqref{bundle-curv}.
For $\Ric^{(1)}_{r\bar s}$ the $m$ horizontal indices in the
same factor as $r$ and the vertical index each contribute
$\delta_{rs}$. In $\Ric^{(3)}_{r\bar j}=\sum_k R_{r\bar k k\bar j}$
the contributing indices are $k=r$ and the $m$ indices in the other
factor, each giving $\delta_{rj}$. Both tensors vanish on the
vertical line and have no mixed entries. As $\Ric^{(4)}$ is the
adjoint of $\Ric^{(3)}$, this gives
\[
          \Ric^{(1)}=\Ric^{(3)}=\Ric^{(4)}=(m+1)h .
\]
For $\Ric^{(2)}_{i\bar j}=\sum_r R_{r\bar r i\bar j}$ only the
$m$ indices in the same factor as $i$ contribute. All $2m$
horizontal indices contribute to the vertical entry. Hence
\[
        \Ric^{(2)}=mh+2m\,\theta\otimes\bar\theta .
\]
In particular, the second Chern Ricci form is
\[
 \rho^{(2)}=m(\omega_++\omega_-)+2m\ii\,\theta\wedge\bar\theta .
\]
Since $\dd\theta=\ii(\omega_+-\omega_-)$, we have
\[
 \iota_{\partial/\partial\bar t}\dd\rho^{(2)}
             =2m\ii\,\dd\theta=-2m(\omega_+-\omega_-)\ne0.
\]
Thus the closedness conclusion of Lemma~\ref{lem-L} fails here.

Since $h(X,\bar X)=1-b$, we have
$\MC^{(k)}_{1,m}(X)=(2m+1)(1-b)$ for $k=1,3,4$.
For $k=2$ the two terms involving $b$ cancel at every point, giving
\begin{equation*}
  \MC^{(2)}_{1,m}(X)=m(1+b)+m(1-b)=2m .
  \tag*{\qedsymbol}
\end{equation*}

\Needspace{12\baselineskip}
\section*{Acknowledgements}
We are deeply grateful to our doctoral advisor, Professor Fangyang
Zheng, for his guidance, encouragement and support over the years.
He introduced us both to the problem of constant Chern holomorphic
sectional curvature on Hermitian manifolds. This led the second
author to study first the problem of constant mixed curvature and
then the more general problem of constant $k$th-mixed curvature.

\section*{AI disclosure}
We used ChatGPT (OpenAI) to explore approaches to the proofs,
check calculations and help prepare the manuscript. We take full
responsibility for the contents of this paper.

\end{document}